\documentclass[a4paper,12pt,twoside]{article}
\usepackage[english]{babel}
\usepackage[utf8]{inputenc}

\usepackage{latexsym}
\usepackage{amssymb}
\usepackage{amsmath}
\usepackage{amsthm}
\usepackage{amsfonts}
\usepackage{graphicx}
\usepackage{epstopdf}
\usepackage{color}
\usepackage{enumitem}

\usepackage[capitalise]{cleveref}

\allowdisplaybreaks

\numberwithin{equation}{section}

\newtheorem{theorem}{Theorem}[section]
\newtheorem{lemma}[theorem]{Lemma}

\author{Ferenc Weisz
\\
ELTE E\"otv\"os Lor\'and University \\
Department of Numerical Analysis \\
H-1117 Budapest, P\'azm\'any P. s\'et\'any 1/C., Hungary \\
e-mail: weisz@inf.elte.hu}

\title{Almost everywhere convergence of cubical partial sums of multiple
Walsh--Fourier series in $L_p([0,1)^d)$}

\date{}

\begin{document}
\maketitle

\begin{abstract}
Let $d\geq2$ and $1<p<\infty$. For $f\in L_p([0,1)^d)$, we consider the cubical
partial sums $s_{n,\dots,n}(f)$ of its $d$-dimensional Walsh--Paley--Fourier
series. We prove that the maximal operator $\sup_{n\geq1}|s_{n,\dots,n}(f)|$ is
bounded on $L_p([0,1)^d)$. Consequently, $s_{n,\dots,n}(f)$ converges to $f$
almost everywhere on $[0,1)^d$ for every $f\in L_p([0,1)^d)$ and every
$1<p<\infty$. For $p\geq2$ this follows from M\'oricz's $L_2$-theorem, while
the range $1<p<2$ has been a long-standing open problem in every dimension
$d\geq2$. Unlike in the trigonometric proofs of Fefferman and Sj\"olin, the
diagonal polygonal and triangle multipliers of the Walsh system are unbounded
on $L_p$ for every $p\neq2$.

Our proof combines a sharp Hilbert-space-valued Walsh-tile martingale
Bessel inequality with an inductive family of mixed square functions, treated at
each step by a one-dimensional Lacey--Thiele decomposition.

\vspace{5mm}

\vspace{3mm}
\begin{sloppypar}
\end{sloppypar}
\end{abstract}

\section{Introduction and main results}\label{s1}

Let $d\geq1$ be an integer, and let $\{w_n\}_{n\in\mathbb{N}}$ be the
one-dimensional Walsh--Paley orthonormal system on $[0,1)$, where
$\mathbb{N}:=\{0,1,2,\dots\}$. For an integrable function
$f\in L_1([0,1)^d)$, the $n$-th cubical partial sum of its $d$-dimensional
Walsh--Paley--Fourier series is
\begin{align*}
s_{n,\dots,n}(f)(x_1,\dots,x_d)
:=\sum_{j_1=0}^{n-1}\dots\sum_{j_d=0}^{n-1}
\widehat f(j_1,\dots,j_d)\,w_{j_1}(x_1)\cdots w_{j_d}(x_d)
\qquad(n\geq1),
\end{align*}
with the convention $s_{0,\dots,0}(f):=0$, where
\begin{align*}
\widehat f(j_1,\dots,j_d)
:=\int_{[0,1)^d}f(t_1,\dots,t_d)\,w_{j_1}(t_1)\cdots w_{j_d}(t_d)\,dt_1\cdots dt_d
\end{align*}
are the Walsh--Fourier coefficients of $f$.

In dimension $d=1$, Billard \cite{Billard1967} proved the Walsh analogue of
Carleson's theorem \cite{Carleson1966} for $p=2$, and Sj\"olin
\cite{Sjolin1969} extended it to $1<p<\infty$, in analogy with Hunt's theorem
\cite{Hunt1968}. Thus the maximal operator
$s_*(f):=\sup_{n\in\mathbb{N}}|s_n(f)|$ is bounded on $L_p[0,1)$ for all
$1<p<\infty$, and $s_n(f)\to f$ almost everywhere as $n\to\infty$; see also
\cite{Schipp1990}, \cite{Thiele2000} and \cite{Lacey2000}. A new
proof for $d=1$ using tree martingales was given by Schipp \cite{Schipp1976a};
using the same tree-martingale method, Schipp and Weisz \cite{wtree} proved the
corresponding result for Vilenkin systems, and a simplified proof appeared
recently in \cite{wPTW-conv,wk6}. For multiple
trigonometric Fourier series in any dimension $d\geq2$, Fefferman
\cite{Fefferman1971b} and Sj\"olin \cite{Sjolin1971} proved that the cubical
partial sums converge almost everywhere for every $f\in L_p(\mathbb{T}^d)$ with
$1<p<\infty$, and that the maximal operator is bounded on $L_p(\mathbb{T}^d)$.

For multiple Walsh--Paley--Fourier series, M\'oricz \cite{Moricz1976} (see also
\cite{Schipp1990} and \cite{wk2}) proved that the maximal operator
$\sup_{n\geq1}|s_{n,\dots,n}(f)|$ is bounded on $L_2([0,1)^d)$. This yields
almost everywhere convergence for all $f\in L_p([0,1)^d)$ with $p\geq2$.
Whether the same holds for $1<p<2$ has remained a long-standing open problem
already for $d=2$. Harris \cite{Harris1987} showed that for $1\leq p<2$ almost
everywhere convergence fails for the triangular and the circular partial sums,
and he remarked that the case of the square partial sums was unresolved. Both Fefferman's and Sj\"olin's trigonometric proofs split
the cube $[0,n)^d$ into diagonal simplices using the $L_p$-boundedness of
polygonal multipliers (such as the triangle projection onto $\{(i,j):i<j\}$
when $d=2$). For the Walsh system, however, this diagonal triangle multiplier
is bounded on $L_p([0,1)^2)$ if and only if $p=2$; this is a result of Harris \cite[Theorem~2]{Harris1987},
see also \cite[Section~5.5, Lemma~8 and Theorem~19]{Schipp1990}. For
recent results on almost everywhere and strong convergence and on maximal
operators for one- and multi-dimensional Walsh--Fourier and Vilenkin--Fourier
series, see, for example,
\cite{Areshidze2025,Baramidze2024,Blahota2024,Gat2019c,Goginava2024,Goginava2025,Tephnadze2025}.

Our main theorem resolves this long-standing open problem for every dimension
$d\geq2$ and every $1<p<\infty$.

\begin{theorem}\label{t1.1}
Let $d\geq1$ and $1<p<\infty$. There exists a constant $C_{p,d}>0$, depending
only on $p$ and $d$, such that for every $f\in L_p([0,1)^d)$,
\begin{align}\label{e1.1}
\Bigl\|\sup_{n\geq1}|s_{n,\dots,n}(f)|\Bigr\|_{L_p([0,1)^d)}
\leq C_{p,d}\,\|f\|_{L_p([0,1)^d)}.
\end{align}
Consequently, for every $f\in L_p([0,1)^d)$,
\begin{align}\label{e1.2}
\lim_{n\to\infty}s_{n,\dots,n}(f)(x_1,\dots,x_d)=f(x_1,\dots,x_d)
\end{align}
for almost every $(x_1,\dots,x_d)\in[0,1)^d$.
\end{theorem}

The main new tool in the proof of \cref{t1.1} is a sharp Hilbert-space-valued
extension of Doob's $L_2$ maximal inequality for Walsh wave packets and
arbitrary filtrations, proved in \cref{t3.4}. For an integer $K'\geq1$, a
probability space $(X,\mathcal{F},\mathbb{P})$ with a filtration
$\mathcal{F}_0\subset\mathcal{F}_1\subset\dots\subset\mathcal{F}_{K'}\subset\mathcal{F}$
and conditional expectations $\mathbb{E}_k:=\mathbb{E}[\,\cdot\mid\mathcal{F}_k]$,
a separable Hilbert space $\mathcal{K}$, and
$H\in L_2(X\times[0,1);\mathcal{K})$ with tile coefficients
$c_P(x):=\int_0^1H(x,y)\varphi_P(y)\,dy$ (where $\varphi_P$ is the Walsh wave
packet and $k(P)$ the scale of a dyadic tile $P$), it asserts that
\begin{align*}
\int_X\max_{\mathcal{U}}\sum_{P\in\mathcal{U}}
\bigl\|\mathbb{E}_{k(P)}(c_P)(x)\bigr\|_{\mathcal{K}}^2\,d\mathbb{P}(x)
\leq4\,\|H\|_{L_2(X\times[0,1);\mathcal{K})}^2,
\end{align*}
where the maximum is taken over all collections $\mathcal{U}$ of
pairwise disjoint area-$1$ dyadic Walsh tiles in $[0,1)\times[0,2^{K'})$, and the constant $4$
is sharp uniformly in $K'$. Taking $\mathcal{K}=\mathbb{R}$ and
$H(x,y):=h(x)\mathbf{1}_{[0,1)}(y)$ recovers Doob's $L_2$ maximal inequality
with its sharp constant $4$.

The paper is organized as follows. In \cref{s2} we recall the dyadic
preliminaries and define the bit-spacing and bit-extraction maps
$\tau_q$, $\tau^q$, $\zeta_q$, and $\zeta^q$. We also prove the
bit-interlacing lemma (\cref{l2.1}), which merges several coordinates sharing
the same Walsh frequency block into one coordinate. In \cref{s3} we prove the
sharp Hilbert-space-valued Walsh-tile martingale Bessel inequality
(\cref{t3.4}). First we show that any disjoint family of area-$1$ tiles extends
to a partition (\cref{l3.1}). Next we prove the area-$2$ Hadamard split step in
$\mathcal{K}$ for the Bellman function $U(t,M)=M^2-2Mt$ (\cref{l3.2}) and the
pointwise majorization invariant across scales (\cref{l3.3}). These combine to
yield \cref{t3.4}.

In \cref{s4} we prove the Hilbert-space-valued one-dimensional Lacey--Thiele
single-tree, density, and size lemmas (\cref{l4.1}). In \cref{s5} we introduce
the family $\mathcal{T}^{(a;q_0;m;\mathbf{q};\mathbf{b})}$ of
ordered-scale mixed square functions. When $a=d$ and $m=0$, it reduces to
$\max_{0\leq n<2^{K'}}|s_{n,\dots,n}|$. We prove the $\ell_2(\ell_s)$-valued
Walsh--Carleson inequality (\cref{l5.1}) and establish the base case $a=1$
uniformly in $K'$, $q_0$, and $\mathbf{q}$ (\cref{l5.2}). Finally,
in \cref{s6} we prove the sheared wave-packet representation
(\cref{l6.1}) and the three main estimates for the induction step
$1\leq|S|<a$: the integrated Bessel bound with constant $4^{a'+1}$
(\cref{l6.2}), the coupled size--density bound (\cref{l6.3}), and the
tree-size bound $\mathrm{size}_X(T)\leq(3^{a'}+2^{a'})\varrho$ (\cref{l6.4}).
Coupled size--density summation and Stein--Weiss interpolation then yield the
master induction theorem (\cref{t6.5}) and \cref{t1.1}.

Throughout the paper, $\mathbb{N}=\{0,1,2,\dots\}$, and $\lambda$ denotes
Lebesgue measure on $[0,1)^n$ ($n\geq1$), while $|I|$ denotes the length of an
interval $I$. We write $u\lesssim v$ if $u\leq Cv$ for an absolute constant
$C>0$, and $u\lesssim_p v$ (or $u\lesssim_{p,m,\mathbf{b}} v$) if the implicit
constant depends only on the indicated parameters. Explicit constants such as
$C_{p,d}$ or $C_{p,a,m,\mathbf{b}}$ denote positive constants depending only on
the indicated parameters.

\section{Preliminaries and bit-interlacing transformations}\label{s2}

For a probability space $(X,\mathcal{F},\mathbb{P})$ and $1\leq p<\infty$,
let $L_p(X)$ denote the space of measurable functions $f\colon X\to\mathbb{C}$
with finite norm
\begin{align*}
\|f\|_{L_p(X)}:=\Bigl(\int_X|f(x)|^p\,d\mathbb{P}(x)\Bigr)^{1/p},
\end{align*}
and let $L_\infty(X)$ denote the space of essentially bounded measurable
functions on $X$ with norm $\|f\|_{L_\infty(X)}:=\operatorname*{ess\,sup}_{x\in X}|f(x)|$.
When $X=[0,1)^d$ ($d\geq1$) equipped with Lebesgue measure $\lambda$, we write
$L_p([0,1)^d)$ (and $L_p[0,1)$ when $d=1$); similarly, for a weight
$w\geq0$ on $[0,1)$, $L_p([0,1),w)$ denotes the weighted space with norm
$\|f\|_{L_p([0,1),w)}:=(\int_0^1|f(x)|^pw(x)\,dx)^{1/p}$, and $L_p(I)$ denotes
the $L_p$ space on a measurable subset $I\subset[0,1)$ with respect to Lebesgue
measure. More generally, if $\mathcal{K}$ is a separable Hilbert space with
inner product $\langle\cdot,\cdot\rangle_{\mathcal{K}}$ and norm
$\|\cdot\|_{\mathcal{K}}$, then for $1\leq p<\infty$ the Bochner space
$L_p(X;\mathcal{K})$ consists of all strongly measurable functions
$H\colon X\to\mathcal{K}$ with finite norm
\begin{align*}
\|H\|_{L_p(X;\mathcal{K})}
:=\Bigl(\int_X\|H(x)\|_{\mathcal{K}}^p\,d\mathbb{P}(x)\Bigr)^{1/p}.
\end{align*}
In particular, on the product probability space
$(X\times[0,1),\mathbb{P}\otimes\lambda)$ we have
\begin{align*}
\|H\|_{L_2(X\times[0,1);\mathcal{K})}
:=\Bigl(\int_X\int_0^1\|H(x,y)\|_{\mathcal{K}}^2\,dy\,d\mathbb{P}(x)\Bigr)^{1/2},
\end{align*}
and analogously for $L_2(I;\mathcal{K})$ on an interval $I\subset[0,1)$ and
$L_2([0,1)^n;\mathcal{K})$ on $[0,1)^n$.

Every $x\in[0,1)$ has a binary expansion
\begin{align*}
x=\sum_{k=0}^\infty x_k2^{-k-1}\qquad(x_k\in\{0,1\}),
\end{align*}
where we choose the terminating expansion whenever $x$ is a dyadic rational.
The dyadic addition $\dot+$ on $[0,1)$ is defined coordinatewise modulo $2$ by
\begin{align*}
x\dot+y:=\sum_{k=0}^\infty|x_k-y_k|\,2^{-k-1},
\end{align*}
which lies in $[0,1)$ with binary digits $|x_k-y_k|$ off a Lebesgue null set in
$[0,1)^2$. For integers $m=\sum_{k=0}^\infty m_k2^k$ and $n=\sum_{k=0}^\infty n_k2^k$ in
$\mathbb{N}$ ($m_k,n_k\in\{0,1\}$), we write
\begin{align*}
m\oplus n:=\sum_{k=0}^\infty|m_k-n_k|\,2^k
\end{align*}
for their bitwise addition modulo $2$. The $k$-th Rademacher function is
$r_k(x):=(-1)^{x_k}$ ($k\in\mathbb{N}$), and the $n$-th Walsh--Paley function
is $w_n(x):=\prod_{k=0}^\infty r_k(x)^{n_k}$. The system
$\{w_n\}_{n\in\mathbb{N}}$ is an orthonormal basis of $L_2[0,1)$ satisfying the
multiplicative identities
\begin{align*}
w_n(x\dot+y)=w_n(x)w_n(y),\qquad w_{m\oplus n}(x)=w_m(x)w_n(x)
\end{align*}
for all $m,n\in\mathbb{N}$ and almost all $x,y\in[0,1)$ (off a Lebesgue null
set). For $k\in\mathbb{N}$, let
$\mathcal{D}_k:=\{[m2^{-k},(m+1)2^{-k}):0\leq m<2^k\}$ be the set of dyadic
intervals of length $2^{-k}$ in $[0,1)$, let
$\mathcal{D}:=\bigcup_{k=0}^{\infty}\mathcal{D}_k$, and for $J\in\mathcal{D}_k$
write $k(J):=k$.

For $n=\sum_{k=0}^\infty n_k2^k\in\mathbb{N}$ and $l\in\mathbb{N}$, we write
\begin{align*}
n^{(l)}:=\sum_{k=l}^\infty n_k2^k
\end{align*}
for the truncation of $n$ to bits at positions $\geq l$. For an integer
$m\geq1$, let $\ell(m):=\max\{k\in\mathbb{N}:m_k=1\}$ denote the index of the
highest nonzero binary digit of $m$, so that $2^{\ell(m)}\leq m<2^{\ell(m)+1}$.
For any finite subset $S\subset\mathbb{N}$ and $g\in L_1[0,1)$, define the
Walsh frequency projection
\begin{align*}
P_S(g):=\sum_{j\in S}\widehat g(j)\,w_j
\end{align*}
(with $P_\emptyset:=0$; when intervals $[i,j)$ appear as subscripts of $P_S$,
they are identified with their integer points $[i,j)\cap\mathbb{N}$). In
particular, $s_n(g)=P_{[0,n)}(g)$, $\mathbb{E}_k(g)=s_{2^k}(g)=P_{[0,2^k)}(g)$
is the conditional expectation with respect to $\sigma(\mathcal{D}_k)$,
$P_{[2^k,2^{k+1})}(g)=\mathbb{E}_{k+1}(g)-\mathbb{E}_k(g)$ is the
$k$-th dyadic martingale difference operator, and
$M(g):=\sup_{k\in\mathbb{N}}\mathbb{E}_k(|g|)$ is the dyadic
Hardy--Littlewood maximal function. When acting on functions of several
variables, superscripts indicate the variable in which a one-dimensional
operator acts (for example, $P^{(x_j)}_S$, $s^{(x)}_n$, $s^{(x)}_*$,
$\mathbb{E}^{(y)}_k$, and $M^{(y)}$).

For any integer $q\geq1$, define the bit-spacing and
bit-extraction maps on $\mathbb{N}$ and $[0,1)$ by
\begin{align*}
\tau_q(n):=\sum_{j=0}^\infty n_j2^{qj},\qquad
\tau^q(m):=\sum_{j=0}^\infty m_{qj}2^j\qquad(n,m\in\mathbb{N}),
\end{align*}
and
\begin{align*}
\zeta_q(t):=\sum_{j=0}^\infty t_j2^{-qj-1},\qquad
\zeta^q(z):=\sum_{j=0}^\infty z_{qj}2^{-j-1}\qquad(t,z\in[0,1)).
\end{align*}
Notice that $\tau^q(\tau_q(n))=n$, $\zeta^q(\zeta_q(t))=t$, and both
$\zeta_q$ and $\zeta^q$ are group homomorphisms with respect to $\dot+$ off a
Lebesgue null set. By definition, the binary digits of $\zeta_q(t)$
satisfy $(\zeta_q(t))_{qj}=t_j$ for all $j\in\mathbb{N}$ and $(\zeta_q(t))_i=0$
whenever $q\nmid i$, so $r_{qj}(\zeta_q(t))=r_j(t)$ and $r_i(\zeta_q(t))=1$ for
$q\nmid i$. Similarly, for almost all $z\in[0,1)$, $(\zeta^q(z))_j=z_{qj}$, so
$r_j(\zeta^q(z))=r_{qj}(z)$ for all $j\in\mathbb{N}$. Expanding the Walsh
functions in Rademacher functions therefore yields
\begin{align}
w_m\bigl(\zeta_q(t)\bigr)
&=\prod_{i=0}^\infty r_i\bigl(\zeta_q(t)\bigr)^{m_i}
=\prod_{j=0}^\infty r_j(t)^{m_{qj}}
=w_{\tau^q(m)}(t),\notag\\
w_n\bigl(\zeta^q(z)\bigr)
&=\prod_{j=0}^\infty r_j\bigl(\zeta^q(z)\bigr)^{n_j}
=\prod_{j=0}^\infty r_{qj}(z)^{n_j}
=w_{\tau_q(n)}(z)\label{e2.1}
\end{align}
for all $m,n\in\mathbb{N}$ and almost all $t,z\in[0,1)$ (off a Lebesgue null
set).

For $n\in\mathbb{N}$, $k\in\mathbb{N}$, and $q\geq1$,
define the dyadic frequency interval
\begin{align*}
I^{(q)}_k(n):=\bigl(\tau_q(n)\bigr)^{(qk+1)}+[0,2^{qk}),
\end{align*}
and write $I_k(n):=I^{(1)}_k(n)=n^{(k+1)}+[0,2^k)$. Because every bit of
$\tau_q(n)$ at a position not divisible by $q$ equals $0$, for
every $l\in\mathbb{N}$ we have
$(\tau_q(n))^{(q(l+1))}=(\tau_q(n))^{(ql+1)}$, and therefore
\begin{align*}
\bigl(\tau_q(n)\bigr)^{(ql)}
=\bigl(\tau_q(n)\bigr)^{(ql+1)}+n_l2^{ql}
=\bigl(\tau_q(n)\bigr)^{(q(l+1))}+n_l2^{ql}.
\end{align*}
Hence the interval $[(\tau_q(n))^{(q(l+1))},(\tau_q(n))^{(ql)})$ equals
$I^{(q)}_l(n)$ when $n_l=1$ and is empty when $n_l=0$. Since
$(\tau_q(n))^{(qk)}\leq(\tau_q(n))^{(q(k-1))}\leq\dots\leq(\tau_q(n))^{(0)}=\tau_q(n)$,
telescoping yields the exact disjoint decomposition
\begin{align}\label{e2.2}
\bigl[\bigl(\tau_q(n)\bigr)^{(qk)},\,\tau_q(n)\bigr)
=\bigcup_{l=0}^{k-1}\bigl[\bigl(\tau_q(n)\bigr)^{(q(l+1))},\,\bigl(\tau_q(n)\bigr)^{(ql)}\bigr)
=\bigcup_{\substack{0\leq l<k\\n_l=1}}I^{(q)}_l(n)
\end{align}
for every $k\in\mathbb{N}$. Choosing $k$ large enough so that $2^k>n$ gives
$(\tau_q(n))^{(qk)}=0$ and hence
$[0,\tau_q(n))=\bigcup_{l\in\mathbb{N}:\,n_l=1}I^{(q)}_l(n)$.

The next lemma shows that a single measure-preserving bijection
$\Phi_{q,s}$, independent of $n$ and $l$, transforms the product of $s$
one-dimensional projections $P^{(x_i)}_{I_l(n)}$ and one projection
$P^{(y_0)}_{I^{(q)}_l(n)}$ into a single one-dimensional projection
$P_{I^{(q+s)}_l(n)}$.

\begin{lemma}[Bit-interlacing transformation]\label{l2.1}
Let $q\geq1$ and $s\geq0$ be integers. There exists a
measure-preserving bijection
$\Phi_{q,s}\colon[0,1)^s\times[0,1)\to[0,1)$ (defined off a
Lebesgue null set) such that for every $n\in\mathbb{N}$, every $l\in\mathbb{N}$
with $n_l=1$, every $f\in L_1([0,1)^{s+1})$, and almost every
$(x_1,\dots,x_s,y_0)\in[0,1)^{s+1}$,
\begin{align}\label{e2.3}
\Bigl(\Bigl(\prod_{i=1}^sP^{(x_i)}_{I_l(n)}\Bigr)
P^{(y_0)}_{I^{(q)}_l(n)}(f)\Bigr)(x_1,\dots,x_s,y_0)
=\Bigl(P_{I^{(q+s)}_l(n)}
\bigl(f\circ\Phi_{q,s}^{-1}\bigr)\Bigr)
\bigl(\Phi_{q,s}(x_1,\dots,x_s,y_0)\bigr).
\end{align}
In particular, for any integers $d\geq1$ and $k\in\mathbb{N}$,
every $n\in\mathbb{N}$, every $f\in L_1([0,1)^d)$, and almost every
$(x_1,\dots,x_d)\in[0,1)^d$, the bijection
$\Phi_{1,d-1}\colon[0,1)^d\to[0,1)$ satisfies
\begin{align}
&\Bigl(\sum_{\substack{0\leq l<k\\n_l=1}}\prod_{j=1}^d
P^{(x_j)}_{I_l(n)}(f)\Bigr)(x_1,\dots,x_d)\notag\\
&\qquad=\Bigl(P_{[(\tau_d(n))^{(dk)},\,\tau_d(n))}
\bigl(f\circ\Phi_{1,d-1}^{-1}\bigr)\Bigr)\bigl(\Phi_{1,d-1}(x_1,\dots,x_d)\bigr)\label{e2.4}
\end{align}
and
\begin{align*}
\Bigl(\sum_{l\in\mathbb{N}:\,n_l=1}\prod_{j=1}^d
P^{(x_j)}_{I_l(n)}(f)\Bigr)(x_1,\dots,x_d)
=\Bigl(s_{\tau_d(n)}
\bigl(f\circ\Phi_{1,d-1}^{-1}\bigr)\Bigr)\bigl(\Phi_{1,d-1}(x_1,\dots,x_d)\bigr).
\end{align*}
\end{lemma}

\begin{proof}
If $s=0$, we simply set $\Phi_{q,0}:=\mathrm{id}_{[0,1)}$. Assume
$s\geq1$. We define $\Phi_{q,s}\colon[0,1)^s\times[0,1)\to[0,1)$
by setting $\Phi_{q,s}(x_1,\dots,x_s,y_0):=\widetilde y_0$ as the
composition of two measure-preserving bijections (off a Lebesgue null set).
First, shear the last coordinate by setting
\begin{align*}
y^*_0:=y_0\dot+\zeta_q(x_1\dot+\dots\dot+x_s).
\end{align*}
Second, interlace the $q$ bits per scale of $y^*_0$ with the $s$
bits per scale of $(x_1,\dots,x_s)$ by defining the binary digits of
$\widetilde y_0$ for every $j\in\mathbb{N}$ via
\begin{align*}
(\widetilde y_0)_{(q+s)j+k}:=(y^*_0)_{qj+k}\quad(0\leq k<q),\qquad
(\widetilde y_0)_{(q+s)j+q+i-1}:=(x_i)_j\quad(1\leq i\leq s).
\end{align*}
The first map $(x_1,\dots,x_s,y_0)\mapsto(x_1,\dots,x_s,y^*_0)$ is a
measure-preserving bijection of $[0,1)^{s+1}$ onto itself (off a Lebesgue null
set): for fixed $(x_1,\dots,x_s)$, it is a dyadic translation in $y_0$, which
preserves Lebesgue measure on $[0,1)$, and hence on $[0,1)^{s+1}$ by Fubini's
theorem. The second map $(x_1,\dots,x_s,y^*_0)\mapsto\widetilde y_0$ is a
measure-preserving bijection from $[0,1)^{s+1}$ onto $[0,1)$ (off a Lebesgue
null set), because for every $k\in\mathbb{N}$ it maps dyadic boxes of side
lengths $2^{-k},\dots,2^{-k},2^{-qk}$ bijectively onto dyadic intervals of
length $2^{-(q+s)k}$.

By linearity and density, it suffices to verify \eqref{e2.3} on Walsh
functions of the form
$f(x_1,\dots,x_s,y_0):=w_{m_1}(x_1)\cdots w_{m_s}(x_s)\,w_{m_0}(y_0)$ with
$(m_1,\dots,m_s,m_0)\in\mathbb{N}^{s+1}$. Write
$j_0:=\tau^q(m_0)\in\mathbb{N}$, and define $m^*\in\mathbb{N}$ by
its binary digits for $j\in\mathbb{N}$:
\begin{align*}
m^*_{(q+s)j+k}:=(m_0)_{qj+k}\quad(0\leq k<q),\qquad
m^*_{(q+s)j+q+i-1}:=(m_i\oplus j_0)_j\quad(1\leq i\leq s).
\end{align*}
By the definition of $\widetilde y_0=\Phi_{q,s}(x_1,\dots,x_s,y_0)$, we have
$r_{(q+s)j+k}(\widetilde y_0)=r_{qj+k}(y^*_0)$ ($0\leq k<q$) and
$r_{(q+s)j+q+i-1}(\widetilde y_0)=r_j(x_i)$ ($1\leq i\leq s$) for every
$j\in\mathbb{N}$. Expanding $w_{m^*}(\widetilde y_0)$ into blocks of length
$q+s$, substituting the definitions of $\widetilde y_0$ and $m^*$, and then
applying $w_{m_i\oplus j_0}=w_{m_i}w_{j_0}$, the multiplicative identity
$\prod_{i=1}^sw_{j_0}(x_i)=w_{j_0}(x_1\dot+\dots\dot+x_s)$, \eqref{e2.1} with
$j_0=\tau^q(m_0)$, and $y^*_0\dot+\zeta_q(x_1\dot+\dots\dot+x_s)=y_0$, we
obtain
\begin{align*}
&w_{m^*}\bigl(\Phi_{q,s}(x_1,\dots,x_s,y_0)\bigr)
=w_{m^*}(\widetilde y_0)\\
&\qquad=\prod_{j=0}^\infty\Bigl(\prod_{k=0}^{q-1}
r_{(q+s)j+k}(\widetilde y_0)^{m^*_{(q+s)j+k}}\Bigr)
\Bigl(\prod_{i=1}^sr_{(q+s)j+q+i-1}(\widetilde y_0)^{m^*_{(q+s)j+q+i-1}}\Bigr)\\
&\qquad=\Bigl(\prod_{j=0}^\infty\prod_{k=0}^{q-1}
r_{qj+k}(y^*_0)^{(m_0)_{qj+k}}\Bigr)
\Bigl(\prod_{i=1}^s\prod_{j=0}^\infty r_j(x_i)^{(m_i\oplus j_0)_j}\Bigr)\\
&\qquad=w_{m_0}(y^*_0)\prod_{i=1}^sw_{m_i\oplus j_0}(x_i)
=w_{m_0}(y^*_0)\prod_{i=1}^s\bigl(w_{m_i}(x_i)\,w_{j_0}(x_i)\bigr)\\
&\qquad=\Bigl(\prod_{i=1}^sw_{m_i}(x_i)\Bigr)\,w_{m_0}(y^*_0)\,
w_{j_0}(x_1\dot+\dots\dot+x_s)\\
&\qquad=\Bigl(\prod_{i=1}^sw_{m_i}(x_i)\Bigr)\,w_{m_0}(y^*_0)\,
w_{m_0}\bigl(\zeta_q(x_1\dot+\dots\dot+x_s)\bigr)\\
&\qquad=\Bigl(\prod_{i=1}^sw_{m_i}(x_i)\Bigr)\,
w_{m_0}\bigl(y^*_0\dot+\zeta_q(x_1\dot+\dots\dot+x_s)\bigr)\\
&\qquad=w_{m_1}(x_1)\cdots w_{m_s}(x_s)\,w_{m_0}(y_0)
=f(x_1,\dots,x_s,y_0).
\end{align*}
Equivalently, substituting $(x_1,\dots,x_s,y_0)=\Phi_{q,s}^{-1}(\widetilde y_0)$
gives $(f\circ\Phi_{q,s}^{-1})(\widetilde y_0)=w_{m^*}(\widetilde y_0)$ for
almost every $\widetilde y_0\in[0,1)$. Hence, on the right-hand side of
\eqref{e2.3},
\begin{align*}
\Bigl(P_{I^{(q+s)}_l(n)}\bigl(f\circ\Phi_{q,s}^{-1}\bigr)\Bigr)
\bigl(\Phi_{q,s}(x_1,\dots,x_s,y_0)\bigr)
&=\bigl(P_{I^{(q+s)}_l(n)}(w_{m^*})\bigr)
\bigl(\Phi_{q,s}(x_1,\dots,x_s,y_0)\bigr)\\
&=\mathbf{1}_{I^{(q+s)}_l(n)}(m^*)\,
w_{m^*}\bigl(\Phi_{q,s}(x_1,\dots,x_s,y_0)\bigr)\\
&=\mathbf{1}_{I^{(q+s)}_l(n)}(m^*)\,f(x_1,\dots,x_s,y_0),
\end{align*}
whereas on the left-hand side of \eqref{e2.3},
\begin{align*}
\Bigl(\Bigl(\prod_{i=1}^sP^{(x_i)}_{I_l(n)}\Bigr)
P^{(y_0)}_{I^{(q)}_l(n)}(f)\Bigr)(x_1,\dots,x_s,y_0)
=\Bigl(\prod_{i=1}^s\mathbf{1}_{I_l(n)}(m_i)\Bigr)\,
\mathbf{1}_{I^{(q)}_l(n)}(m_0)\,f(x_1,\dots,x_s,y_0).
\end{align*}
Therefore, to prove \eqref{e2.3} it remains to show that
$m^*\in I^{(q+s)}_l(n)$ if and only if $m_0\in I^{(q)}_l(n)$ and
$m_i\in I_l(n)$ for all $1\leq i\leq s$.
Now $m^*\in I^{(q+s)}_l(n)=(\tau_{q+s}(n))^{((q+s)l+1)}+[0,2^{(q+s)l})$
holds if and only if:
\begin{enumerate}
\item for every $j>l$, $m^*_{(q+s)j}=n_j$ and $m^*_{(q+s)j+k}=0$ for all
$1\leq k<q+s$;
\item for $j=l$, $m^*_{(q+s)l+k}=0$ for all $0\leq k<q+s$.
\end{enumerate}
By the definition of $m^*$, the conditions on the indices
$(q+s)j+k$ ($0\leq k<q$, $j\geq l$) hold if and only if
$(m_0)_{qj}=n_j$ for $j>l$, $(m_0)_{qj+k}=0$ for $j>l$ and $1\leq k<q$, and
$(m_0)_{ql+k}=0$ for $0\leq k<q$; that is, if and only if
$m_0\in I^{(q)}_l(n)$. In that case $(j_0)_j=n_j$ for all $j>l$ and
$(j_0)_l=0$. The remaining conditions on the indices
$(q+s)j+q+i-1$ ($1\leq i\leq s$, $j\geq l$) state that $(m_i\oplus j_0)_j=0$
for all $j\geq l$, which is equivalent to $(m_i)_j=n_j$ for all $j>l$ and
$(m_i)_l=0$, i.e., $m_i\in I_l(n)$ for all $1\leq i\leq s$. This proves
\eqref{e2.3}. Finally, setting $q=1$ and $s=d-1$ (with $y_0=x_d$) and
summing \eqref{e2.3} over $0\leq l<k$ with $n_l=1$ via \eqref{e2.2} gives
\eqref{e2.4}, and choosing $k$ with $2^k>n$ yields the identity for
$s_{\tau_d(n)}$.
\end{proof}

\section{The Hilbert-space Walsh-tile martingale Bessel inequality}\label{s3}

Fix $K'\geq1$. For $0\leq j\leq K'$, let
\begin{align*}
\mathcal{W}_j:=\bigl\{m+[0,2^j):m\in2^j\mathbb{N}\cap[0,2^{K'})\bigr\}
\end{align*}
be the set of dyadic frequency intervals of length $2^j$ in $[0,2^{K'})$. A
\emph{dyadic rectangle} in $[0,1)\times[0,2^{K'})$ is a product $R=I\times J$
with $I\in\mathcal{D}_{k_I}$ and $J\in\mathcal{W}_{k_J}$
($0\leq k_I\leq k_J\leq K'$); its area is $|I|\,|J|=2^{k_J-k_I}$.
An \emph{area-$1$ dyadic Walsh tile} $P=I_P\times J_P$ satisfies
$k_I=k_J=:k(P)\in\{0,\dots,K'\}$, where
$J_P=m+[0,2^{k(P)})\in\mathcal{W}_{k(P)}$. Its $L_2$-normalized Walsh wave
packet is
\begin{align*}
\varphi_P(y):=|I_P|^{-1/2}\,w_m(y)\,\mathbf{1}_{I_P}(y)\qquad(y\in[0,1)).
\end{align*}

For $0\leq k\leq K'$, let
\begin{align*}
\mathcal{B}_k:=\{I\times J:I\in\mathcal{D}_k,\ J\in\mathcal{W}_k\}
\end{align*}
be the partition of $[0,1)\times[0,2^{K'})$ into $2^{K'}$ area-$1$ tiles of
scale $k$. For $0\leq k\leq K'-1$, let
\begin{align*}
\mathcal{B}^{(2)}_k:=\{I\times J:I\in\mathcal{D}_k,\ J\in\mathcal{W}_{k+1}\}
\end{align*}
be the partition into $2^{K'-1}$ area-$2$ rectangles of scale $(k,k+1)$. Each
area-$2$ rectangle $S=I\times(m+[0,2^{k+1}))\in\mathcal{B}^{(2)}_k$ (with
$I=I_1\cup I_2$ its left and right dyadic halves) partitions horizontally
into two $\mathcal{B}_k$-tiles
\begin{align*}
R_1(S):=I\times\bigl(m+[0,2^k)\bigr),\qquad
R_2(S):=I\times\bigl((m+2^k)+[0,2^k)\bigr),
\end{align*}
and vertically into two $\mathcal{B}_{k+1}$-tiles
\begin{align*}
R'_1(S):=I_1\times\bigl(m+[0,2^{k+1})\bigr),\qquad
R'_2(S):=I_2\times\bigl(m+[0,2^{k+1})\bigr).
\end{align*}

We begin with three lemmas: tile completion, the area-$2$ Hadamard aligned-split
estimate in a Hilbert space $\mathcal{K}$, and the pointwise majorization
invariant across scales.

\begin{lemma}[Tile completion]\label{l3.1}
Let $K'\geq1$, and let $R=I\times J\subset[0,1)\times[0,2^{K'})$ be a dyadic
rectangle of area $2^m$ ($m\in\mathbb{N}$). Every collection
$\mathcal{U}$ of pairwise disjoint area-$1$ dyadic Walsh tiles contained in $R$
extends to a partition of $R$, that is, there exists a collection
$\overline{\mathcal{U}}\supset\mathcal{U}$ of pairwise disjoint area-$1$ dyadic
Walsh tiles such that $\bigcup_{P\in\overline{\mathcal{U}}}P=R$.
\end{lemma}

\begin{proof}
We proceed by induction on $m\in\mathbb{N}$. If $m=0$, then $R$ itself is an
area-$1$ tile, so either $\mathcal{U}=\{R\}$ or $\mathcal{U}=\emptyset$; in
either case $\overline{\mathcal{U}}:=\{R\}$ is a partition of $R$ extending
$\mathcal{U}$.

Assume now that $m\geq1$ and that the lemma holds for all dyadic rectangles of
area $2^{m-1}$. Let $I\in\mathcal{D}_{k_I}$ and $J\in\mathcal{W}_{k_J}$,
so $k_J-k_I=m\geq1$. We distinguish two cases.

First, suppose no tile $P\in\mathcal{U}$ satisfies $I_P=I$. Then every
$P\in\mathcal{U}$ satisfies $I_P\subsetneq I$. Splitting $I=I_1\cup I_2$ into
its left and right dyadic halves ($I_1,I_2\in\mathcal{D}_{k_I+1}$), every
$P\in\mathcal{U}$ lies inside either $R_1:=I_1\times J$ or
$R_2:=I_2\times J$. Both $R_1$ and $R_2$ are dyadic rectangles of area
$2^{m-1}$ (since $k_I+1\leq k_J\leq K'$). Applying the induction
hypothesis to $\mathcal{U}_1:=\{P\in\mathcal{U}:P\subset R_1\}$ in $R_1$ and to
$\mathcal{U}_2:=\{P\in\mathcal{U}:P\subset R_2\}$ in $R_2$ yields the desired
partition $\overline{\mathcal{U}}=\overline{\mathcal{U}}_1\cup\overline{\mathcal{U}}_2$.

Second, suppose some tile $P_0\in\mathcal{U}$ satisfies $I_{P_0}=I$. Then no
tile $P\in\mathcal{U}$ can satisfy $J_P=J$. Indeed, since
$|I_{P_0}|\,|J_{P_0}|=1<2^m=|I|\,|J|$, we have
$J_{P_0}\subsetneq J$, so any $P\in\mathcal{U}$ with $J_P=J$
would be distinct from $P_0$ while satisfying $I_P\subset I=I_{P_0}$ and
$J_{P_0}\subset J=J_P$, yielding
$\emptyset\neq I_P\times J_{P_0}\subset P\cap P_0$ and contradicting
disjointness. Hence every $P\in\mathcal{U}$ satisfies
$J_P\subsetneq J$. Splitting $J=J_1\cup J_2$ into its
lower and upper dyadic halves ($J_1,J_2\in\mathcal{W}_{k_J-1}$),
every $P\in\mathcal{U}$ lies inside either $I\times J_1$ or
$I\times J_2$, both of which are dyadic rectangles of area $2^{m-1}$ (since
$k_J-1\geq k_I\geq0$). Applying the induction hypothesis to both halves
gives $\overline{\mathcal{U}}$.
\end{proof}

Next, introduce the quadratic Bellman function
\begin{align}\label{e3.1}
U(t,M):=M^2-2Mt=(M-t)^2-t^2\qquad(t,M\geq0).
\end{align}
Observe that for every $t\geq0$, the function $M\mapsto U(t,M)$ attains its
minimum at $M=t$ and is nondecreasing on $[t,\infty)$. In particular,
\begin{align}\label{e3.2}
U\bigl(t,\max(s,t)\bigr)\leq U(t,s)\qquad\text{for all }t,s\geq0.
\end{align}
Indeed, if $s\geq t$ then $\max(s,t)=s$ and equality holds, whereas if $s<t$
then $U(t,\max(s,t))=U(t,t)=-t^2\leq(s-t)^2-t^2=U(t,s)$.

\begin{lemma}[Area-$2$ aligned-split step]\label{l3.2}
Let $\mathcal{K}$ be a Hilbert space, let $u_1,u_2,v_1,v_2\in\mathcal{K}$
satisfy
\begin{align}\label{e3.3}
\|u_1\|_{\mathcal{K}}^2+\|u_2\|_{\mathcal{K}}^2
=\|v_1\|_{\mathcal{K}}^2+\|v_2\|_{\mathcal{K}}^2=:t^2
\qquad(t\geq0),
\end{align}
and let $M_1\geq\|u_1\|_{\mathcal{K}}$ and $M_2\geq\|u_2\|_{\mathcal{K}}$ be
nonnegative real numbers. Define
\begin{align}\label{e3.4}
\widetilde M_1:=\begin{cases}
\dfrac{\sqrt{M_1^2+M_2^2}}{t}\,\|v_1\|_{\mathcal{K}},&t>0,\\[6pt]
\sqrt{M_1^2+M_2^2},&t=0,
\end{cases}
\qquad
\widetilde M_2:=\begin{cases}
\dfrac{\sqrt{M_1^2+M_2^2}}{t}\,\|v_2\|_{\mathcal{K}},&t>0,\\[6pt]
0,&t=0.
\end{cases}
\end{align}
Then:
\begin{enumerate}
\item $\widetilde M_1\geq\|v_1\|_{\mathcal{K}}$ and
$\widetilde M_2\geq\|v_2\|_{\mathcal{K}}$;
\item $\widetilde M_1^2+\widetilde M_2^2=M_1^2+M_2^2$;
\item $U(\|v_1\|_{\mathcal{K}},\widetilde M_1)+U(\|v_2\|_{\mathcal{K}},\widetilde M_2)
\leq U(\|u_1\|_{\mathcal{K}},M_1)+U(\|u_2\|_{\mathcal{K}},M_2)$.
\end{enumerate}
\end{lemma}

\begin{proof}
If $t=0$, then $u_1=u_2=v_1=v_2=0$, $\widetilde M_1=\sqrt{M_1^2+M_2^2}$, and
$\widetilde M_2=0$, so parts (1)--(3) hold trivially (with equality in (3),
since both sides equal $M_1^2+M_2^2$).

Assume $t>0$. Since $\sqrt{M_1^2+M_2^2}\geq t$, we have
$\sqrt{M_1^2+M_2^2}/t\geq1$, which immediately gives part (1). To prove (2),
squaring \eqref{e3.4} and using \eqref{e3.3} yields
\begin{align*}
\widetilde M_1^2+\widetilde M_2^2
=\frac{M_1^2+M_2^2}{t^2}\bigl(\|v_1\|_{\mathcal{K}}^2+\|v_2\|_{\mathcal{K}}^2\bigr)
=M_1^2+M_2^2.
\end{align*}
To prove (3), using \eqref{e3.3}, \eqref{e3.4}, and the Cauchy--Schwarz
inequality in $\mathbb{R}^2$, we obtain
\begin{align*}
U(\|v_1\|_{\mathcal{K}},\widetilde M_1)+U(\|v_2\|_{\mathcal{K}},\widetilde M_2)
&=\widetilde M_1^2+\widetilde M_2^2
-2\frac{\sqrt{M_1^2+M_2^2}}{t}
\bigl(\|v_1\|_{\mathcal{K}}^2+\|v_2\|_{\mathcal{K}}^2\bigr)\\
&=M_1^2+M_2^2-2\bigl(M_1^2+M_2^2\bigr)^{1/2}
\bigl(\|u_1\|_{\mathcal{K}}^2+\|u_2\|_{\mathcal{K}}^2\bigr)^{1/2}\\
&\leq M_1^2+M_2^2-2\bigl(M_1\|u_1\|_{\mathcal{K}}+M_2\|u_2\|_{\mathcal{K}}\bigr)\\
&=U(\|u_1\|_{\mathcal{K}},M_1)+U(\|u_2\|_{\mathcal{K}},M_2),
\end{align*}
which completes the proof.
\end{proof}

\begin{lemma}[Pointwise majorization invariant]\label{l3.3}
Let $K'\geq1$, and let $\{a(P)\}$ ($P$ an area-$1$ dyadic Walsh tile in
$[0,1)\times[0,2^{K'})$), $\{M_k(R)\}$ ($0\leq k\leq K'$, $R\in\mathcal{B}_k$),
and $\{\widetilde M_k(R')\}$ ($0\leq k\leq K'-1$, $R'\in\mathcal{B}_{k+1}$) be
nonnegative real numbers satisfying:
\begin{enumerate}
\item $M_k(R)\geq a(R)$ for every $0\leq k\leq K'$ and every
$R\in\mathcal{B}_k$;
\item $\widetilde M_k(R'_1(S))^2+\widetilde M_k(R'_2(S))^2
=M_k(R_1(S))^2+M_k(R_2(S))^2$ for every $0\leq k\leq K'-1$ and every
$S\in\mathcal{B}^{(2)}_k$;
\item $M_{k+1}(R')\geq\widetilde M_k(R')$ for every $0\leq k\leq K'-1$ and
every $R'\in\mathcal{B}_{k+1}$.
\end{enumerate}
Then for every $k\in\{0,\dots,K'\}$, every union $V$ of tiles in
$\mathcal{B}_k$, and every partition $\mathcal{U}_V$ of $V$ into area-$1$
dyadic Walsh tiles $P$ satisfying $k(P)\leq k$,
\begin{align}\label{e3.5}
\sum_{P\in\mathcal{U}_V}a(P)^2
\leq\sum_{\substack{R\in\mathcal{B}_k\\R\subset V}}M_k(R)^2.
\end{align}
\end{lemma}

\begin{proof}
We proceed by induction on $k=0,1,\dots,K'$. For $k=0$, the only possible
partition is $\mathcal{U}_V=\{R\in\mathcal{B}_0:R\subset V\}$, so \eqref{e3.5}
follows from assumption (1).

Assume \eqref{e3.5} holds at level $k$ ($0\leq k\leq K'-1$), let $V$ be a union
of tiles in $\mathcal{B}_{k+1}$, and let $\mathcal{U}_V$ be a partition of $V$
into area-$1$ tiles with $k(P)\leq k+1$. Split
\begin{align*}
\mathcal{U}_V
=\Bigl(\mathcal{U}_V\cap\bigcup_{l=0}^k\mathcal{B}_l\Bigr)
\cup\bigl(\mathcal{U}_V\cap\mathcal{B}_{k+1}\bigr),
\qquad
V=V_1\cup V_2,
\end{align*}
where
\begin{align*}
V_1:=\bigcup_{P\in\mathcal{U}_V\cap\bigcup_{l=0}^k\mathcal{B}_l}P,
\qquad
V_2:=\bigcup_{P\in\mathcal{U}_V\cap\mathcal{B}_{k+1}}P.
\end{align*}

We claim that $V_1$ is a union of area-$2$ rectangles in $\mathcal{B}^{(2)}_k$.
Indeed, suppose $S=I_S\times J_S\in\mathcal{B}^{(2)}_k$ meets $V_1$. Then
$S\cap P\neq\emptyset$ for some $P=I_P\times J_P\in\mathcal{U}_V\cap\bigcup_{l=0}^k\mathcal{B}_l$.
Because $k(P)\leq k$, we have $|I_S|=2^{-k}\leq2^{-k(P)}=|I_P|$ and
$|J_P|=2^{k(P)}<2^{k+1}=|J_S|$, so dyadic nesting gives $I_S\subset I_P$ and
$J_P\subset J_S$. Consequently, both $\mathcal{B}_{k+1}$-halves
$R'_i(S)=I_{S,i}\times J_S$ ($i=1,2$) satisfy
\begin{align*}
\emptyset\neq I_{S,i}\times J_P\subset R'_i(S)\cap P.
\end{align*}
Since $P\subset V$ and $V$ is a union of $\mathcal{B}_{k+1}$-tiles, both
$R'_1(S)$ and $R'_2(S)$ must be contained in $V$. Furthermore, neither
$R'_1(S)$ nor $R'_2(S)$ can belong to $\mathcal{U}_V\cap\mathcal{B}_{k+1}$, because both meet
$P\in\mathcal{U}_V\cap\bigcup_{l=0}^k\mathcal{B}_l$ and $\mathcal{U}_V$ is pairwise disjoint. Hence
$R'_1(S),R'_2(S)\subset V\setminus V_2=V_1$, so
$S=R'_1(S)\cup R'_2(S)\subset V_1$, proving the claim.

Since each $S\in\mathcal{B}^{(2)}_k$ splits into two tiles
$R_1(S),R_2(S)\in\mathcal{B}_k$ and also into two tiles
$R'_1(S),R'_2(S)\in\mathcal{B}_{k+1}$, it follows that $V_1$ is a union of
$\mathcal{B}_k$-tiles. Applying the induction hypothesis \eqref{e3.5} to
$(V_1,\mathcal{U}_V\cap\bigcup_{l=0}^k\mathcal{B}_l)$, then using assumptions (2) and (3) on each
$S\subset V_1$, and using assumption (1) on $V_2$, we obtain
\begin{align*}
\sum_{P\in\mathcal{U}_V}a(P)^2
&\leq\sum_{\substack{S\in\mathcal{B}^{(2)}_k\\S\subset V_1}}
\bigl(M_k(R_1(S))^2+M_k(R_2(S))^2\bigr)
+\sum_{P\in\mathcal{U}_V\cap\mathcal{B}_{k+1}}M_{k+1}(P)^2\\
&=\sum_{\substack{S\in\mathcal{B}^{(2)}_k\\S\subset V_1}}
\bigl(\widetilde M_k(R'_1(S))^2+\widetilde M_k(R'_2(S))^2\bigr)
+\sum_{\substack{R'\in\mathcal{B}_{k+1}\\R'\subset V_2}}M_{k+1}(R')^2\\
&\leq\sum_{\substack{R'\in\mathcal{B}_{k+1}\\R'\subset V}}M_{k+1}(R')^2,
\end{align*}
which completes the induction.
\end{proof}

We now prove the sharp Hilbert-space-valued Walsh-tile martingale Bessel
inequality.

\begin{theorem}[Walsh-tile martingale Bessel inequality]\label{t3.4}
Let $K'\geq1$, let $(X,\mathcal{F},\mathbb{P})$ be a probability space with a
filtration
$\mathcal{F}_0\subset\mathcal{F}_1\subset\dots\subset\mathcal{F}_{K'}\subset\mathcal{F}$
and conditional expectations $\mathbb{E}_k:=\mathbb{E}[\,\cdot\mid\mathcal{F}_k]$,
let $\mathcal{K}$ be a separable Hilbert space, and let
$H\in L_2(X\times[0,1);\mathcal{K})$. For each area-$1$ dyadic Walsh tile
$P\subset[0,1)\times[0,2^{K'})$, set
\begin{align*}
c_P(x):=\int_0^1H(x,y)\,\varphi_P(y)\,dy\qquad(x\in X).
\end{align*}
Then
\begin{align}\label{e3.6}
\int_X\max_{\mathcal{U}}\sum_{P\in\mathcal{U}}
\bigl\|\mathbb{E}_{k(P)}(c_P)(x)\bigr\|_{\mathcal{K}}^2\,d\mathbb{P}(x)
\leq4\,\|H\|_{L_2(X\times[0,1);\mathcal{K})}^2,
\end{align}
where the maximum is taken over all collections $\mathcal{U}$ of pairwise
disjoint area-$1$ dyadic Walsh tiles in $[0,1)\times[0,2^{K'})$. Moreover, the
constant $4$ is sharp uniformly in $K'$ (as $K'\to\infty$).
\end{theorem}

\begin{proof}
For each fixed $0\leq k\leq K'$, the wave packets
$\{\varphi_R:R\in\mathcal{B}_k\}$ form an orthonormal basis of the
$2^{K'}$-dimensional subspace
$\mathrm{span}\{w_n:0\leq n<2^{K'}\}\subset L_2[0,1)$. Fix
$0\leq k\leq K'-1$ and $S=I\times(m+[0,2^{k+1}))\in\mathcal{B}^{(2)}_k$,
and let $I_1,I_2\in\mathcal{D}_{k+1}$ denote the left and right dyadic
halves of $I$. Since
$m\in2^{k+1}\mathbb{N}$ has $m_k=0$, we have $w_{m+2^k}=r_kw_m$.
Moreover, $|I_1|^{-1/2}=|I_2|^{-1/2}=\sqrt2\,|I|^{-1/2}$,
$\mathbf{1}_I=\mathbf{1}_{I_1}+\mathbf{1}_{I_2}$, and
$r_k\mathbf{1}_I=\mathbf{1}_{I_1}-\mathbf{1}_{I_2}$, so
substituting into the definition of $\varphi_P$ gives the exact
$2\times2$ Hadamard relations
\begin{align*}
\varphi_{R_1(S)}=\frac{\varphi_{R'_1(S)}+\varphi_{R'_2(S)}}{\sqrt{2}},\qquad
\varphi_{R_2(S)}=\frac{\varphi_{R'_1(S)}-\varphi_{R'_2(S)}}{\sqrt{2}}.
\end{align*}
Hence, for almost every $x\in X$,
\begin{align*}
\mathbb{E}_k(c_{R_1(S)})(x)
&=\frac{\mathbb{E}_k(c_{R'_1(S)})(x)+\mathbb{E}_k(c_{R'_2(S)})(x)}{\sqrt2},\\
\mathbb{E}_k(c_{R_2(S)})(x)
&=\frac{\mathbb{E}_k(c_{R'_1(S)})(x)-\mathbb{E}_k(c_{R'_2(S)})(x)}{\sqrt2}.
\end{align*}
Applying the parallelogram law in the Hilbert space $\mathcal{K}$ yields
\begin{align}\label{e3.7}
\bigl\|\mathbb{E}_k(c_{R_1(S)})(x)\bigr\|_{\mathcal{K}}^2
+\bigl\|\mathbb{E}_k(c_{R_2(S)})(x)\bigr\|_{\mathcal{K}}^2
=\bigl\|\mathbb{E}_k(c_{R'_1(S)})(x)\bigr\|_{\mathcal{K}}^2
+\bigl\|\mathbb{E}_k(c_{R'_2(S)})(x)\bigr\|_{\mathcal{K}}^2
\end{align}
for every $0\leq k\leq K'-1$, every $S\in\mathcal{B}^{(2)}_k$, and
almost every $x\in X$.

We recursively construct nonnegative $\mathcal{F}_k$-measurable scalar
functions $M_k(\cdot,R)\in L_2(X)$ ($R\in\mathcal{B}_k$, $0\leq k\leq K'$)
satisfying $M_k(x,R)\geq\|\mathbb{E}_k(c_R)(x)\|_{\mathcal{K}}$ almost
everywhere and
\begin{align}\label{e3.8}
\int_X\sum_{R\in\mathcal{B}_k}
U\bigl(\|\mathbb{E}_k(c_R)(x)\|_{\mathcal{K}},\,M_k(x,R)\bigr)\,d\mathbb{P}(x)
\leq0.
\end{align}
At $k=0$, set $M_0(x,R):=\|\mathbb{E}_0(c_R)(x)\|_{\mathcal{K}}\in L_2(X)$.
By \eqref{e3.1},
\begin{align*}
\int_X\sum_{R\in\mathcal{B}_0}
U\bigl(\|\mathbb{E}_0(c_R)(x)\|_{\mathcal{K}},\,M_0(x,R)\bigr)\,d\mathbb{P}(x)
=-\int_X\sum_{R\in\mathcal{B}_0}
\bigl\|\mathbb{E}_0(c_R)(x)\bigr\|_{\mathcal{K}}^2\,d\mathbb{P}(x)\leq0,
\end{align*}
so \eqref{e3.8} holds at $k=0$.

Assume that $M_k(\cdot,R)\in L_2(X)$ has been constructed for a given
$0\leq k\leq K'-1$ with $M_k(x,R)\geq\|\mathbb{E}_k(c_R)(x)\|_{\mathcal{K}}$ almost
everywhere and \eqref{e3.8} satisfied. For each
$S\in\mathcal{B}^{(2)}_k$, define $\widetilde M_k(x,R'_1(S))$ and
$\widetilde M_k(x,R'_2(S))$ everywhere on $X$ by \eqref{e3.4} using
$M_i=M_k(x,R_i(S))$, $u_i=\mathbb{E}_k(c_{R_i(S)})(x)$,
$v_i=\mathbb{E}_k(c_{R'_i(S)})(x)$ ($i=1,2$), and
$t=(\|\mathbb{E}_k(c_{R'_1(S)})(x)\|_{\mathcal{K}}^2+\|\mathbb{E}_k(c_{R'_2(S)})(x)\|_{\mathcal{K}}^2)^{1/2}$.
Then $\widetilde M_k(\cdot,R'_i(S))$ is nonnegative and
$\mathcal{F}_k$-measurable everywhere on $X$. For almost every $x\in X$, \eqref{e3.7}
ensures that \eqref{e3.3} holds, so \cref{l3.2}(1)--(3) yield
$\widetilde M_k(x,R'_i(S))\geq\|\mathbb{E}_k(c_{R'_i(S)})(x)\|_{\mathcal{K}}$
($i=1,2$), exact $\ell_2$ conservation
\begin{align}\label{e3.9}
\widetilde M_k(x,R'_1(S))^2+\widetilde M_k(x,R'_2(S))^2
=M_k(x,R_1(S))^2+M_k(x,R_2(S))^2
\end{align}
(which also ensures $\widetilde M_k(\cdot,R'_i(S))\in L_2(X)$), and
\begin{align}\label{e3.10}
&U\bigl(\|\mathbb{E}_k(c_{R'_1(S)})(x)\|_{\mathcal{K}},\,\widetilde M_k(x,R'_1(S))\bigr)
+U\bigl(\|\mathbb{E}_k(c_{R'_2(S)})(x)\|_{\mathcal{K}},\,\widetilde M_k(x,R'_2(S))\bigr)\notag\\
&\qquad\leq U\bigl(\|\mathbb{E}_k(c_{R_1(S)})(x)\|_{\mathcal{K}},\,M_k(x,R_1(S))\bigr)
+U\bigl(\|\mathbb{E}_k(c_{R_2(S)})(x)\|_{\mathcal{K}},\,M_k(x,R_2(S))\bigr).
\end{align}
Now define the $\mathcal{F}_{k+1}$-measurable update on each
$R'\in\mathcal{B}_{k+1}$ by
\begin{align*}
M_{k+1}(x,R'):=\max\bigl(\widetilde M_k(x,R'),\,\|\mathbb{E}_{k+1}(c_{R'})(x)\|_{\mathcal{K}}\bigr).
\end{align*}
Clearly $M_{k+1}(x,R')\geq\|\mathbb{E}_{k+1}(c_{R'})(x)\|_{\mathcal{K}}$, and
$M_{k+1}(\cdot,R')\in L_2(X)$ because
\begin{align*}
M_{k+1}(x,R')^2
\leq\widetilde M_k(x,R')^2+\|\mathbb{E}_{k+1}(c_{R'})(x)\|_{\mathcal{K}}^2.
\end{align*}
Moreover, by \eqref{e3.2}, the $\mathcal{F}_k$-measurability of
$\widetilde M_k(\cdot,R')\geq0$, and the conditional Jensen inequality in
$\mathcal{K}$, which gives
\begin{align*}
\mathbb{E}_k\bigl(\|\mathbb{E}_{k+1}(c_{R'})\|_{\mathcal{K}}\bigr)
\geq\bigl\|\mathbb{E}_k\bigl(\mathbb{E}_{k+1}(c_{R'})\bigr)\bigr\|_{\mathcal{K}}
=\|\mathbb{E}_k(c_{R'})\|_{\mathcal{K}},
\end{align*}
we obtain
\begin{align*}
&\int_XU\bigl(\|\mathbb{E}_{k+1}(c_{R'})(x)\|_{\mathcal{K}},\,M_{k+1}(x,R')\bigr)\,d\mathbb{P}(x)\\
&\qquad\leq\int_X\bigl(\widetilde M_k(x,R')^2
-2\widetilde M_k(x,R')\,\|\mathbb{E}_{k+1}(c_{R'})(x)\|_{\mathcal{K}}\bigr)\,d\mathbb{P}(x)\\
&\qquad=\int_X\bigl(\widetilde M_k(x,R')^2
-2\widetilde M_k(x,R')\,\mathbb{E}_k(\|\mathbb{E}_{k+1}(c_{R'})\|_{\mathcal{K}})(x)\bigr)\,d\mathbb{P}(x)\\
&\qquad\leq\int_XU\bigl(\|\mathbb{E}_k(c_{R'})(x)\|_{\mathcal{K}},\,\widetilde M_k(x,R')\bigr)\,d\mathbb{P}(x).
\end{align*}
Summing this inequality over $R'\in\mathcal{B}_{k+1}$, pairing the terms
$R'_1(S),R'_2(S)$ for each $S\in\mathcal{B}^{(2)}_k$, and applying
\eqref{e3.10} and \eqref{e3.8} at level $k$ yields
\begin{align*}
&\int_X\sum_{R'\in\mathcal{B}_{k+1}}
U\bigl(\|\mathbb{E}_{k+1}(c_{R'})(x)\|_{\mathcal{K}},\,M_{k+1}(x,R')\bigr)\,d\mathbb{P}(x)\\
&\qquad\leq\int_X\sum_{S\in\mathcal{B}^{(2)}_k}\sum_{i=1}^2
U\bigl(\|\mathbb{E}_k(c_{R'_i(S)})(x)\|_{\mathcal{K}},\,\widetilde M_k(x,R'_i(S))\bigr)\,d\mathbb{P}(x)\\
&\qquad\leq\int_X\sum_{S\in\mathcal{B}^{(2)}_k}\sum_{i=1}^2
U\bigl(\|\mathbb{E}_k(c_{R_i(S)})(x)\|_{\mathcal{K}},\,M_k(x,R_i(S))\bigr)\,d\mathbb{P}(x)\\
&\qquad=\int_X\sum_{R\in\mathcal{B}_k}
U\bigl(\|\mathbb{E}_k(c_R)(x)\|_{\mathcal{K}},\,M_k(x,R)\bigr)\,d\mathbb{P}(x)
\leq0,
\end{align*}
which is \eqref{e3.8} at level $k+1$.

At $k=K'$, \eqref{e3.8} states that
\begin{align*}
\int_X\sum_{R\in\mathcal{B}_{K'}}M_{K'}(x,R)^2\,d\mathbb{P}(x)
&\leq2\int_X\sum_{R\in\mathcal{B}_{K'}}
M_{K'}(x,R)\,\|\mathbb{E}_{K'}(c_R)(x)\|_{\mathcal{K}}\,d\mathbb{P}(x)\\
&\leq2\Bigl(\int_X\sum_{R\in\mathcal{B}_{K'}}M_{K'}(x,R)^2\,d\mathbb{P}(x)\Bigr)^{1/2}\\
&\qquad\times\Bigl(\int_X\sum_{R\in\mathcal{B}_{K'}}
\|\mathbb{E}_{K'}(c_R)(x)\|_{\mathcal{K}}^2\,d\mathbb{P}(x)\Bigr)^{1/2}
\end{align*}
by the Cauchy--Schwarz inequality over $X\times\mathcal{B}_{K'}$.
Dividing by the square root of the left-hand side (if nonzero, otherwise
\eqref{e3.11} is trivial), squaring, and using the $L_2$-contractivity of
$\mathbb{E}_{K'}$ on $L_2(X;\mathcal{K})$ together with Bessel's inequality
for the orthonormal system $\{\varphi_R:R\in\mathcal{B}_{K'}\}$ in
$L_2[0,1)$ (applied to $H(x,\cdot)\in L_2([0,1);\mathcal{K})$), we deduce that
\begin{align}\label{e3.11}
\int_X\sum_{R\in\mathcal{B}_{K'}}M_{K'}(x,R)^2\,d\mathbb{P}(x)
\leq4\int_X\sum_{R\in\mathcal{B}_{K'}}\|\mathbb{E}_{K'}(c_R)(x)\|_{\mathcal{K}}^2\,d\mathbb{P}(x)
\leq4\,\|H\|_{L_2(X\times[0,1);\mathcal{K})}^2.
\end{align}

Now fix $x\in X$ (outside a $\mathbb{P}$-null set). By construction, the
nonnegative numbers $a(P):=\|\mathbb{E}_{k(P)}(c_P)(x)\|_{\mathcal{K}}$,
$M_k(x,R)$, and $\widetilde M_k(x,R')$ satisfy assumptions (1)--(3) of
\cref{l3.3}: assumption (1) holds since
$M_k(x,R)\geq\|\mathbb{E}_k(c_R)(x)\|_{\mathcal{K}}=a(R)$ for every
$R\in\mathcal{B}_k$, assumption (2) is \eqref{e3.9}, and assumption (3) holds
since
$M_{k+1}(x,R')=\max(\widetilde M_k(x,R'),\|\mathbb{E}_{k+1}(c_{R'})(x)\|_{\mathcal{K}})
\geq\widetilde M_k(x,R')$. For any collection $\mathcal{U}$ of pairwise
disjoint area-$1$ dyadic Walsh tiles in $V:=[0,1)\times[0,2^{K'})$, by
\cref{l3.1} $\mathcal{U}$ extends to a partition $\overline{\mathcal{U}}$ of
$V=\bigcup_{R\in\mathcal{B}_{K'}}R$ into area-$1$ tiles (all having
$k(P)\leq K'$). Since $\mathcal{U}\subset\overline{\mathcal{U}}$, applying
\cref{l3.3} \eqref{e3.5} at level $k=K'$ with $\mathcal{U}_V=\overline{\mathcal{U}}$
gives
\begin{align*}
\sum_{P\in\mathcal{U}}\|\mathbb{E}_{k(P)}(c_P)(x)\|_{\mathcal{K}}^2
\leq\sum_{P\in\overline{\mathcal{U}}}\|\mathbb{E}_{k(P)}(c_P)(x)\|_{\mathcal{K}}^2
\leq\sum_{R\in\mathcal{B}_{K'}}M_{K'}(x,R)^2.
\end{align*}
Since the right-hand side is independent of $\mathcal{U}$, taking the maximum
over all such collections $\mathcal{U}$, integrating over $X$, and applying
\eqref{e3.11} yields
\begin{align*}
\int_X\max_{\mathcal{U}}\sum_{P\in\mathcal{U}}
\|\mathbb{E}_{k(P)}(c_P)(x)\|_{\mathcal{K}}^2\,d\mathbb{P}(x)
\leq\int_X\sum_{R\in\mathcal{B}_{K'}}M_{K'}(x,R)^2\,d\mathbb{P}(x)
\leq4\,\|H\|_{L_2(X\times[0,1);\mathcal{K})}^2,
\end{align*}
which is \eqref{e3.6}.

To see that the constant $4$ is sharp, take $\mathcal{K}=\mathbb{R}$ and
$H(x,y):=h(x)\mathbf{1}_{[0,1)}(y)$ with $h\in L_2(X)$. Then every tile
$P=I\times[0,2^k)$ ($I\in\mathcal{D}_k$) satisfies $c_P(x)=2^{-k/2}h(x)$. At
each $x\in X$, choose $k(x)\in\{0,\dots,K'\}$ maximizing
$|\mathbb{E}_k(h)(x)|$ and take the collection of pairwise disjoint
tiles $\mathcal{U}(x):=\{I\times[0,2^{k(x)}):I\in\mathcal{D}_{k(x)}\}$. We obtain
\begin{align*}
\sum_{P\in\mathcal{U}(x)}\bigl|\mathbb{E}_{k(P)}(c_P)(x)\bigr|^2
=\sum_{I\in\mathcal{D}_{k(x)}}2^{-k(x)}|\mathbb{E}_{k(x)}(h)(x)|^2
=\max_{0\leq k\leq K'}|\mathbb{E}_k(h)(x)|^2.
\end{align*}
Hence \eqref{e3.6} implies Doob's $L_2$ maximal inequality, whose best
constant is $4$ as $K'\to\infty$.
\end{proof}

\section{Hilbert-space-valued Lacey--Thiele lemmas}\label{s4}

In this section we prove the Hilbert-space-valued version of the
one-dimensional Lacey--Thiele single-tree, density, and size lemmas
\cite{Lacey2000}. Here $\mathcal{K}$ is a finite-dimensional real Hilbert space
with inner product $\langle\cdot,\cdot\rangle_{\mathcal{K}}$ and norm
$\|\cdot\|_{\mathcal{K}}$.

Fix an integer $K_1\geq2$. A \emph{bitile} in
$[0,1)\times[0,2^{K_1})$ is an area-$2$ dyadic rectangle
$P=I_P\times J_P\in\mathcal{B}^{(2)}_k$ ($0\leq k\leq K_1-2$, with $K'=K_1$ in
the notation of \cref{s3}), where $I_P\in\mathcal{D}_k$ and
$J_P=m_P+[0,2^{k+1})\in\mathcal{W}_{k+1}$
($m_P\in2^{k+1}\mathbb{N}\cap[0,2^{K_1})$). Write $k(P):=k$ for the scale of
$P$, and split $J_P$ into its lower and upper halves
\begin{align*}
J_{P,1}:=m_P+[0,2^k),\qquad J_{P,2}:=(m_P+2^k)+[0,2^k),
\end{align*}
with corresponding area-$1$ tiles $P_1:=I_P\times J_{P,1}$ and
$P_2:=I_P\times J_{P,2}$, and lower wave packet
$\varphi_{P_1}(y):=|I_P|^{-1/2}w_{m_P}(y)\mathbf{1}_{I_P}(y)$.

Recall the Fefferman partial order on bitiles: $Q\leq P$ if $I_Q\subset I_P$
and $J_P\subset J_Q$. A \emph{tree} $T$ with top $(I_T,\eta_T)$
($I_T\in\mathcal{D}$, $\eta_T\in\{0,\dots,2^{K_1}-1\}$) is a collection of
bitiles such that $I_P\subset I_T$ and $\eta_T\in J_P$ for every $P\in T$.
Each tree splits disjointly into its up-tree and down-tree:
\begin{align*}
T_u:=\{P\in T:\eta_T\in J_{P,2}\},\qquad
T_d:=\{P\in T:\eta_T\in J_{P,1}\}.
\end{align*}
Note that for any distinct $P,P'\in T_u$, the lower halves $P_1$ and $P'_1$ are
disjoint: if $I_P\cap I_{P'}\neq\emptyset$, say $I_P\subsetneq I_{P'}$, then
$J_{P'}\subsetneq J_P$, and since
$\eta_T\in J_{P,2}\cap J_{P',2}$ we have
$J_{P'}\subset J_{P,2}$, which is disjoint from $J_{P,1}$. By the
same reasoning, the upper halves $\{P_2:P\in T_d\}$ are pairwise disjoint.

Now fix a measurable stopping index $\nu\colon[0,1)\to\{0,\dots,2^{K_1}-1\}$, a
measurable set $E_0\subset[0,1)$, a measurable function
$g\colon[0,1)\to\mathcal{K}$ satisfying
$\|g(y)\|_{\mathcal{K}}\leq\mathbf{1}_{E_0}(y)$, a finite collection
$\mathcal{P}$ of bitiles in $[0,1)\times[0,2^{K_1})$, and an arbitrary family
of vectors $\{c_P\}_{P\in\mathcal{P}}\subset\mathcal{K}$. For each bitile $P$,
set
\begin{align*}
E_0(P):=\{y\in I_P\cap E_0:\nu(y)\in J_P\},\qquad
E_{0,2}(P):=\{y\in I_P\cap E_0:\nu(y)\in J_{P,2}\}.
\end{align*}
For a tree $T\subset\mathcal{P}$ and a subcollection
$\mathcal{P}'\subset\mathcal{P}$, define the tree size, collection size, and
density by
\begin{align*}
\mathrm{size}(T):=\Bigl(\frac1{|I_T|}\sum_{P\in T_u}\|c_P\|_{\mathcal{K}}^2\Bigr)^{1/2},
\qquad
\mathrm{size}(\mathcal{P}'):=\sup_{T\subset\mathcal{P}'}\mathrm{size}(T),
\end{align*}
and
\begin{align*}
\mathrm{dens}(\mathcal{P}'):=\sup_{Q\in\mathcal{P}'}\sup_{P'\geq Q}
\frac{\lambda(E_0(P'))}{|I_{P'}|},
\end{align*}
where the inner supremum runs over all bitiles $P'$ in
$[0,1)\times[0,2^{K_1})$ satisfying $P'\geq Q$.

\begin{lemma}\label{l4.1}
Let $\mathcal{P}$, $\{c_P\}_{P\in\mathcal{P}}\subset\mathcal{K}$, $\nu$, $E_0$,
and $g$ ($\|g\|_{\mathcal{K}}\leq\mathbf{1}_{E_0}$) be as above.
\begin{enumerate}
\item \emph{(Single-tree bound.)} If $\mathrm{size}(\mathcal{P})\leq\sigma$ and
$\mathrm{dens}(\mathcal{P})\leq\delta$, then for every tree
$T\subset\mathcal{P}$,
\begin{align}\label{e4.1}
\Bigl|\sum_{P\in T}\int_{E_{0,2}(P)}\langle c_P,\,g(y)\rangle_{\mathcal{K}}\,
\varphi_{P_1}(y)\,dy\Bigr|
\leq12\,|I_T|\,\sigma\,\delta.
\end{align}
\item \emph{(Density lemma.)} If $\delta>0$ and
$\mathrm{dens}(\mathcal{P})\leq\delta$, then $\mathcal{P}$ partitions into
finitely many trees $T_1,\dots,T_M$ and a remainder $\mathcal{P}'$ with
$\mathrm{dens}(\mathcal{P}')\leq\delta/2$ such that
\begin{align}\label{e4.2}
\sum_{j=1}^{M}|I_{T_j}|\leq\frac2\delta\,\lambda(E_0).
\end{align}
\item \emph{(Size lemma.)} If $\sigma>0$ and
$\mathrm{size}(\mathcal{P})\leq\sigma$, then $\mathcal{P}$ partitions into
finitely many trees $T_1,\dots,T_M$ and a remainder $\mathcal{P}'$ with
$\mathrm{size}(\mathcal{P}')\leq\sigma/2$ such that the lower halves
$\{P_1:P\in\bigcup_{j=1}^{M}T_{j,u}\}$ are pairwise disjoint in
$[0,1)\times[0,2^{K_1})$ and
\begin{align}\label{e4.3}
\sum_{j=1}^{M}|I_{T_j}|
\leq\frac4{\sigma^2}\sum_{P\in\bigcup_{j=1}^{M}T_{j,u}}\|c_P\|_{\mathcal{K}}^2.
\end{align}
\end{enumerate}
\end{lemma}

\begin{proof}
To prove (1), let $\mathcal{I}$ be the collection of maximal dyadic
subintervals $I\subset I_T$ that do not strictly contain $I_P$ for any
$P\in T$. Then $\mathcal{I}$ is a finite partition of $I_T$. Since
$E_{0,2}(P)\subset I_P\subset I_T$ and no $I\in\mathcal{I}$ strictly contains
$I_P$ (so $I\cap I_P\neq\emptyset$ holds if and only if $I_P\supset I$), we can
decompose the left-hand side of \eqref{e4.1} over $I\in\mathcal{I}$ as
\begin{align*}
\sum_{P\in T}\int_{E_{0,2}(P)}\langle c_P,\,g(y)\rangle_{\mathcal{K}}\,
\varphi_{P_1}(y)\,dy
=\sum_{I\in\mathcal{I}}\sum_{\substack{P\in T\\I_P\supset I}}
\int_{E_{0,2}(P)\cap I}\langle c_P,\,g(y)\rangle_{\mathcal{K}}\,
\varphi_{P_1}(y)\,dy.
\end{align*}
Fix $I\in\mathcal{I}$ and split the inner sum over $P\in T$ with $I_P\supset I$ into
three parts: $I_P=I$, $P\in T_d$ with $I_P\supsetneq I$, and $P\in T_u$ with
$I_P\supsetneq I$.

First, because $\eta_T\in J_P$ uniquely determines $J_P$ at scale
$k(I)$, at most one $P\in T$ satisfies $I_P=I$. Note that for every
$P\in\mathcal{P}$, viewing $T':=\{P\}\subset\mathcal{P}$ as a singleton tree
with its own top $(I_P,\min J_{P,2})$ gives $T'_u=\{P\}$, so the hypothesis
$\mathrm{size}(\mathcal{P})\leq\sigma$ yields
$\|c_P\|_{\mathcal{K}}|I_P|^{-1/2}=\mathrm{size}(T')\leq\sigma$. In addition,
$\lambda(E_{0,2}(P))\leq\lambda(E_0(P))\leq\delta|I|$,
$|\varphi_{P_1}(y)|=|I_P|^{-1/2}\mathbf{1}_{I_P}(y)$, and
$\|g\|_{\mathcal{K}}\leq1$. By the Cauchy--Schwarz inequality in $\mathcal{K}$,
this term satisfies
\begin{align*}
\Bigl|\int_{E_{0,2}(P)\cap I}\langle c_P,\,g(y)\rangle_{\mathcal{K}}\,
\varphi_{P_1}(y)\,dy\Bigr|
&\leq\int_{E_{0,2}(P)}\|c_P\|_{\mathcal{K}}\,\|g(y)\|_{\mathcal{K}}\,
|I_P|^{-1/2}\,dy\\
&\leq\sigma\,\lambda(E_{0,2}(P))\leq\sigma\delta\,|I|.
\end{align*}

Second, suppose $I\subsetneq I_T$ and consider all $P\in T$ with
$I_P\supsetneq I$. By maximality of $I$, its dyadic parent
$\widehat I\subset I_T$ strictly contains $I_Q$ for some $Q\in T$. Let
$J^*\in\mathcal{W}_{k(\widehat I)+1}$ be the unique dyadic frequency
interval of length $2^{k(\widehat I)+1}$ containing $\eta_T$, and set
$P':=\widehat I\times J^*$. Since $I_Q\subsetneq\widehat I$ (so $|J^*|=2|\widehat I|^{-1}<2|I_Q|^{-1}=|J_Q|$) and
$\eta_T\in J_Q\cap J^*$, dyadic nesting gives $J^*\subsetneq J_Q$,
that is, $Q\leq P'$, and therefore
\begin{align*}
\lambda(E_0(P'))\leq\delta\,|\widehat I|=2\delta\,|I|.
\end{align*}
Furthermore, for every $P\in T$ with $I_P\supsetneq I$, we have
$I_P\supset\widehat I$ (so $|J_P|=2|I_P|^{-1}\leq2|\widehat I|^{-1}=|J^*|$)
and $\eta_T\in J_P\cap J^*$, hence dyadic nesting gives $J_P\subset J^*$, which implies
$E_{0,2}(P)\cap I\subset E_0(P')$. For $P\in T_d$ with $I_P\supsetneq I$, the
sets $\{E_{0,2}(P):P\in T_d\}$ are pairwise disjoint (since the upper halves
$\{P_2:P\in T_d\}$ are pairwise disjoint). Using
$\|c_P\|_{\mathcal{K}}|I_P|^{-1/2}\leq\sigma$ and $\|g\|_{\mathcal{K}}\leq1$,
we see that $T_d$ contributes at most
\begin{align*}
\Bigl|\sum_{\substack{P\in T_d\\I_P\supsetneq I}}
\int_{E_{0,2}(P)\cap I}\langle c_P,\,g(y)\rangle_{\mathcal{K}}\,
\varphi_{P_1}(y)\,dy\Bigr|
\leq\sum_{\substack{P\in T_d\\I_P\supsetneq I}}\sigma\,\lambda(E_{0,2}(P)\cap I)
\leq\sigma\,\lambda(E_0(P'))\leq2\sigma\delta\,|I|.
\end{align*}

Third, for $T_u$, consider the $\mathcal{K}$-valued function on $I_T$ defined
by
\begin{align*}
M_T(y):=\sum_{P\in T_u}c_P\,w_{\eta_T}(y)\,\varphi_{P_1}(y)\qquad(y\in I_T).
\end{align*}
For every $P\in T_u$, the relation
$\eta_T\in J_{P,2}=(m_P+2^{k(P)})+[0,2^{k(P)})$ means that
$\eta_T=m_P+2^{k(P)}+j$ with $0\leq j<2^{k(P)}$; since
$m_P\in2^{k(P)+1}\mathbb{N}$, this implies
$m_P\oplus\eta_T=2^{k(P)}+j\in[2^{k(P)},2^{k(P)+1})$, so
$w_{\eta_T}\varphi_{P_1}=|I_P|^{-1/2}r_{k(P)}w_j\mathbf{1}_{I_P}$ equals
a constant sign times the $L_2$-normalized Haar function $h_{I_P}$ on $I_P$.
Hence the summands are mutually orthogonal in $L_2(I_T;\mathcal{K})$,
the associated dyadic martingale $(\mathbb{E}^{(y)}_m(M_T))_{m\in\mathbb{N}}$ satisfies
\begin{align*}
\mathbb{E}^{(y)}_m(M_T)=\sum_{\substack{P\in T_u\\k(P)<m}}c_P\,w_{\eta_T}\,\varphi_{P_1},
\qquad
\|M_T\|_{L_2(I_T;\mathcal{K})}=|I_T|^{1/2}\,\mathrm{size}(T)\leq|I_T|^{1/2}\,\sigma.
\end{align*}
Fix $y\in I$. For any $P,\widetilde P\in T_u$ with
$I_P\supsetneq I_{\widetilde P}\supsetneq I$ (i.e.,
$k(P)<k(\widetilde P)<k(I)$), we have $|J_{P,2}|<|J_{\widetilde P,2}|$ and
$\eta_T\in J_{P,2}\cap J_{\widetilde P,2}$, so $J_{P,2}\subset J_{\widetilde P,2}$.
Consequently, if $y\in E_{0,2}(P)$, then $y\in E_{0,2}(\widetilde P)$ as well
(since $y\in I\subset I_{\widetilde P}$, $y\in E_0$, and
$\nu(y)\in J_{P,2}\subset J_{\widetilde P,2}$).
Hence, if the set $\{k(P):P\in T_u,\,I_P\supsetneq I,\,y\in E_{0,2}(P)\}$ is
nonempty and $k_0(y)<k(I)$ denotes its minimum, then
$y\in E_{0,2}(P)\cap I\subset E_0(P')$ (by the inclusion shown in the second
part above, where $P'=\widehat I\times J^*$), and a tile $P\in T_u$ with
$I_P\supsetneq I$ satisfies $y\in E_{0,2}(P)$ if and only if
$k_0(y)\leq k(P)<k(I)$. Using $w_{\eta_T}(y)^2=1$, we obtain
\begin{align*}
\sum_{\substack{P\in T_u\\I_P\supsetneq I}}c_P\mathbf{1}_{E_{0,2}(P)}(y)\varphi_{P_1}(y)
&=w_{\eta_T}(y)\sum_{\substack{P\in T_u\\k_0(y)\leq k(P)<k(I)}}
c_P\,w_{\eta_T}(y)\,\varphi_{P_1}(y)\\
&=w_{\eta_T}(y)\bigl(\mathbb{E}^{(y)}_{k(I)}(M_T)(y)-\mathbb{E}^{(y)}_{k_0(y)}(M_T)(y)\bigr).
\end{align*}
By the Cauchy--Schwarz inequality in $\mathcal{K}$ and
$\|g(y)\|_{\mathcal{K}}\leq1$,
\begin{align*}
\Bigl|\Bigl\langle\sum_{\substack{P\in T_u\\I_P\supsetneq I}}
c_P\mathbf{1}_{E_{0,2}(P)}(y)\varphi_{P_1}(y),\,g(y)\Bigr\rangle_{\mathcal{K}}\Bigr|
\leq2\,\mathbf{1}_{E_0(P')}(y)
\max_{0\leq m\leq k(I)}\bigl\|\mathbb{E}^{(y)}_m(M_T)(y)\bigr\|_{\mathcal{K}}.
\end{align*}
Because $\mathbb{E}^{(y)}_m(M_T)$ is constant on $I$ for every $m\leq k(I)$,
fixing any $y_I\in I$ and using $\lambda(E_0(P')\cap I)\leq\lambda(E_0(P'))\leq2\delta\,|I|$
gives
\begin{align*}
&\int_I2\,\mathbf{1}_{E_0(P')}(y)\max_{0\leq m\leq k(I)}
\bigl\|\mathbb{E}^{(y)}_m(M_T)(y)\bigr\|_{\mathcal{K}}\,dy\\
&\qquad=2\,\lambda(E_0(P')\cap I)\max_{0\leq m\leq k(I)}
\bigl\|\mathbb{E}^{(y)}_m(M_T)(y_I)\bigr\|_{\mathcal{K}}\\
&\qquad\leq4\delta\,|I|\max_{0\leq m\leq k(I)}
\bigl\|\mathbb{E}^{(y)}_m(M_T)(y_I)\bigr\|_{\mathcal{K}}
\leq4\delta\int_I\sup_{m\in\mathbb{N}}\|\mathbb{E}^{(y)}_m(M_T)(y)\|_{\mathcal{K}}\,dy.
\end{align*}
Since $m\mapsto\|\mathbb{E}^{(y)}_m(M_T)\|_{\mathcal{K}}$ is a nonnegative
submartingale on $I_T$, Doob's $L_2$ maximal inequality gives
\begin{align*}
\Bigl\|\sup_{m\in\mathbb{N}}\|\mathbb{E}^{(y)}_m(M_T)\|_{\mathcal{K}}\Bigr\|_{L_2(I_T)}
\leq2\,\|M_T\|_{L_2(I_T;\mathcal{K})}\leq2\,|I_T|^{1/2}\,\sigma.
\end{align*}
Summing the three bounds over $I\in\mathcal{I}$ and applying Cauchy--Schwarz on
$I_T$ gives
\begin{align*}
\Bigl|\sum_{P\in T}\int_{E_{0,2}(P)}\langle c_P,\,g(y)\rangle_{\mathcal{K}}\,
\varphi_{P_1}(y)\,dy\Bigr|
&\leq3\sigma\delta\,|I_T|
+4\delta\int_{I_T}\sup_{m\in\mathbb{N}}\|\mathbb{E}^{(y)}_m(M_T)(y)\|_{\mathcal{K}}\,dy\\
&\leq3\sigma\delta\,|I_T|+4\delta\,|I_T|^{1/2}\cdot2\sigma\,|I_T|^{1/2}
\leq12\,|I_T|\,\sigma\,\delta,
\end{align*}
proving \eqref{e4.1}.

To prove (2), we construct the trees $T_1,T_2,\dots$ recursively.
Set $\mathcal{P}_0:=\mathcal{P}$. At step $j\geq1$, if there exists a bitile
$P'$ in $[0,1)\times[0,2^{K_1})$ satisfying
$\lambda(E_0(P'))/|I_{P'}|>\delta/2$ and $Q\leq P'$ for some
$Q\in\mathcal{P}_{j-1}$, choose such a bitile $P'_j$ of maximal spatial length
$|I_{P'_j}|$ (if several such bitiles have the same maximal length, we select
the first one with respect to a fixed total order on the finite set of
bitiles), form the
tree $T_j:=\{Q\in\mathcal{P}_{j-1}:Q\leq P'_j\}$ with top
$(I_{P'_j},\min J_{P'_j})$, and set $\mathcal{P}_j:=\mathcal{P}_{j-1}\setminus T_j$.
Since $\mathcal{P}$ is finite and each $T_j$ is nonempty, this procedure
terminates after finitely many steps $M\geq0$, leaving a remainder
$\mathcal{P}':=\mathcal{P}_M$ with $\mathrm{dens}(\mathcal{P}')\leq\delta/2$.
The selected bitiles $\{P'_j\}$ are pairwise
disjoint: if $P'_i\cap P'_j\neq\emptyset$ with $i<j$, then by maximality of
$|I_{P'_i}|$ we have $I_{P'_j}\subset I_{P'_i}$ and
$J_{P'_i}\subset J_{P'_j}$, i.e., $P'_j\leq P'_i$; hence every
$Q\in T_j$ would satisfy $Q\leq P'_j\leq P'_i$ and would already have been
removed at step $i$, a contradiction. Therefore the sets $E_0(P'_j)$ are
pairwise disjoint subsets of $E_0$, and hence
\begin{align*}
\sum_{j=1}^{M}|I_{T_j}|=\sum_{j=1}^{M}|I_{P'_j}|
\leq\frac2\delta\sum_{j=1}^{M}\lambda(E_0(P'_j))
\leq\frac2\delta\,\lambda(E_0),
\end{align*}
which proves \eqref{e4.2}.

To prove (3), we again proceed recursively with
$\mathcal{P}_0:=\mathcal{P}$. At step $j\geq1$, if there exists a tree
$T\subset\mathcal{P}_{j-1}$ with $\mathrm{size}(T)>\sigma/2$, choose such a
tree $T_j^{\circ}$ whose top frequency
$\eta_j:=\eta_{T_j^{\circ}}\in\{0,\dots,2^{K_1}-1\}$ is minimal, and among
those maximize $|I_{T_j^{\circ}}|$ (if several such trees remain, we select the
first one with respect to a fixed total order). Set
$T_j:=\{P\in\mathcal{P}_{j-1}:I_P\subset I_{T_j^{\circ}},\ \eta_j\in J_P\}$
(the maximal tree in $\mathcal{P}_{j-1}$ with top $(I_{T_j^{\circ}},\eta_j)$)
and put $\mathcal{P}_j:=\mathcal{P}_{j-1}\setminus T_j$. Since $\mathcal{P}$ is
finite and each $T_j$ is nonempty, this procedure terminates after finitely
many steps $M\geq0$, leaving a remainder $\mathcal{P}':=\mathcal{P}_M$ with
$\mathrm{size}(\mathcal{P}')\leq\sigma/2$.

We verify that the lower halves $\{P_1:P\in\bigcup_{j=1}^{M}T_{j,u}\}$ are
pairwise disjoint. Within a single tree $T_{j,u}$ this is already known.
Suppose $P\in T_{i,u}$ and $Q\in T_{j,u}$ with $i<j$ satisfy
$P_1\cap Q_1\neq\emptyset$. Then $I_P\cap I_Q\neq\emptyset$ and
$J_{P,1}\cap J_{Q,1}\neq\emptyset$. Since $\eta_i\leq\eta_j$ by the
minimal-frequency selection rule and $\eta_i\in J_{P,2}$ while
$\eta_j\in J_{Q,2}$, we cannot have $J_{P,1}\supsetneq J_{Q,1}$:
if $|J_{P,1}|>|J_{Q,1}|$, then $|J_{P,1}|\geq2|J_{Q,1}|=|J_Q|$ and
$J_{P,1}\cap J_{Q,1}\neq\emptyset$, so dyadic nesting gives $J_Q\subset J_{P,1}$,
which would imply $\eta_j\in J_{Q,2}\subset J_{P,1}$, so
$\eta_j<\min J_{P,2}\leq\eta_i$, contradicting $\eta_i\leq\eta_j$. Nor can
we have $J_{P,1}=J_{Q,1}$, since then $P=Q$, impossible as $T_i$ and
$T_j$ are disjoint. Hence $J_{P,1}\subsetneq J_{Q,1}$, which similarly
gives $|J_P|=2|J_{P,1}|\leq|J_{Q,1}|$ and $|I_Q|<|I_P|$, so dyadic nesting
implies $J_P\subset J_{Q,1}$ and $I_Q\subsetneq I_P\subset I_{T_i}$. Then
$\eta_i\in J_{P,2}\subset J_{Q,1}\subset J_Q$ and
$I_Q\subset I_{T_i}$, which means $Q$ belonged to the maximal tree $T_i$ at
step $i$ and was already removed, a contradiction.

Finally, since $T_{j,u}^{\circ}\subset T_{j,u}$, we have
\begin{align*}
\sum_{j=1}^{M}|I_{T_j}|=\sum_{j=1}^{M}|I_{T_j^{\circ}}|
\leq\frac4{\sigma^2}\sum_{j=1}^{M}\sum_{P\in T_{j,u}^{\circ}}\|c_P\|_{\mathcal{K}}^2
\leq\frac4{\sigma^2}\sum_{P\in\bigcup_{j=1}^{M}T_{j,u}}\|c_P\|_{\mathcal{K}}^2,
\end{align*}
which proves \eqref{e4.3}.
\end{proof}

\section{Ordered-scale square functions and the base case $a=1$}\label{s5}

Fix an integer $K'\geq2$. To prove \cref{t1.1} by induction on dimension, we
embed the cubical partial sums into a closed family of ordered-scale mixed
square functions. Let $a\geq1$, $q_0\geq1$, and $m\geq0$ be
integers (with $q_0=1$ whenever $a\geq2$), let
$\mathbf{q}=(q_1,\dots,q_m)$ be a tuple of integers with
$q_j\geq1$, and let $\mathbf{b}=(b_1,\dots,b_m)\in\mathbb{N}^m$.
Define the total dimension
\begin{align*}
d_1:=a+m+\sum_{j=1}^mb_j,
\end{align*}
and consider functions $f$ on $[0,1)^{d_1}$ with coordinates
\begin{align*}
\bigl(x_1,\dots,x_a;\,y_1,\dots,y_m;\,
\{z_{j,i}\}_{1\leq j\leq m,\,1\leq i\leq b_j}\bigr)\in[0,1)^{d_1}.
\end{align*}
Define the index set of strictly increasing pin scales
\begin{align*}
\mathcal{K}_m:=\bigl\{\mathbf{k}=(k_1,\dots,k_m)\in\mathbb{N}^m:
0\leq k_1<k_2<\dots<k_m\leq K'-1\bigr\}.
\end{align*}
When $m=0$, we set $\mathcal{K}_0:=\{\emptyset\}$ (a one-element set
consisting of the empty tuple), with the conventions $k_1:=K'$ and empty
products equal to $1$; since $0\leq n<2^{K'}$, this gives
$(\tau_{q_0}(n))^{(q_0k_1)}=(\tau_{q_0}(n))^{(q_0K')}=0$, so the first product
in \eqref{e5.1} reduces to $\prod_{i=1}^aP^{(x_i)}_{[0,\tau_{q_0}(n))}$, while
the remaining products are empty. When $m\geq1$, we set $k_{m+1}:=K'$, so
$n^{(k_{m+1})}=0$ (if $m>K'$, then $\mathcal{K}_m=\emptyset$ and the operator
below vanishes identically).

For each $n\in\{0,\dots,2^{K'}-1\}$ and each $\mathbf{k}\in\mathcal{K}_m$, define
the linear operator
\begin{align}\label{e5.1}
L^{(a;q_0;m;\mathbf{q};\mathbf{b})}_{n,\mathbf{k}}(f)
:=\Bigl(\prod_{i=1}^aP^{(x_i)}_{[(\tau_{q_0}(n))^{(q_0k_1)},\,\tau_{q_0}(n))}\Bigr)
\Bigl(\prod_{j=1}^mP^{(y_j)}_{I^{(q_j)}_{k_j}(n)}\Bigr)
\Bigl(\prod_{j=1}^m\prod_{i=1}^{b_j}P^{(z_{j,i})}_{[n^{(k_{j+1})},\,n^{(k_j+1)})}\Bigr)(f)
\end{align}
(recall $q_0=1$ if $a\geq2$), and define the maximal
square function
\begin{align}\label{e5.2}
\mathcal{T}^{(a;q_0;m;\mathbf{q};\mathbf{b})}(f)
:=\max_{0\leq n<2^{K'}}
\Bigl(\sum_{\mathbf{k}\in\mathcal{K}_m}n_{k_1}\cdots n_{k_m}\,
\bigl|L^{(a;q_0;m;\mathbf{q};\mathbf{b})}_{n,\mathbf{k}}(f)\bigr|^2\Bigr)^{1/2}.
\end{align}
Observe that when $m=0$, $a=d$, and $q_0=1$, we have
\begin{align}\label{e5.3}
\mathcal{T}^{(d;1;0;\emptyset;\emptyset)}(f)
=\max_{0\leq n<2^{K'}}\bigl|s_{n,\dots,n}(f)\bigr|.
\end{align}

To handle the base case $a=1$, we recall the dyadic Muckenhoupt
weight classes (where the superscript $\mathrm{d}$ stands for dyadic). For
$1<p_1<\infty$, a measurable function $w\colon[0,1)\to(0,\infty)$ belongs to
$A_{p_1}^{\mathrm{d}}[0,1)$ if
\begin{align*}
[w]_{A_{p_1}^{\mathrm{d}}}
:=\sup_{I\in\mathcal{D}}\Bigl(\frac1{|I|}\int_Iw(x)\,dx\Bigr)
\Bigl(\frac1{|I|}\int_Iw(x)^{-1/(p_1-1)}\,dx\Bigr)^{p_1-1}<\infty.
\end{align*}
We first record a vector-valued form of the one-dimensional Walsh--Carleson
inequality.

\begin{lemma}\label{l5.1}
For every $1<p<\infty$ and $1<s<\infty$, there exists a constant $C_{p,s}>0$
such that for every finite family of measurable functions
$\{g_{k,l}\}_{1\leq k\leq M,\,1\leq l\leq L}$ on $[0,1)$,
\begin{align}\label{e5.4}
\Bigl\|\Bigl(\sum_{k=1}^{M}\Bigl(\sum_{l=1}^{L}
\bigl|s_*(g_{k,l})\bigr|^s\Bigr)^{2/s}\Bigr)^{1/2}\Bigr\|_{L_p[0,1)}
\leq C_{p,s}
\Bigl\|\Bigl(\sum_{k=1}^{M}\Bigl(\sum_{l=1}^{L}
|g_{k,l}|^s\Bigr)^{2/s}\Bigr)^{1/2}\Bigr\|_{L_p[0,1)}.
\end{align}
\end{lemma}

\begin{proof}
By the density of Walsh polynomials in $L_p[0,1)$ and the sublinearity of
$s_*$, we may assume that each $g_{k,l}$ is a Walsh polynomial, so that all
functions below belong to $L_{p_1}([0,1),w)$ for every
$1<p_1<\infty$ and every $w\in A_{p_1}^{\mathrm{d}}[0,1)$.

By the weighted one-dimensional Walsh--Carleson theorem
\cite{Do2012,DiPlinio2014}, for every $1<p_1<\infty$ and every
dyadic Muckenhoupt weight $w\in A_{p_1}^{\mathrm{d}}[0,1)$,
\begin{align*}
\|s_*(h)\|_{L_{p_1}([0,1),w)}
\leq C_{p_1}([w]_{A_{p_1}^{\mathrm{d}}})\,\|h\|_{L_{p_1}([0,1),w)},
\end{align*}
where $C_{p_1}([w]_{A_{p_1}^{\mathrm{d}}})>0$ is a nondecreasing function of
$[w]_{A_{p_1}^{\mathrm{d}}}$. We apply this inequality with
$p_1=s$ to each $g_{k,l}$ and sum the $s$-th powers over $l=1,\dots,L$. For
every $k\in\{1,\dots,M\}$ and every $w\in A_s^{\mathrm{d}}[0,1)$,
\begin{align*}
\Bigl\|\Bigl(\sum_{l=1}^{L}\bigl|s_*(g_{k,l})\bigr|^s\Bigr)^{1/s}
\Bigr\|_{L_s([0,1),w)}
\leq C_s([w]_{A_s^{\mathrm{d}}})
\Bigl\|\Bigl(\sum_{l=1}^{L}|g_{k,l}|^s\Bigr)^{1/s}\Bigr\|_{L_s([0,1),w)}.
\end{align*}
By dyadic Rubio de Francia extrapolation
\cite[Theorem 3.9]{Cruz-Uribe2011a}, this weighted $L_s([0,1),w)$ bound (valid
for all $w\in A_s^{\mathrm{d}}[0,1)$ with a constant depending only on
$[w]_{A_s^{\mathrm{d}}}$) extrapolates to $L_2([0,1),w)$ for every
$w\in A_2^{\mathrm{d}}[0,1)$:
\begin{align*}
\Bigl\|\Bigl(\sum_{l=1}^{L}\bigl|s_*(g_{k,l})\bigr|^s\Bigr)^{1/s}
\Bigr\|_{L_2([0,1),w)}
\leq \widetilde C_s([w]_{A_2^{\mathrm{d}}})
\Bigl\|\Bigl(\sum_{l=1}^{L}|g_{k,l}|^s\Bigr)^{1/s}\Bigr\|_{L_2([0,1),w)}.
\end{align*}
Squaring both sides, summing over $k=1,\dots,M$, and taking square
roots gives, for every $w\in A_2^{\mathrm{d}}[0,1)$,
\begin{align*}
\Bigl\|\Bigl(\sum_{k=1}^{M}\Bigl(\sum_{l=1}^{L}
\bigl|s_*(g_{k,l})\bigr|^s\Bigr)^{2/s}\Bigr)^{1/2}\Bigr\|_{L_2([0,1),w)}
\leq\widetilde C_s([w]_{A_2^{\mathrm{d}}})
\Bigl\|\Bigl(\sum_{k=1}^{M}\Bigl(\sum_{l=1}^{L}
|g_{k,l}|^s\Bigr)^{2/s}\Bigr)^{1/2}\Bigr\|_{L_2([0,1),w)}.
\end{align*}
Applying dyadic Rubio de Francia extrapolation a second time extends this
weighted $L_2([0,1),w)$ inequality to $L_p([0,1),w)$ for every
$w\in A_p^{\mathrm{d}}[0,1)$ (with a constant depending only on $p$, $s$, and
$[w]_{A_p^{\mathrm{d}}}$). Setting $w\equiv1$ yields \eqref{e5.4}.
\end{proof}

We can now prove the base case $a=1$ uniformly in $K'$, $q_0$, and
$\mathbf{q}$.

\begin{lemma}[Base case $a=1$]\label{l5.2}
For every $1<p<\infty$, every $q_0\geq1$, $m\in\mathbb{N}$,
$\mathbf{q}=(q_1,\dots,q_m)$ with $q_j\geq1$,
$\mathbf{b}\in\mathbb{N}^m$, every $K'\geq2$, and every
$f\in L_p([0,1)^{d_1})$,
\begin{align}\label{e5.5}
\bigl\|\mathcal{T}^{(1;q_0;m;\mathbf{q};\mathbf{b})}(f)\bigr\|_{L_p([0,1)^{d_1})}
\leq C_{p,m,\mathbf{b}}\,\|f\|_{L_p([0,1)^{d_1})},
\end{align}
where $C_{p,m,\mathbf{b}}>0$ is independent of $K'$, $q_0$, and
$\mathbf{q}$.
\end{lemma}

\begin{proof}
When $m=0$, we have
$\mathcal{T}^{(1;q_0;0;\emptyset;\emptyset)}(f)
=\max_{0\leq n<2^{K'}}|s^{(x_1)}_{\tau_{q_0}(n)}(f)|\leq s^{(x_1)}_*(f)$,
so \eqref{e5.5} follows directly from the one-dimensional Walsh--Carleson
theorem \cite{Billard1967,Sjolin1969,Schipp1990}.

Assume now that $m\geq1$, and write $x:=x_1$. Introduce the measure-preserving
shear
\begin{align*}
x':=x\dot+\zeta_{q_0}\bigl(\zeta^{q_1}(y_1)\dot+\dots\dot+\zeta^{q_m}(y_m)\bigr),
\qquad
y'_j:=y_j\quad(1\leq j\leq m),
\end{align*}
leaving all coordinates $z_{j,i}$ unchanged, and define $F$ by
\begin{align*}
F(x',y'_1,\dots,y'_m,\{z_{j,i}\}):=f(x,y_1,\dots,y_m,\{z_{j,i}\}).
\end{align*}
Since this shear is measure-preserving, we have
$\|F\|_{L_p([0,1)^{d_1})}=\|f\|_{L_p([0,1)^{d_1})}$.
Since
$x=x'\dot+\zeta_{q_0}(\zeta^{q_1}(y'_1)\dot+\dots\dot+\zeta^{q_m}(y'_m))$,
it follows from \eqref{e2.1} and the multiplicative identity for $w_{i_0}$ that
\begin{align*}
w_{i_0}(x)
=w_{i_0}(x')\,w_{\tau^{q_0}(i_0)}\bigl(\zeta^{q_1}(y'_1)\dot+\dots\dot+\zeta^{q_m}(y'_m)\bigr)
=w_{i_0}(x')\prod_{j=1}^mw_{\tau_{q_j}(\tau^{q_0}(i_0))}(y'_j).
\end{align*}
Multiplying both sides by $\prod_{j=1}^mw_{i_j}(y_j)$ and using $y'_j=y_j$
yields, for all frequencies $i_0,i_1,\dots,i_m\in\mathbb{N}$,
\begin{align}\label{e5.6}
w_{i_0}(x)\prod_{j=1}^mw_{i_j}(y_j)
=w_{i_0}(x')\prod_{j=1}^mw_{\beta_j}(y'_j),
\qquad
\beta_j:=i_j\oplus\tau_{q_j}\bigl(\tau^{q_0}(i_0)\bigr).
\end{align}

Fix $n\in\{0,\dots,2^{K'}-1\}$ and $\mathbf{k}=(k_1,\dots,k_m)\in\mathcal{K}_m$
with $n_{k_1}\cdots n_{k_m}=1$. Consider any frequencies
$i_0,i_1,\dots,i_m\in\mathbb{N}$ such that
$i_0\in[(\tau_{q_0}(n))^{(q_0k_1)},\tau_{q_0}(n))$ and
$i_j\in I^{(q_j)}_{k_j}(n)$ for every $1\leq j\leq m$. Since every bit of
$i_0$ at position $\geq q_0k_1$ agrees with the corresponding bit of
$\tau_{q_0}(n)$, we have
\begin{align*}
\bigl(\tau^{q_0}(i_0)\bigr)^{(k_1)}=n^{(k_1)}.
\end{align*}
On the other hand, for each $1\leq j\leq m$, the condition
$i_j\in I^{(q_j)}_{k_j}(n)=(\tau_{q_j}(n))^{(q_jk_j+1)}+[0,2^{q_jk_j})$
means that $(i_j)_l=(\tau_{q_j}(n))_l$ for all $l>q_jk_j$ and
$(i_j)_{q_jk_j}=0$, whereas $(\tau_{q_j}(n))_{q_jk_j}=n_{k_j}=1$. Because
$k_j\geq k_1$, comparing bits in \eqref{e5.6} gives $(\beta_j)_l=0$ for all
$l>q_jk_j$ and $(\beta_j)_{q_jk_j}=1$, that is,
$\beta_j\in[2^{q_jk_j},2^{q_jk_j+1})$ for every $1\leq j\leq m$. Defining
$f_{\mathbf{k}}$ in sheared coordinates by
\begin{align*}
f_{\mathbf{k}}(x,y_1,\dots,y_m,\{z_{j,i}\})
:=\Bigl(\prod_{j=1}^mP^{(y'_j)}_{[2^{q_jk_j},2^{q_jk_j+1})}(F)\Bigr)
(x',y'_1,\dots,y'_m,\{z_{j,i}\}),
\end{align*}
we see from \eqref{e5.6} that the map $f\mapsto f_{\mathbf{k}}$ acts as the
identity on every Walsh function $w_{i_0}(x)\prod_{j=1}^mw_{i_j}(y_j)$ with
$i_0\in[(\tau_{q_0}(n))^{(q_0k_1)},\tau_{q_0}(n))$ and
$i_j\in I^{(q_j)}_{k_j}(n)$ ($1\leq j\leq m$), so that
\begin{align*}
L^{(1;q_0;m;\mathbf{q};\mathbf{b})}_{n,\mathbf{k}}(f)
=L^{(1;q_0;m;\mathbf{q};\mathbf{b})}_{n,\mathbf{k}}(f_{\mathbf{k}}).
\end{align*}

Next, for every $1\leq j\leq m$ we have
$(\tau_{q_j}(n))^{(q_jk_j+1)}=\tau_{q_j}(n^{(k_j+1)})\in2^{q_jk_j}\mathbb{N}$,
so $I^{(q_j)}_{k_j}(n)=\tau_{q_j}(n^{(k_j+1)})+[0,2^{q_jk_j})$ and hence
\begin{align*}
P^{(y_j)}_{I^{(q_j)}_{k_j}(n)}(h)
&=w_{\tau_{q_j}(n^{(k_j+1)})}(y_j)\,P^{(y_j)}_{[0,2^{q_jk_j})}
\bigl(w_{\tau_{q_j}(n^{(k_j+1)})}h\bigr)\\
&=w_{\tau_{q_j}(n^{(k_j+1)})}(y_j)\,\mathbb{E}^{(y_j)}_{q_jk_j}
\bigl(w_{\tau_{q_j}(n^{(k_j+1)})}h\bigr).
\end{align*}
Define
\begin{align*}
g_{\mathbf{k},n}:=\mathbb{E}^{(y_1)}_{q_1k_1}\cdots\mathbb{E}^{(y_m)}_{q_mk_m}
\Bigl(f_{\mathbf{k}}\prod_{j=1}^mw_{\tau_{q_j}(n^{(k_j+1)})}(y_j)\Bigr),
\end{align*}
which satisfies $g_{\mathbf{k},n}=g_{\mathbf{k},n^{(k_1+1)}}$ because
$k_{j+1}>k_j\geq k_1$ implies $(n^{(k_1+1)})^{(k_j+1)}=n^{(k_j+1)}$ and
$(n^{(k_1+1)})^{(k_{j+1})}=n^{(k_{j+1})}$ for every $1\leq j\leq m$. Moreover,
$\prod_{j=1}^mw_{\tau_{q_j}(n^{(k_j+1)})}(y_j)$ has modulus $1$ and is
independent of the variables $x$ and $z_{j,i}$, so it commutes with all
projections in $x$ and $z_{j,i}$. Substituting into \eqref{e5.1} therefore gives
\begin{align*}
&L^{(1;q_0;m;\mathbf{q};\mathbf{b})}_{n,\mathbf{k}}(f)
=L^{(1;q_0;m;\mathbf{q};\mathbf{b})}_{n,\mathbf{k}}(f_{\mathbf{k}})\\
&\qquad=P^{(x)}_{[(\tau_{q_0}(n))^{(q_0k_1)},\,\tau_{q_0}(n))}
\Bigl(\prod_{j=1}^m\prod_{i=1}^{b_j}
P^{(z_{j,i})}_{[n^{(k_{j+1})},\,n^{(k_j+1)})}\Bigr)
\Bigl(\prod_{j=1}^mP^{(y_j)}_{I^{(q_j)}_{k_j}(n)}\Bigr)(f_{\mathbf{k}})\\
&\qquad=\Bigl(\prod_{j=1}^mw_{\tau_{q_j}(n^{(k_j+1)})}(y_j)\Bigr)\,
P^{(x)}_{[(\tau_{q_0}(n))^{(q_0k_1)},\,\tau_{q_0}(n))}
\Bigl(\prod_{j=1}^m\prod_{i=1}^{b_j}
P^{(z_{j,i})}_{[n^{(k_{j+1})},\,n^{(k_j+1)})}\Bigr)\\
&\qquad\quad\times\mathbb{E}^{(y_1)}_{q_1k_1}\cdots\mathbb{E}^{(y_m)}_{q_mk_m}
\Bigl(f_{\mathbf{k}}\prod_{j=1}^mw_{\tau_{q_j}(n^{(k_j+1)})}(y_j)\Bigr)\\
&\qquad=\Bigl(\prod_{j=1}^mw_{\tau_{q_j}(n^{(k_j+1)})}(y_j)\Bigr)\,
P^{(x)}_{[(\tau_{q_0}(n))^{(q_0k_1)},\,\tau_{q_0}(n))}\\
&\qquad\quad\times\Bigl(\prod_{j=1}^m\prod_{i=1}^{b_j}
P^{(z_{j,i})}_{[(n^{(k_1+1)})^{(k_{j+1})},\,(n^{(k_1+1)})^{(k_j+1)})}\Bigr)
\bigl(g_{\mathbf{k},n^{(k_1+1)}}\bigr).
\end{align*}
Using $|P_{[i_1,i_2)}(h)|=|s_{i_2}(h)-s_{i_1}(h)|\leq2s_*(h)$ in $x$, we obtain
\begin{align*}
\bigl|L^{(1;q_0;m;\mathbf{q};\mathbf{b})}_{n,\mathbf{k}}(f)\bigr|
\leq2\,s^{(x)}_*\Bigl(\Bigl(\prod_{j=1}^m\prod_{i=1}^{b_j}
P^{(z_{j,i})}_{[(n^{(k_1+1)})^{(k_{j+1})},\,(n^{(k_1+1)})^{(k_j+1)})}\Bigr)
\bigl(g_{\mathbf{k},n^{(k_1+1)}}\bigr)\Bigr),
\end{align*}
whose right-hand side depends on $n$ only through
$n^{(k_1+1)}\in2^{k_1+1}\mathbb{N}\cap[0,2^{K'})$.

Choose $p_1:=\min((1+p)/2,3/2)\in(1,\min(p,2))$, so that its conjugate
exponent satisfies $p_1'>2$. Moving the maximum over $0\leq n<2^{K'}$ in
\eqref{e5.2} inside the sum over $\mathbf{k}\in\mathcal{K}_m$, estimating the
resulting maximum over $n\in2^{k_1+1}\mathbb{N}\cap[0,2^{K'})$ from above by
the $p_1'$-th root of the sum of $p_1'$-th powers, applying \cref{l5.1} (with
$s=p_1'$) in the variable $x$ by Fubini's theorem, and then applying
$|P^{(z_{j,i})}_{[n^{(k_{j+1})},n^{(k_j+1)})}(h)|\leq2s^{(z_{j,i})}_*(h)$
and \cref{l5.1} successively in each variable $z_{j,i}$, we deduce that
\begin{align}\label{e5.7}
&\bigl\|\mathcal{T}^{(1;q_0;m;\mathbf{q};\mathbf{b})}(f)\bigr\|_{L_p([0,1)^{d_1})} \notag\\
&\quad\leq2\Bigl\|\Bigl(\sum_{\mathbf{k}\in\mathcal{K}_m}
\Bigl(\sum_{n\in2^{k_1+1}\mathbb{N}\cap[0,2^{K'})}
\Bigl|s^{(x)}_*\Bigl(\prod_{j=1}^m\prod_{i=1}^{b_j}
P^{(z_{j,i})}_{[n^{(k_{j+1})},\,n^{(k_j+1)})}(g_{\mathbf{k},n})\Bigr)\Bigr|^{p_1'}
\Bigr)^{2/p_1'}\Bigr)^{1/2}\Bigr\|_{L_p([0,1)^{d_1})}\notag\\
&\quad\lesssim_p\Bigl\|\Bigl(\sum_{\mathbf{k}\in\mathcal{K}_m}
\Bigl(\sum_{n\in2^{k_1+1}\mathbb{N}\cap[0,2^{K'})}
\Bigl|\prod_{j=1}^m\prod_{i=1}^{b_j}
P^{(z_{j,i})}_{[n^{(k_{j+1})},\,n^{(k_j+1)})}(g_{\mathbf{k},n})\Bigr|^{p_1'}
\Bigr)^{2/p_1'}\Bigr)^{1/2}\Bigr\|_{L_p([0,1)^{d_1})}\notag\\
&\quad\lesssim_{p,\mathbf{b}}
\Bigl\|\Bigl(\sum_{\mathbf{k}\in\mathcal{K}_m}\Bigl(\sum_{n\in2^{k_1+1}\mathbb{N}\cap[0,2^{K'})}
|g_{\mathbf{k},n}|^{p_1'}\Bigr)^{2/p_1'}\Bigr)^{1/2}\Bigr\|_{L_p([0,1)^{d_1})}.
\end{align}

Fix $\mathbf{k}\in\mathcal{K}_m$, $x$, $\{z_{j,i}\}$, and a dyadic box
$J_1\times\dots\times J_m\in\mathcal{D}_{q_1k_1}\times\dots\times\mathcal{D}_{q_mk_m}$.
For any distinct $n,n'\in2^{k_1+1}\mathbb{N}$, we have
$n\oplus n'\geq2^{k_1+1}$, so
$\tau_{q_1}(n^{(k_1+1)})\oplus\tau_{q_1}((n')^{(k_1+1)})
=\tau_{q_1}(n\oplus n')\geq2^{q_1(k_1+1)}>2^{q_1k_1}$.
Hence $w_{\tau_{q_1}(n\oplus n')}$ has mean zero on $J_1\in\mathcal{D}_{q_1k_1}$,
and
\begin{align*}
&\frac1{|J_1|\cdots|J_m|}\int_{J_1\times\dots\times J_m}
\prod_{j=1}^mw_{\tau_{q_j}(n^{(k_j+1)})}(y_j)\,
w_{\tau_{q_j}((n')^{(k_j+1)})}(y_j)\,dy_1\cdots dy_m\\
&\qquad=\prod_{j=1}^m\frac1{|J_j|}\int_{J_j}
w_{\tau_{q_j}(n^{(k_j+1)}\oplus(n')^{(k_j+1)})}(y_j)\,dy_j=0.
\end{align*}
Thus $\bigl\{\prod_{j=1}^mw_{\tau_{q_j}(n^{(k_j+1)})}(y_j):
n\in2^{k_1+1}\mathbb{N}\bigr\}$ is an orthonormal system on
$J_1\times\dots\times J_m$ with respect to normalized Lebesgue measure. Since
$g_{\mathbf{k},n}$ is the corresponding Fourier coefficient of $f_{\mathbf{k}}$ on
$J_1\times\dots\times J_m$, the Hausdorff--Young inequality ($1<p_1<2$) gives,
at every point of $J_1\times\dots\times J_m$,
\begin{align*}
&\Bigl(\sum_{n\in2^{k_1+1}\mathbb{N}\cap[0,2^{K'})}|g_{\mathbf{k},n}|^{p_1'}\Bigr)^{1/p_1'}\\
&\qquad\leq\Bigl(\frac1{|J_1|\cdots|J_m|}\int_{J_1\times\dots\times J_m}
|f_{\mathbf{k}}(x,y_1,\dots,y_m,\{z_{j,i}\})|^{p_1}\,dy_1\cdots dy_m\Bigr)^{1/p_1}\\
&\qquad=\bigl(\mathbb{E}^{(y_1)}_{q_1k_1}\cdots\mathbb{E}^{(y_m)}_{q_mk_m}(|f_{\mathbf{k}}|^{p_1})\bigr)^{1/p_1}
\leq\bigl(M^{(y_1)}\cdots M^{(y_m)}(|f_{\mathbf{k}}|^{p_1})\bigr)^{1/p_1}.
\end{align*}
Inserting this into \eqref{e5.7}, applying the Fefferman--Stein vector-valued
maximal inequality \cite{Fefferman1971d} successively in $y_1,\dots,y_m$ (with
outer exponent $p/p_1>1$ and inner exponent $2/p_1>1$), and changing back to
the sheared coordinates $(x',y'_1,\dots,y'_m,\{z_{j,i}\})$ gives
\begin{align}\label{e5.8}
&\bigl\|\mathcal{T}^{(1;q_0;m;\mathbf{q};\mathbf{b})}(f)\bigr\|_{L_p([0,1)^{d_1})}\notag\\
&\qquad\lesssim_{p,\mathbf{b}}
\Bigl\|\Bigl(\sum_{\mathbf{k}\in\mathcal{K}_m}
\bigl(M^{(y_1)}\cdots M^{(y_m)}(|f_{\mathbf{k}}|^{p_1})\bigr)^{2/p_1}\Bigr)^{p_1/2}
\Bigr\|_{L_{p/p_1}([0,1)^{d_1})}^{1/p_1}\notag\\
&\qquad\lesssim_{p,m,\mathbf{b}}
\Bigl\|\Bigl(\sum_{\mathbf{k}\in\mathcal{K}_m}|f_{\mathbf{k}}|^2\Bigr)^{1/2}
\Bigr\|_{L_p([0,1)^{d_1})}\notag\\
&\qquad=\Bigl\|\Bigl(\sum_{\mathbf{k}\in\mathcal{K}_m}
\Bigl|\prod_{j=1}^mP^{(y'_j)}_{[2^{q_jk_j},2^{q_jk_j+1})}(F)\Bigr|^2\Bigr)^{1/2}
\Bigr\|_{L_p([0,1)^{d_1})}.
\end{align}
Finally, since $q_j\geq1$ for all $1\leq j\leq m$, enlarging the sum over
$\mathbf{k}\in\mathcal{K}_m$ in \eqref{e5.8} to
all scales $(l_1,\dots,l_m)\in\mathbb{N}^m$ yields the $L_p$-norm of the
$m$-parameter dyadic martingale square function of $F$ in the variables
$(y'_1,\dots,y'_m)$. Applying the $m$-parameter Burkholder--Gundy inequality
(see \cite[Theorem~3.6]{wk} for the two-parameter case, which extends
identically to $m$ parameters) in $(y'_1,\dots,y'_m)$ and integrating over the
remaining variables gives
\begin{align*}
\bigl\|\mathcal{T}^{(1;q_0;m;\mathbf{q};\mathbf{b})}(f)\bigr\|_{L_p([0,1)^{d_1})}
&\lesssim_{p,m,\mathbf{b}}
\Bigl\|\Bigl(\sum_{l_1=0}^{\infty}\dots\sum_{l_m=0}^{\infty}
\Bigl|\prod_{j=1}^mP^{(y'_j)}_{[2^{l_j},2^{l_j+1})}(F)\Bigr|^2\Bigr)^{1/2}
\Bigr\|_{L_p([0,1)^{d_1})}\\
&\lesssim_{p,m}\|F\|_{L_p([0,1)^{d_1})}
=\|f\|_{L_p([0,1)^{d_1})},
\end{align*}
independently of $K'$, $q_0$, and $\mathbf{q}$. This proves \eqref{e5.5}.
\end{proof}

\section{Induction step and proof of \cref{t1.1}}\label{s6}

In this section we complete the induction on $a\geq1$ (the base
case $a=1$ having been established in \cref{l5.2}), proving that
$\mathcal{T}^{(a;1;m;\mathbf{q};\mathbf{b})}$ is
bounded on $L_p([0,1)^{d_1})$ for every $a\geq1$, $m\geq0$,
$\mathbf{q}=(q_1,\dots,q_m)$ with $q_j\geq1$, $\mathbf{b}\in\mathbb{N}^m$, and
$1<p<\infty$, uniformly in $K'$ and $\mathbf{q}$, and then deduce \cref{t1.1}.

For $a\geq2$, $m\geq0$, $\mathbf{q}=(q_1,\dots,q_m)$ with $q_j\geq1$,
$\mathbf{b}\in\mathbb{N}^m$, and any nonempty subset $S\subset\{1,\dots,a\}$,
define
\begin{align}\label{e6.1}
U^{(S)}_{n,\mathbf{k}}(f)
:=\sum_{\substack{0\leq l<k_1\\n_l=1}}
&\Bigl(\prod_{i\in S}P^{(x_i)}_{I_l(n)}\Bigr)
\Bigl(\prod_{i\notin S}P^{(x_i)}_{[n^{(k_1)},\,n^{(l+1)})}\Bigr)\notag\\
&\times\Bigl(\prod_{j=1}^mP^{(y_j)}_{I^{(q_j)}_{k_j}(n)}\Bigr)
\Bigl(\prod_{j=1}^m\prod_{i=1}^{b_j}
P^{(z_{j,i})}_{[n^{(k_{j+1})},\,n^{(k_j+1)})}\Bigr)(f)
\end{align}
and the corresponding maximal square function
\begin{align*}
\mathcal{T}^{(S)}(f):=\max_{0\leq n<2^{K'}}
\Bigl(\sum_{\mathbf{k}\in\mathcal{K}_m}n_{k_1}\cdots n_{k_m}\,
\bigl|U^{(S)}_{n,\mathbf{k}}(f)\bigr|^2\Bigr)^{1/2}.
\end{align*}
Expanding $\prod_{i=1}^aP^{(x_i)}_{[n^{(k_1)},n)}$ via \eqref{e2.2} (with
$q=1$ and $k=k_1$) gives
\begin{align*}
\prod_{i=1}^aP^{(x_i)}_{[n^{(k_1)},n)}
=\sum_{\substack{0\leq l_1,\dots,l_a<k_1\\n_{l_1}=\dots=n_{l_a}=1}}
\prod_{i=1}^aP^{(x_i)}_{I_{l_i}(n)}.
\end{align*}
Grouping the tuples $(l_1,\dots,l_a)$ according to $l:=\min_{1\leq i\leq a}l_i$
and the nonempty subset $S:=\{i\in\{1,\dots,a\}:l_i=l\}$, for each
$i\notin S$ we sum over $l+1\leq l_i<k_1$ with $n_{l_i}=1$. By \eqref{e2.2}
applied to $n^{(l+1)}$, we have
\begin{align*}
\bigcup_{\substack{l+1\leq l_i<k_1\\n_{l_i}=1}}I_{l_i}(n)
=\bigl[n^{(k_1)},\,n^{(l+1)}\bigr),
\end{align*}
which yields the exact decomposition
\begin{align}\label{e6.2}
L^{(a;1;m;\mathbf{q};\mathbf{b})}_{n,\mathbf{k}}(f)
=\sum_{\emptyset\neq S\subset\{1,\dots,a\}}U^{(S)}_{n,\mathbf{k}}(f).
\end{align}

To isolate the core analytical estimates for the case $1\leq|S|<a$, fix
integers $K'\geq2$, $a\geq2$, $1\leq|S|<a$, $a':=a-|S|\geq1$, $m\geq0$,
$\mathbf{q}=(q_1,\dots,q_m)$ with $q_j\geq1$, and
$\mathbf{b}=(b_1,\dots,b_m)\in\mathbb{N}^m$, and by symmetry take
$S=\{a'+1,\dots,a\}$. By \cref{l2.1} (applied with $q=1$ and
$s=|S|-1$), there exists a measure-preserving bijection
$\Phi_{1,|S|-1}\colon[0,1)^{|S|}\to[0,1)$ mapping
$(x_{a'+1},\dots,x_a)\mapsto y_0\in[0,1)$ which preserves all $L_p$ norms and
transforms $\prod_{i\in S}P^{(x_i)}_{I_l(n)}$ into
$P^{(y_0)}_{I^{(|S|)}_l(n)}$. We work on $[0,1)^{d_2}$,
where
\begin{align*}
d_2:=a'+1+m+\sum_{j=1}^mb_j
\end{align*}
denotes the effective dimension after merging the $|S|$ variables
$(x_{a'+1},\dots,x_a)$ into $y_0$, with remaining coordinates
\begin{align*}
X:=\bigl(x_1,\dots,x_{a'},\,y_1,\dots,y_m,\,\{z_{j,i}\}_{1\leq j\leq m,\,1\leq i\leq b_j}\bigr)
\in[0,1)^{d_2-1}
\end{align*}
and last coordinate $y_0\in[0,1)$, and we keep the notation
$U^{(S)}_{n,\mathbf{k}}$ for this transformed operator:
\begin{align*}
U^{(S)}_{n,\mathbf{k}}(f)
=\sum_{\substack{0\leq l<k_1\\n_l=1}}
P^{(y_0)}_{I^{(|S|)}_l(n)}
\Bigl(\prod_{i=1}^{a'}P^{(x_i)}_{[n^{(k_1)},\,n^{(l+1)})}\Bigr)
\Bigl(\prod_{j=1}^mP^{(y_j)}_{I^{(q_j)}_{k_j}(n)}\Bigr)
\Bigl(\prod_{j=1}^m\prod_{i=1}^{b_j}P^{(z_{j,i})}_{[n^{(k_{j+1})},\,n^{(k_j+1)})}\Bigr)(f).
\end{align*}

Let $\mathcal{K}:=\ell_2(\mathcal{K}_m)$ be the finite-dimensional
real Hilbert space of tuples $u=(u_{\mathbf{k}})_{\mathbf{k}\in\mathcal{K}_m}$
with inner product $\langle u,v\rangle_{\mathcal{K}}:=\sum_{\mathbf{k}\in\mathcal{K}_m}u_{\mathbf{k}}v_{\mathbf{k}}$
and norm $\|u\|_{\mathcal{K}}:=(\sum_{\mathbf{k}\in\mathcal{K}_m}|u_{\mathbf{k}}|^2)^{1/2}$. Fix measurable sets $A,E\subset[0,1)^{d_2}$ of positive
measure, a real measurable function $f$ with $|f|\leq\mathbf{1}_A$, a
measurable stopping index
$\nu\colon[0,1)^{d_2}\to\{0,\dots,2^{K'}-1\}$, and a measurable
function
$g=(g_{\mathbf{k}})_{\mathbf{k}\in\mathcal{K}_m}\colon[0,1)^{d_2}\to\mathcal{K}$
with $\|g\|_{\mathcal{K}}\leq\mathbf{1}_E$. Define
\begin{align}\label{e6.3}
f_0:=\Bigl(\prod_{i=1}^{a'}\mathbb{E}^{(x_i)}_{K'}\Bigr)\,
\mathbb{E}^{(y_0)}_{|S|K'}\,
\Bigl(\prod_{j=1}^m\mathbb{E}^{(y_j)}_{q_jK'}\Bigr)\,
\Bigl(\prod_{j=1}^m\prod_{i=1}^{b_j}\mathbb{E}^{(z_{j,i})}_{K'}\Bigr)(f),
\end{align}
which is the projection of $f$ onto Walsh frequencies strictly less than
$2^{K'}$ in the variables $x_i$ and $z_{j,i}$, strictly less than $2^{|S|K'}$
in $y_0$, and strictly less than $2^{q_jK'}$ in $y_j$. Since every frequency
projection in $U^{(S)}_{n,\mathbf{k}}$ lies inside these ranges and each
conditional expectation is a contraction on $L_u$, we have
$U^{(S)}_{n,\mathbf{k}}(f)=U^{(S)}_{n,\mathbf{k}}(f_0)$ and
$\|f_0\|_{L_u([0,1)^{d_2})}
\leq\|f\|_{L_u([0,1)^{d_2})}\leq\lambda(A)^{1/u}$ for all
$1\leq u\leq\infty$.

Introduce the measure-preserving shear $(X,y_0)\mapsto(X,y'_0)$ on
$[0,1)^{d_2}$ that leaves
$X=(x_1,\dots,x_{a'},\,y_1,\dots,y_m,\,\{z_{j,i}\})\in[0,1)^{d_2-1}$
fixed and sets
\begin{align*}
y'_0:=y_0\dot+\zeta_{|S|}\bigl(Z(X)\bigr)\in[0,1),
\end{align*}
where $Z(X)\in[0,1)$ denotes the dyadic sum of all coordinates of $X$ (with
$\zeta^{q_j}$ applied to each $y_j$):
\begin{align*}
Z(X):=x_1\dot+\dots\dot+x_{a'}
\dot+\zeta^{q_1}(y_1)\dot+\dots\dot+\zeta^{q_m}(y_m)
\dot+\sum_{j=1}^m\sum_{i=1}^{b_j}{}^{\textstyle\cdot}\,z_{j,i},
\end{align*}
with $\sum^{\cdot}$ denoting iterated dyadic addition $\dot+$. Write
$[h]_{\mathrm{sh}}(X,y'_0):=h(X,y_0)$ for passage to sheared coordinates, and
put $F_0:=[f_0]_{\mathrm{sh}}$,
$\nu':=[\nu]_{\mathrm{sh}}$, and
$\widetilde\nu(X,y'_0):=\tau_{|S|}(\nu'(X,y'_0))\in\{0,\dots,2^{|S|K'}-1\}$.
Since $y_0=y'_0\dot+\zeta_{|S|}(Z(X))$, the multiplicative identity for
$w_{m_0}$ and \eqref{e2.1} with $j_0:=\tau^{|S|}(m_0)$ give
\begin{align*}
w_{m_0}(y_0)
=w_{m_0}(y'_0)\,w_{j_0}\bigl(Z(X)\bigr)
=w_{m_0}(y'_0)\prod_{i=1}^{a'}w_{j_0}(x_i)
\prod_{j=1}^mw_{\tau_{q_j}(j_0)}(y_j)
\prod_{j=1}^m\prod_{i=1}^{b_j}w_{j_0}(z_{j,i}).
\end{align*}
Multiplying by the remaining Walsh functions shows that for all
$m_0\in\mathbb{N}$, $m_1,\dots,m_{a'}\in\mathbb{N}$,
$n_1,\dots,n_m\in\mathbb{N}$, and $\gamma_{j,i}\in\mathbb{N}$,
\begin{align}\label{e6.4}
&w_{m_0}(y_0)\prod_{i=1}^{a'}w_{m_i}(x_i)\prod_{j=1}^mw_{n_j}(y_j)
\prod_{j=1}^m\prod_{i=1}^{b_j}w_{\gamma_{j,i}}(z_{j,i})\notag\\
&\qquad=w_{m_0}(y'_0)\prod_{i=1}^{a'}w_{m_i\oplus j_0}(x_i)
\prod_{j=1}^mw_{n_j\oplus\tau_{q_j}(j_0)}(y_j)
\prod_{j=1}^m\prod_{i=1}^{b_j}w_{\gamma_{j,i}\oplus j_0}(z_{j,i}).
\end{align}

Set $K_1:=|S|K'$, and let $\mathcal{P}_{\mathrm{all}}$ be the finite set of all
bitiles $P=I_P\times(m_P+[0,2^{|S|l+1}))$ in
$[0,1)\times[0,2^{K_1})$ of scale $k(P)=|S|l$ ($0\leq l\leq K'-2$) such that
$(m_P)_j=0$ for every $j>|S|l$ not divisible by $|S|$; write $l(P):=l$ and
$\bar m_P:=\tau^{|S|}(m_P)\in2^{l+1}\mathbb{N}$. Throughout this section we
identify measurable subsets of $[0,1)^{d_2}$ with their images
under the measure-preserving shear $(X,y_0)\mapsto(X,y'_0)$. For any measurable
subset $E'\subset E$, outside a Lebesgue null set
$N_1\subset[0,1)^{d_2-1}$ the slice
$E'_X:=\{y'_0:(X,y'_0)\in E'\}$ and the functions $\nu'(X,\cdot)$, $[g]_{\mathrm{sh}}(X,\cdot)$ are
Lebesgue measurable on $[0,1)$; for $X\notin N_1$ (recalling from
\cref{s4} that $J_{P,1}=m_P+[0,2^{|S|l})$ and
$J_{P,2}=(m_P+2^{|S|l})+[0,2^{|S|l})$ are the lower and upper halves of $J_P$)
we put
\begin{align*}
E'_{X,2}(P)&:=\bigl\{y'_0\in I_P\cap E'_X:\widetilde\nu(X,y'_0)\in J_{P,2}\bigr\},\\
\mathcal{P}(X)&:=\bigl\{P\in\mathcal{P}_{\mathrm{all}}:\lambda(E'_{X,2}(P))>0\bigr\},
\end{align*}
and set $\mathcal{P}(X):=\emptyset$ for $X\in N_1$. By Fubini--Tonelli,
$\mathcal{P}(X)$ depends measurably on $X$, and since
$\lambda(E'_{X,2}(P))=0$ for every
$P\in\mathcal{P}_{\mathrm{all}}\setminus\mathcal{P}(X)$, omitting the terms
with $P\notin\mathcal{P}(X)$ does not change the sum in \eqref{e6.5} below.

\begin{lemma}[Sheared wave-packet representation]\label{l6.1}
Let $f_0$, the stopping index $\nu$ from $[0,1)^{d_2}$ to
$\{0,\dots,2^{K'}-1\}$, and the measurable function
$g=(g_{\mathbf{k}})_{\mathbf{k}\in\mathcal{K}_m}$ from
$[0,1)^{d_2}$ to $\mathcal{K}$ be as above. Then for every
measurable set $E'\subset[0,1)^{d_2}$, the linearized pairing
admits the representation
\begin{align}\label{e6.5}
&\int_{E'}\sum_{\mathbf{k}\in\mathcal{K}_m}\nu(z)_{k_1}\cdots\nu(z)_{k_m}\,
\bigl(U^{(S)}_{\nu(z),\mathbf{k}}(f_0)\bigr)(z)\,g_{\mathbf{k}}(z)\,dz\notag\\
&\qquad=\int_{[0,1)^{d_2-1}}
\sum_{P\in\mathcal{P}(X)}\int_{E'_{X,2}(P)}
\langle c_P(X),\,[g]_{\mathrm{sh}}(X,y'_0)\rangle_{\mathcal{K}}\,\varphi_{P_1}(y'_0)\,dy'_0\,dX,
\end{align}
where $c_P(X)=(c_{P,\mathbf{k}}(X))_{\mathbf{k}\in\mathcal{K}_m}\in\mathcal{K}$
vanishes whenever $k_1\leq l(P)$, and for $k_1>l=l(P)$ is given by
\begin{align}\label{e6.6}
c_{P,\mathbf{k}}(X)
:=\Bigl\langle\Bigl[&\Bigl(\prod_{i=1}^{a'}P^{(x_i)}_{[\bar m_P^{(k_1)},\,\bar m_P)}\Bigr)
\Bigl(\prod_{j=1}^m(\bar m_P)_{k_j}P^{(y_j)}_{I^{(q_j)}_{k_j}(\bar m_P)}\Bigr)\notag\\
&\times\Bigl(\prod_{j=1}^m\prod_{i=1}^{b_j}P^{(z_{j,i})}_{[\bar m_P^{(k_{j+1})},\,\bar m_P^{(k_j+1)})}\Bigr)
(f_0)\Bigr]_{\mathrm{sh}}(X,\cdot),\,\varphi_{P_1}\Bigr\rangle_{y'_0}.
\end{align}
\end{lemma}

\begin{proof}
Observe that for any $P\in\mathcal{P}_{\mathrm{all}}$ ($l=l(P)$) and any
$0\leq n<2^{K'}$, since $(m_P)_j=0$ for every $j>|S|l$ not divisible by $|S|$, the
condition $\tau_{|S|}(n)\in J_{P,2}=(m_P+2^{|S|l})+[0,2^{|S|l})$ holds if and only if
$(\tau_{|S|}(n))^{(|S|l+1)}=m_P$ and $(\tau_{|S|}(n))_{|S|l}=1$, that is, $n_l=1$ and
$I^{(|S|)}_l(n)=m_P+[0,2^{|S|l})=J_{P,1}$ (in which case
$n^{(l+1)}=\tau^{|S|}((\tau_{|S|}(n))^{(|S|l+1)})=\tau^{|S|}(m_P)=\bar m_P$). Moreover, in \eqref{e6.4} the shear $(X,y_0)\mapsto(X,y'_0)$ preserves the
frequency $m_0$ of the last coordinate ($w_{m_0}(y_0)$ becomes $w_{m_0}(y'_0)$),
so projecting the $y_0$-frequency onto $J_{P,1}$ and then passing to sheared
coordinates is the same as applying $P^{(y'_0)}_{J_{P,1}}$ to
$[h]_{\mathrm{sh}}(X,\cdot)$ with $X$ fixed:
\begin{align*}
\bigl[P^{(y_0)}_{J_{P,1}}(h)\bigr]_{\mathrm{sh}}(X,y'_0)
=\bigl(P^{(y'_0)}_{J_{P,1}}\bigl([h]_{\mathrm{sh}}(X,\cdot)\bigr)\bigr)(y'_0).
\end{align*}
Since $J_{P,1}=m_P+[0,2^{|S|l})$ with $m_P\in2^{|S|l}\mathbb{N}$, the subspace
$\mathrm{span}\{w_k:k\in J_{P,1}\}=\mathrm{span}\{w_{m_P}w_j:0\leq j<2^{|S|l}\}$
coincides with
$\mathrm{span}\{w_{m_P}\mathbf{1}_I:I\in\mathcal{D}_{|S|l}\}
=\mathrm{span}\{\varphi_{I\times J_{P,1}}:I\in\mathcal{D}_{|S|l}\}$,
and $\{\varphi_{I\times J_{P,1}}:I\in\mathcal{D}_{|S|l}\}$ is an orthonormal
basis of this subspace in $L_2[0,1)$. Expanding the orthogonal projection
$P^{(y'_0)}_{J_{P,1}}$ in this orthonormal basis gives
\begin{align*}
\bigl[P^{(y_0)}_{J_{P,1}}(h)\bigr]_{\mathrm{sh}}(X,y'_0)
=\sum_{I\in\mathcal{D}_{|S|l}}
\bigl\langle[h]_{\mathrm{sh}}(X,\cdot),\,\varphi_{I\times J_{P,1}}\bigr\rangle_{y'_0}\,
\varphi_{I\times J_{P,1}}(y'_0).
\end{align*}
For each $(X,y'_0)\in E'$ and each $0\leq l<k_1$ with $\nu'(X,y'_0)_l=1$, there
is a unique bitile $P\in\mathcal{P}_{\mathrm{all}}$ with $l(P)=l$,
$y'_0\in I_P$, and $\widetilde\nu(X,y'_0)\in J_{P,2}$ (namely
$I_P=I_{|S|l}(y'_0)$ and $J_{P,1}=I^{(|S|)}_l(\nu'(X,y'_0))$), and for this $P$ we
have $(\nu')^{(l+1)}=\bar m_P$, hence $(\nu')^{(k_j+1)}=\bar m_P^{(k_j+1)}$,
$(\nu')_{k_j}=(\bar m_P)_{k_j}$, and
$I^{(q_j)}_{k_j}(\nu')=I^{(q_j)}_{k_j}(\bar m_P)$ for all $1\leq j\leq m$
(since $k_j\geq k_1>l$). Note that for $k_1\leq K'-1$ and $l=K'-1$ we always
have $k_1\leq l$, so the restriction $0\leq l\leq K'-2$ in
$\mathcal{P}_{\mathrm{all}}$ omits no nonzero terms when $m\geq1$; when $m=0$,
if $l=K'-1$ then $n^{(K')}=n^{(l+1)}=0$, so
$P^{(x_i)}_{[n^{(K')},n^{(l+1)})}=P_\emptyset=0$ (as $a'\geq1$), so again no
nonzero terms are omitted.

Consequently, for any $(X,y'_0)\in E'$ (with unsheared point $z=(X,y_0)$) and
any $\mathbf{k}\in\mathcal{K}_m$, substituting the expansion of
$[P^{(y_0)}_{J_{P,1}}(h)]_{\mathrm{sh}}$ above into the definition of
$U^{(S)}_{\nu(z),\mathbf{k}}(f_0)$ and noting that for $y'_0\in I_P$ the sum
over $I\in\mathcal{D}_{|S|l}$ reduces to the single term $I=I_P$ (where
$\varphi_{I_P\times J_{P,1}}=\varphi_{P_1}$), we obtain
\begin{align*}
&\nu'(X,y'_0)_{k_1}\cdots\nu'(X,y'_0)_{k_m}\,
\bigl[U^{(S)}_{\nu'(X,y'_0),\mathbf{k}}(f_0)\bigr]_{\mathrm{sh}}(X,y'_0)\\
&\qquad=\sum_{\substack{P\in\mathcal{P}_{\mathrm{all}}\\l(P)<k_1}}
\mathbf{1}_{I_P}(y'_0)\,\mathbf{1}_{J_{P,2}}\bigl(\widetilde\nu(X,y'_0)\bigr)
\Bigl[P^{(y_0)}_{J_{P,1}}
\Bigl(\prod_{i=1}^{a'}P^{(x_i)}_{[\bar m_P^{(k_1)},\,\bar m_P)}\Bigr)\\
&\qquad\quad\times\Bigl(\prod_{j=1}^m(\bar m_P)_{k_j}
P^{(y_j)}_{I^{(q_j)}_{k_j}(\bar m_P)}\Bigr)
\Bigl(\prod_{j=1}^m\prod_{i=1}^{b_j}
P^{(z_{j,i})}_{[\bar m_P^{(k_{j+1})},\,\bar m_P^{(k_j+1)})}\Bigr)
(f_0)\Bigr]_{\mathrm{sh}}(X,y'_0)\\
&\qquad=\sum_{\substack{P\in\mathcal{P}_{\mathrm{all}}\\l(P)<k_1}}
\mathbf{1}_{I_P}(y'_0)\,\mathbf{1}_{J_{P,2}}\bigl(\widetilde\nu(X,y'_0)\bigr)
\Bigl\langle\Bigl[\Bigl(\prod_{i=1}^{a'}P^{(x_i)}_{[\bar m_P^{(k_1)},\,\bar m_P)}\Bigr)\\
&\qquad\quad\times\Bigl(\prod_{j=1}^m(\bar m_P)_{k_j}
P^{(y_j)}_{I^{(q_j)}_{k_j}(\bar m_P)}\Bigr)
\Bigl(\prod_{j=1}^m\prod_{i=1}^{b_j}
P^{(z_{j,i})}_{[\bar m_P^{(k_{j+1})},\,\bar m_P^{(k_j+1)})}\Bigr)
(f_0)\Bigr]_{\mathrm{sh}}(X,\cdot),\,\varphi_{P_1}\Bigr\rangle_{y'_0}\,
\varphi_{P_1}(y'_0)\\
&\qquad=\sum_{P\in\mathcal{P}_{\mathrm{all}}}
\mathbf{1}_{I_P}(y'_0)\,\mathbf{1}_{J_{P,2}}\bigl(\widetilde\nu(X,y'_0)\bigr)\,
c_{P,\mathbf{k}}(X)\,\varphi_{P_1}(y'_0),
\end{align*}
where the last equality uses \eqref{e6.6} for $l(P)<k_1$ and
$c_{P,\mathbf{k}}(X)=0$ for $l(P)\geq k_1$. Multiplying by
$[g_{\mathbf{k}}]_{\mathrm{sh}}(X,y'_0)$, summing over
$\mathbf{k}\in\mathcal{K}_m$ (which by definition of $\mathcal{K}=\ell_2(\mathcal{K}_m)$
gives $\sum_{\mathbf{k}\in\mathcal{K}_m}c_{P,\mathbf{k}}(X)[g_{\mathbf{k}}]_{\mathrm{sh}}(X,y'_0)
=\langle c_P(X),\,[g]_{\mathrm{sh}}(X,y'_0)\rangle_{\mathcal{K}}$), changing
variables $z=(X,y_0)\mapsto(X,y'_0)$ in the integral over $E'$, and
interchanging the finite sum over $P\in\mathcal{P}_{\mathrm{all}}$ with the
integral in $y'_0$ via Fubini's theorem gives
\begin{align*}
&\int_{E'}\sum_{\mathbf{k}\in\mathcal{K}_m}\nu(z)_{k_1}\cdots\nu(z)_{k_m}\,
\bigl(U^{(S)}_{\nu(z),\mathbf{k}}(f_0)\bigr)(z)\,g_{\mathbf{k}}(z)\,dz\\
&\quad=\int_{[0,1)^{d_2-1}}\int_{E'_X}
\sum_{P\in\mathcal{P}_{\mathrm{all}}}
\mathbf{1}_{I_P}(y'_0)\,\mathbf{1}_{J_{P,2}}\bigl(\widetilde\nu(X,y'_0)\bigr)\,
\langle c_P(X),\,[g]_{\mathrm{sh}}(X,y'_0)\rangle_{\mathcal{K}}\,\varphi_{P_1}(y'_0)\,dy'_0\,dX\\
&\quad=\int_{[0,1)^{d_2-1}}\sum_{P\in\mathcal{P}_{\mathrm{all}}}
\int_{E'_{X,2}(P)}
\langle c_P(X),\,[g]_{\mathrm{sh}}(X,y'_0)\rangle_{\mathcal{K}}\,\varphi_{P_1}(y'_0)\,dy'_0\,dX.
\end{align*}
Omitting the terms with $P\in\mathcal{P}_{\mathrm{all}}\setminus\mathcal{P}(X)$
(for which $\lambda(E'_{X,2}(P))=0$) yields \eqref{e6.5}.
\end{proof}

We now establish the three lemmas for the coefficients $c_P(X)$ in
\eqref{e6.6}.

\begin{lemma}[Integrated Bessel bound]\label{l6.2}
Let $A\subset[0,1)^{d_2}$ and $f$
($|f|\leq\mathbf{1}_A$) be as above, and suppose that to each
$X\in[0,1)^{d_2-1}$ there is assigned a subset
$\mathcal{U}(X)\subset\mathcal{P}_{\mathrm{all}}$ such that
$\{X\in[0,1)^{d_2-1}:P\in\mathcal{U}(X)\}$ is measurable for
every $P\in\mathcal{P}_{\mathrm{all}}$, and for each $X$ the lower halves
$\{P_1:P\in\mathcal{U}(X)\}$ are pairwise disjoint area-$1$ dyadic Walsh tiles
in $[0,1)\times[0,2^{K_1})$. Then
\begin{align}\label{e6.7}
\int_{[0,1)^{d_2-1}}\sum_{P\in\mathcal{U}(X)}
\|c_P(X)\|_{\mathcal{K}}^2\,dX
\leq4^{a'+1}\,\lambda(A).
\end{align}
\end{lemma}

\begin{proof}
Expand the Walsh polynomial $F_0=[f_0]_{\mathrm{sh}}$ in the
$d_2$-dimensional Walsh system in the variables
$(X,y'_0)=(x_1,\dots,x_{a'},\,y_1,\dots,y_m,\,\{z_{j,i}\},\,y'_0)$:
\begin{align*}
F_0(X,y'_0)=\sum_{\boldsymbol{\alpha},\boldsymbol{\beta},\boldsymbol{\eta},m_0}
\widehat F_0(\boldsymbol{\alpha},\boldsymbol{\beta},\boldsymbol{\eta},m_0)\,
w_{m_0}(y'_0)\prod_{i=1}^{a'}w_{\alpha_i}(x_i)
\prod_{j=1}^mw_{\beta_j}(y_j)
\prod_{j=1}^m\prod_{i=1}^{b_j}w_{\eta_{j,i}}(z_{j,i}),
\end{align*}
where the finite sum runs over
$\boldsymbol{\alpha}=(\alpha_1,\dots,\alpha_{a'})\in\mathbb{N}^{a'}$,
$\boldsymbol{\beta}=(\beta_1,\dots,\beta_m)\in\mathbb{N}^m$,
$\boldsymbol{\eta}=\{\eta_{j,i}\}_{1\leq j\leq m,\,1\leq i\leq b_j}$
($\eta_{j,i}\in\mathbb{N}$), and $m_0\in\mathbb{N}$. For each
$\mathbf{k}=(k_1,\dots,k_m)\in\mathcal{K}_m$, let $\Lambda_{\mathbf{k}}$ be the
set of all frequency tuples
$(\boldsymbol{\alpha},\boldsymbol{\beta},\boldsymbol{\eta},m_0)$ that, with
$j_0:=\tau^{|S|}(m_0)$ and the fixed tuple $\mathbf{q}=(q_1,\dots,q_m)$
($q_j\geq1$) (recalling from \cref{s2} that
$\ell(n)=\max\{k\in\mathbb{N}:n_k=1\}$ for $n\geq1$), satisfy:
\begin{enumerate}
\item $1\leq\alpha_i<2^{k_1}$ and $(j_0)_{\ell(\alpha_i)}=1$ for all
$1\leq i\leq a'$;
\item $\beta_j\in[2^{q_jk_j},2^{q_jk_j+1})$ and $(j_0)_{k_j}=1$ for all
$1\leq j\leq m$;
\item $\eta_{j,i}\in[2^{k_j+1},2^{k_{j+1}})$ and $(j_0)_{\ell(\eta_{j,i})}=1$
for all $1\leq j\leq m$ and $1\leq i\leq b_j$.
\end{enumerate}
(When $m=0$, conditions (2) and (3) are empty and $k_1=K'$.) Define
$H_{\mathbf{k}}\in L_2([0,1)^{d_2})$ by restricting the
Walsh--Fourier expansion of $F_0$ to $\Lambda_{\mathbf{k}}$:
\begin{align*}
H_{\mathbf{k}}(X,y'_0)
:=\sum_{(\boldsymbol{\alpha},\boldsymbol{\beta},\boldsymbol{\eta},m_0)\in\Lambda_{\mathbf{k}}}
&\widehat F_0(\boldsymbol{\alpha},\boldsymbol{\beta},\boldsymbol{\eta},m_0)\,
w_{m_0}(y'_0)\\
&\times\prod_{i=1}^{a'}w_{\alpha_i}(x_i)
\prod_{j=1}^mw_{\beta_j}(y_j)
\prod_{j=1}^m\prod_{i=1}^{b_j}w_{\eta_{j,i}}(z_{j,i}).
\end{align*}
For any distinct $\mathbf{k}=(k_1,\dots,k_m)$ and
$\mathbf{k}'=(k'_1,\dots,k'_m)$ in $\mathcal{K}_m$, there exists at least one
index $j\in\{1,\dots,m\}$ such that $k_j\neq k'_j$; since $q_j\geq1$, we have
$q_jk_j\neq q_jk'_j$, so the intervals $[2^{q_jk_j},2^{q_jk_j+1})$ and
$[2^{q_jk'_j},2^{q_jk'_j+1})$ for $\beta_j$ are disjoint, and hence
$\Lambda_{\mathbf{k}}\cap\Lambda_{\mathbf{k}'}=\emptyset$.
Thus the sets $\{\Lambda_{\mathbf{k}}\}_{\mathbf{k}\in\mathcal{K}_m}$ are
pairwise disjoint.
Hence, by Parseval's identity, the $\mathcal{K}$-valued function
$H:=(H_{\mathbf{k}})_{\mathbf{k}\in\mathcal{K}_m}$ satisfies
\begin{align*}
\|H\|_{L_2([0,1)^{d_2};\mathcal{K})}^2
&=\sum_{\mathbf{k}\in\mathcal{K}_m}\|H_{\mathbf{k}}\|_{L_2([0,1)^{d_2})}^2\\
&=\sum_{\mathbf{k}\in\mathcal{K}_m}
\sum_{(\boldsymbol{\alpha},\boldsymbol{\beta},\boldsymbol{\eta},m_0)\in\Lambda_{\mathbf{k}}}
\bigl|\widehat F_0(\boldsymbol{\alpha},\boldsymbol{\beta},\boldsymbol{\eta},m_0)\bigr|^2
\leq\|F_0\|_{L_2([0,1)^{d_2})}^2\leq\lambda(A).
\end{align*}

We claim that for every $P\in\mathcal{P}_{\mathrm{all}}$ ($l=l(P)$) and every
$\mathbf{k}\in\mathcal{K}_m$,
\begin{align}\label{e6.8}
c_{P,\mathbf{k}}(X)
=\Bigl\langle\Bigl(\prod_{i=1}^{a'}\bigl(I-\mathbb{E}^{(x_i)}_{l+1}\bigr)\Bigr)
(H_{\mathbf{k}})(X,\cdot),\,\varphi_{P_1}\Bigr\rangle_{y'_0}.
\end{align}
To verify \eqref{e6.8}, note first that if $k_1\leq l$, then every frequency in
the support of $H_{\mathbf{k}}$ satisfies $\alpha_i<2^{k_1}\leq2^{l+1}$, so
$(I-\mathbb{E}^{(x_i)}_{l+1})(H_{\mathbf{k}})=0$ (since $a'\geq1$), matching
$c_{P,\mathbf{k}}(X)=0$. Assume therefore that $k_1>l$. For every
$m_0\in J_{P,1}=m_P+[0,2^{|S|l})$, we have
$(j_0)^{(l+1)}=\tau^{|S|}(m_P)=\bar m_P$, and hence $(j_0)_j=(\bar m_P)_j$ for
all $j\geq l+1$. Comparing the sheared frequencies in \eqref{e6.4} with the
three frequency projections in \eqref{e6.6} (recalling that for any
$u,v\in\mathbb{N}$, the inequality $u<v$ holds if and only if $u\neq v$ and
$v_{\ell(u\oplus v)}=1$):
\begin{itemize}
\item For each $1\leq i\leq a'$, we have $m_i\in[\bar m_P^{(k_1)},\bar m_P)$ if
and only if $m_i$ agrees with $\bar m_P$ at all bits $\geq k_1$, differs from
$\bar m_P$ at some bit $<k_1$, and satisfies
$(\bar m_P)_{\ell(m_i\oplus\bar m_P)}=1$. Since $\bar m_P\in2^{l+1}\mathbb{N}$
has all bits $<l+1$ equal to $0$ and agrees with $j_0$ at all bits $\geq l+1$
(in particular at all bits $\geq k_1$, as $k_1\geq l+1$), agreement of $m_i$
with $\bar m_P$ at all bits $\geq k_1$ is equivalent to
$\alpha_i=m_i\oplus j_0<2^{k_1}$, while
$(\bar m_P)_{\ell(m_i\oplus\bar m_P)}=1$ forces
$\ell(m_i\oplus\bar m_P)\geq l+1$ and hence
$\ell(m_i\oplus\bar m_P)=\ell(\alpha_i)$. Thus
$m_i\in[\bar m_P^{(k_1)},\bar m_P)$ holds if and only if $\alpha_i<2^{k_1}$,
$\ell(\alpha_i)\geq l+1$ (i.e., $\alpha_i\geq2^{l+1}$), and
$(j_0)_{\ell(\alpha_i)}=(\bar m_P)_{\ell(\alpha_i)}=1$;
\item For each $1\leq j\leq m$, since $k_j\geq k_1>l$, the two conditions
$(\bar m_P)_{k_j}=1$ and $n_j\in I^{(q_j)}_{k_j}(\bar m_P)$ hold simultaneously
if and only if $(j_0)_{k_j}=1$ and
$\beta_j=n_j\oplus\tau_{q_j}(j_0)\in[2^{q_jk_j},2^{q_jk_j+1})$;
\item For each $j,i$, since $k_{j+1}>k_j\geq k_1>l$, we have
$\gamma_{j,i}\in[\bar m_P^{(k_{j+1})},\bar m_P^{(k_j+1)})$ if and only if
$\eta_{j,i}=\gamma_{j,i}\oplus j_0\in[2^{k_j+1},2^{k_{j+1}})$ and
$(j_0)_{\ell(\eta_{j,i})}=(\bar m_P)_{\ell(\eta_{j,i})}=1$.
\end{itemize}
Because $\varphi_{P_1}$ has Walsh--Fourier support in $J_{P,1}$, taking the
inner product with $\varphi_{P_1}$ in $y'_0$ annihilates every term with
$m_0\notin J_{P,1}$ on both sides of \eqref{e6.8}. On the left-hand side, by
\eqref{e6.6} and \eqref{e6.4}, the projections retain precisely those frequency
tuples $(\boldsymbol{\alpha},\boldsymbol{\beta},\boldsymbol{\eta},m_0)$ (with
$m_0\in J_{P,1}$) satisfying the three conditions above, which by the three
equivalences means $(\boldsymbol{\alpha},\boldsymbol{\beta},\boldsymbol{\eta},m_0)\in\Lambda_{\mathbf{k}}$
together with $\alpha_i\geq2^{l+1}$ for every $1\leq i\leq a'$. On the
right-hand side, since $\mathbb{E}^{(x_i)}_{l+1}=P^{(x_i)}_{[0,2^{l+1})}$, the
operator $I-\mathbb{E}^{(x_i)}_{l+1}$ leaves $w_{\alpha_i}(x_i)$ unchanged when
$\alpha_i\geq2^{l+1}$ and annihilates it when $\alpha_i<2^{l+1}$; thus
$\prod_{i=1}^{a'}(I-\mathbb{E}^{(x_i)}_{l+1})(H_{\mathbf{k}})$ retains
precisely the same frequency tuples, and taking the inner product with
$\varphi_{P_1}$ in $y'_0$ yields \eqref{e6.8}.

Now expand
\begin{align*}
\prod_{i=1}^{a'}\bigl(I-\mathbb{E}^{(x_i)}_{l+1}\bigr)
=\sum_{J\subset\{1,\dots,a'\}}(-1)^{|J|}\,\mathbb{E}^{(J)}_l,
\qquad
\mathbb{E}^{(J)}_l:=\prod_{i\in J}\mathbb{E}^{(x_i)}_{l+1},
\end{align*}
with $\mathbb{E}^{(\emptyset)}_l:=I$. For each subset
$J\subset\{1,\dots,a'\}$, define an increasing filtration
$\{\widetilde{\mathcal{F}}^{(J)}_k\}_{0\leq k\leq K_1}$ on
$[0,1)^{d_2-1}$ as follows: for $k=|S|l+j$ ($0\leq l<K'$,
$0\leq j<|S|$), let $\widetilde{\mathcal{F}}^{(J)}_{|S|l+j}$ be the
$\sigma$-algebra generated by $\mathcal{D}_{l+1}$ in each coordinate
$x_i$ ($i\in J$) and by the full Borel $\sigma$-algebra in all other
coordinates of $X$; at $k=K_1=|S|K'$, set
$\widetilde{\mathcal{F}}^{(J)}_{K_1}:=\widetilde{\mathcal{F}}^{(J)}_{K_1-1}$.
Then at index $k(P)=|S|l$ ($0\leq l\leq K'-2$), the conditional expectation with
respect to $\widetilde{\mathcal{F}}^{(J)}_{k(P)}$ is precisely
$\mathbb{E}^{(J)}_l$.

Since $\mathbb{E}^{(J)}_{l(P)}$ acts only in some coordinates of $X$
while $\langle\cdot,\varphi_{P_1}\rangle_{y'_0}$ integrates only in $y'_0$, they
commute by Fubini's theorem. Substituting the expansion above into \eqref{e6.8}
and applying Cauchy--Schwarz over the $2^{a'}$ subsets
$J\subset\{1,\dots,a'\}$ gives
\begin{align*}
\|c_P(X)\|_{\mathcal{K}}^2
\leq2^{a'}\sum_{J\subset\{1,\dots,a'\}}
\bigl\|\mathbb{E}^{(J)}_{l(P)}\bigl(\langle H,\varphi_{P_1}\rangle_{y'_0}\bigr)(X)\bigr\|_{\mathcal{K}}^2.
\end{align*}
Because the lower halves $\{P_1:P\in\mathcal{U}(X)\}$ are pairwise
disjoint for each fixed $X$, the wave packets
$\{\varphi_{P_1}:P\in\mathcal{U}(X)\}$ are orthonormal in $L_2[0,1)$ (in the
variable $y'_0$). Summing the preceding inequality over $P\in\mathcal{U}(X)$,
integrating over $X$, and separating the term $J=\emptyset$ from the $2^{a'}-1$
nonempty subsets $J$, we apply Bessel's inequality in $L_2([0,1);\mathcal{K})$
in the variable $y'_0$ for each fixed $X$ to the first term and \cref{t3.4}
(with filtration $\{\widetilde{\mathcal{F}}^{(J)}_k\}$ and $R=P_1$) to each
nonempty $J$:
\begin{align*}
&\int_{[0,1)^{d_2-1}}\sum_{P\in\mathcal{U}(X)}
\|c_P(X)\|_{\mathcal{K}}^2\,dX\\
&\qquad\leq2^{a'}\int_{[0,1)^{d_2-1}}\sum_{P\in\mathcal{U}(X)}
\bigl\|\langle H(X,\cdot),\varphi_{P_1}\rangle_{y'_0}\bigr\|_{\mathcal{K}}^2\,dX\\
&\qquad\quad+2^{a'}\sum_{\substack{J\subset\{1,\dots,a'\}\\J\neq\emptyset}}
\int_{[0,1)^{d_2-1}}\sum_{P\in\mathcal{U}(X)}
\bigl\|\mathbb{E}^{(J)}_{l(P)}\bigl(\langle H,\varphi_{P_1}\rangle_{y'_0}\bigr)(X)\bigr\|_{\mathcal{K}}^2\,dX\\
&\qquad\leq2^{a'}\int_{[0,1)^{d_2-1}}
\|H(X,\cdot)\|_{L_2([0,1);\mathcal{K})}^2\,dX
+2^{a'}\sum_{\substack{J\subset\{1,\dots,a'\}\\J\neq\emptyset}}
4\,\|H\|_{L_2([0,1)^{d_2};\mathcal{K})}^2\\
&\qquad=2^{a'}\bigl(1+4(2^{a'}-1)\bigr)\,\|H\|_{L_2([0,1)^{d_2};\mathcal{K})}^2\\
&\qquad=2^{a'}(4\cdot2^{a'}-3)\,\|H\|_{L_2([0,1)^{d_2};\mathcal{K})}^2
\leq4^{a'+1}\,\lambda(A),
\end{align*}
which proves \eqref{e6.7}.
\end{proof}

Combining \cref{l4.1} with \cref{l6.2} yields a coupled
size--density summation bound, which both gives a self-contained restricted
weak-type $(2,2)$ estimate without any induction hypothesis and handles the
general size-bounded case needed in \cref{t6.5}.

\begin{lemma}[Coupled size--density bound]\label{l6.3}
Let $A,E\subset[0,1)^{d_2}$ be measurable sets of positive measure, let $f$
be measurable with $|f|\leq\mathbf{1}_A$, and let
$\nu\colon[0,1)^{d_2}\to\{0,\dots,2^{K'}-1\}$ and
$g\colon[0,1)^{d_2}\to\mathcal{K}$ be measurable with
$\|g\|_{\mathcal{K}}\leq\mathbf{1}_E$. Then for every measurable subset
$E'\subset E$:
\begin{enumerate}
\item \emph{(Restricted weak-type $(2,2)$ bound.)}
\begin{align}\label{e6.9}
\Bigl|\int_{E'}\sum_{\mathbf{k}\in\mathcal{K}_m}\nu(z)_{k_1}\cdots\nu(z)_{k_m}\,
\bigl(U^{(S)}_{\nu(z),\mathbf{k}}(f_0)\bigr)(z)\,g_{\mathbf{k}}(z)\,dz\Bigr|
\leq192\cdot2^{a'+1}\,\lambda(A)^{1/2}\lambda(E)^{1/2}.
\end{align}
\item \emph{(Size-bounded estimate.)} If $\sigma>0$ is such
that $\mathrm{size}_X(\mathcal{P}(X))\leq\sigma$ for almost every
$X\in[0,1)^{d_2-1}$ and
$\delta_0:=\sigma^2\lambda(E)/(4^{a'+1}\lambda(A))\leq1$, then
\begin{align*}
&\Bigl|\int_{E'}\sum_{\mathbf{k}\in\mathcal{K}_m}\nu(z)_{k_1}\cdots\nu(z)_{k_m}\,
\bigl(U^{(S)}_{\nu(z),\mathbf{k}}(f_0)\bigr)(z)\,g_{\mathbf{k}}(z)\,dz\Bigr|\\
&\qquad\leq\bigl(24\log_2(2/\delta_0)+144\bigr)\,\sigma\,\lambda(E).
\end{align*}
\end{enumerate}
\end{lemma}

\begin{proof}
By \eqref{e6.5} and the triangle inequality, the left-hand side of
both \eqref{e6.9} and part~(2) is bounded by
\begin{align}\label{e6.10}
\int_{[0,1)^{d_2-1}}\Bigl|\sum_{P\in\mathcal{P}(X)}
\int_{E'_{X,2}(P)}\langle c_P(X),\,[g]_{\mathrm{sh}}(X,y'_0)\rangle_{\mathcal{K}}\,
\varphi_{P_1}(y'_0)\,dy'_0\Bigr|\,dX.
\end{align}
Throughout the proof, for each fixed $X\in[0,1)^{d_2-1}$, we apply
\cref{l4.1} with $E_0=E'_X$ (the $X$-section of $E'\subset E$ in sheared
coordinates), stopping index $y'_0\mapsto\widetilde\nu(X,y'_0)$, and function
$y'_0\mapsto[g]_{\mathrm{sh}}(X,y'_0)\mathbf{1}_{E'_X}(y'_0)$ (whose
$\mathcal{K}$-norm is at most $\mathbf{1}_{E'_X}$ since
$\|g\|_{\mathcal{K}}\leq\mathbf{1}_E$ and $E'\subset E$). Since
$\mathcal{P}_{\mathrm{all}}$ is finite, fixing an enumeration of its elements
makes the tree partitions in \cref{l4.1}(2)--(3) deterministic for each
$X\in[0,1)^{d_2-1}$; hence all resulting tree collections and
remainders depend measurably on $X$, and we may integrate over $X$.

We first prove an auxiliary bound for any measurable subcollection
$\mathcal{P}_0(X)\subset\mathcal{P}(X)$ (meaning that
$\{X:P\in\mathcal{P}_0(X)\}$ is measurable for every
$P\in\mathcal{P}_{\mathrm{all}}$) satisfying
$\mathrm{size}_X(\mathcal{P}_0(X))\leq\widetilde\sigma$ and
$\mathrm{dens}_X(\mathcal{P}_0(X))\leq\widetilde\delta$ for almost every $X$,
where $\widetilde\sigma>0$ and $\widetilde\delta\in(0,1]$ satisfy
$\widetilde\delta=\widetilde\sigma^2\lambda(E)/(4^{a'+1}\lambda(A))$. We claim
that
\begin{align}\label{e6.11}
\int_{[0,1)^{d_2-1}}\Bigl|\sum_{P\in\mathcal{P}_0(X)}
\int_{E'_{X,2}(P)}\langle c_P(X),\,[g]_{\mathrm{sh}}(X,y'_0)\rangle_{\mathcal{K}}\,
\varphi_{P_1}(y'_0)\,dy'_0\Bigr|\,dX
\leq144\,\widetilde\sigma\,\lambda(E).
\end{align}
To prove \eqref{e6.11}, set $\sigma_k:=2^{-k}\widetilde\sigma$ and
$\delta_k:=2^{-2k}\widetilde\delta$ for $k\in\mathbb{N}$. We construct
inductively a decreasing sequence of remainders
$\mathcal{P}_0(X)\supset\mathcal{P}_1(X)\supset\dots$ with
$\mathrm{size}_X(\mathcal{P}_k(X))\leq\sigma_k$ and
$\mathrm{dens}_X(\mathcal{P}_k(X))\leq\delta_k$ as follows. Given
$\mathcal{P}_k(X)$, we first apply \cref{l4.1}(3) at threshold $\sigma_k$,
which partitions $\mathcal{P}_k(X)$ into finitely many trees
$T^{(k)}_1(X),\dots,T^{(k)}_{M_k(X)}(X)$ (whose up-tiles have pairwise disjoint
lower halves) and a remainder $\mathcal{P}'_k(X)\subset\mathcal{P}_k(X)$ with
$\mathrm{size}_X(\mathcal{P}'_k(X))\leq\sigma_k/2=\sigma_{k+1}$; since
$\mathcal{P}'_k(X)\subset\mathcal{P}_k(X)$, we still have
$\mathrm{dens}_X(\mathcal{P}'_k(X))\leq\delta_k$. By the triangle inequality,
\cref{l4.1}(1) (equation \eqref{e4.1}), \cref{l4.1}(3) (equation \eqref{e4.3}),
and \cref{l6.2}, the contribution of the trees
$T^{(k)}_1(X),\dots,T^{(k)}_{M_k(X)}(X)$ to \eqref{e6.11} satisfies
\begin{align*}
&\int_{[0,1)^{d_2-1}}\sum_{j=1}^{M_k(X)}\Bigl|\sum_{P\in T^{(k)}_j(X)}
\int_{E'_{X,2}(P)}\langle c_P(X),\,[g]_{\mathrm{sh}}(X,y'_0)\rangle_{\mathcal{K}}\,
\varphi_{P_1}(y'_0)\,dy'_0\Bigr|\,dX\\
&\qquad\leq\int_{[0,1)^{d_2-1}}\sum_{j=1}^{M_k(X)}
12\,|I_{T^{(k)}_j(X)}|\,\sigma_k\delta_k\,dX\\
&\qquad\leq\int_{[0,1)^{d_2-1}}12\,\sigma_k\delta_k\cdot\frac4{\sigma_k^2}
\sum_{P\in\bigcup_{j=1}^{M_k(X)}T^{(k)}_{j,u}(X)}\|c_P(X)\|_{\mathcal{K}}^2\,dX\\
&\qquad\leq12\,\sigma_k\delta_k\cdot\frac{4\cdot4^{a'+1}\lambda(A)}{\sigma_k^2} =48\cdot2^{-k}\,\widetilde\sigma\,\lambda(E),
\end{align*}
where the last equality uses the hypothesis
$\widetilde\delta=\widetilde\sigma^2\lambda(E)/(4^{a'+1}\lambda(A))$.
Next, we apply \cref{l4.1}(2) to $\mathcal{P}'_k(X)$ at threshold $\delta_k$,
partitioning $\mathcal{P}'_k(X)$ into finitely many trees
$\widetilde T^{(k)}_1(X)$, $\dots$, $\widetilde T^{(k)}_{\widetilde M_k(X)}(X)$
and a remainder $\mathcal{P}''_k(X)$ with
$\mathrm{dens}_X(\mathcal{P}''_k(X))\leq\delta_k/2$. Applying \cref{l4.1}(2)
a second time to $\mathcal{P}''_k(X)$ at threshold $\delta_k/2$ partitions it
into finitely many trees $\widehat T^{(k)}_1(X)$, $\dots$,
$\widehat T^{(k)}_{\widehat M_k(X)}(X)$ and a remainder
$\mathcal{P}_{k+1}(X)\subset\mathcal{P}'_k(X)$ satisfying
$\mathrm{dens}_X(\mathcal{P}_{k+1}(X))\leq\delta_k/4=\delta_{k+1}$; since
$\mathcal{P}_{k+1}(X)\subset\mathcal{P}'_k(X)$, we also have
$\mathrm{size}_X(\mathcal{P}_{k+1}(X))\leq\sigma_{k+1}$. Using
$\mathrm{size}_X(\mathcal{P}''_k(X))\leq\mathrm{size}_X(\mathcal{P}'_k(X))\leq\sigma_k/2$,
\cref{l4.1}(1) and~(2) (equations \eqref{e4.1}--\eqref{e4.2}), and Fubini's
theorem, the combined contribution of these two groups of trees satisfies
\begin{align*}
&\int_{[0,1)^{d_2-1}}\Bigl(
\sum_{j=1}^{\widetilde M_k(X)}\Bigl|\sum_{P\in\widetilde T^{(k)}_j(X)}
\int_{E'_{X,2}(P)}\langle c_P(X),\,[g]_{\mathrm{sh}}(X,y'_0)\rangle_{\mathcal{K}}\,
\varphi_{P_1}(y'_0)\,dy'_0\Bigr|\\
&\qquad\qquad+\sum_{j=1}^{\widehat M_k(X)}\Bigl|\sum_{P\in\widehat T^{(k)}_j(X)}
\int_{E'_{X,2}(P)}\langle c_P(X),\,[g]_{\mathrm{sh}}(X,y'_0)\rangle_{\mathcal{K}}\,
\varphi_{P_1}(y'_0)\,dy'_0\Bigr|\Bigr)\,dX\\
&\qquad\leq\int_{[0,1)^{d_2-1}}\Bigl(
\sum_{j=1}^{\widetilde M_k(X)}12\,|I_{\widetilde T^{(k)}_j(X)}|\,\frac{\sigma_k}2\delta_k
+\sum_{j=1}^{\widehat M_k(X)}12\,|I_{\widehat T^{(k)}_j(X)}|\,\frac{\sigma_k}2\frac{\delta_k}2\Bigr)\,dX\\
&\qquad\leq\int_{[0,1)^{d_2-1}}\Bigl(
6\,\sigma_k\delta_k\cdot\frac2{\delta_k}\,\lambda(E'_X)
+6\,\sigma_k\frac{\delta_k}2\cdot\frac2{\delta_k/2}\,\lambda(E'_X)\Bigr)\,dX\\
&\qquad=12\,\sigma_k\,\lambda(E')+12\,\sigma_k\,\lambda(E')
\leq24\cdot2^{-k}\,\widetilde\sigma\,\lambda(E).
\end{align*}
Because $\mathcal{P}(X)$ is finite and every $P\in\mathcal{P}(X)$ satisfies
$\mathrm{dens}_X(\{P\})\geq\lambda(E'_X(P))/|I_P|\geq\lambda(E'_{X,2}(P))/|I_P|>0$,
the remainder $\mathcal{P}_k(X)$ becomes empty once $\delta_k$ is smaller than
$\min_{P\in\mathcal{P}(X)}\lambda(E'_{X,2}(P))/|I_P|$ (or immediately if
$\mathcal{P}(X)=\emptyset$). Thus $\mathcal{P}_0(X)$ is partitioned into the
trees constructed over $k=0,1,\dots$, and summing the two bounds above over
$k=0,1,\dots$ yields
\begin{align*}
&\int_{[0,1)^{d_2-1}}\Bigl|\sum_{P\in\mathcal{P}_0(X)}
\int_{E'_{X,2}(P)}\langle c_P(X),\,[g]_{\mathrm{sh}}(X,y'_0)\rangle_{\mathcal{K}}\,
\varphi_{P_1}(y'_0)\,dy'_0\Bigr|\,dX\\
&\qquad\leq\sum_{k=0}^\infty(48+24)\cdot2^{-k}\,\widetilde\sigma\,\lambda(E)
=144\,\widetilde\sigma\,\lambda(E),
\end{align*}
which proves \eqref{e6.11}.

To prove (1), set $\sigma_0:=(4^{a'+1}\lambda(A)/\lambda(E))^{1/2}$. Notice
that for almost every $X$, we have $\mathrm{dens}_X(\mathcal{P}(X))\leq1$, and
since $\mathcal{P}(X)$ is finite, its size is finite. Let
$k_0=k_0(X)\in\mathbb{N}$ be the smallest integer such that
$\mathrm{size}_X(\mathcal{P}(X))\leq2^{k_0}\sigma_0$. Set
$\mathcal{Q}_{k_0}(X):=\mathcal{P}(X)$ and $N_k(X):=0$ for all $k>k_0$. If
$k_0\geq1$, we apply \cref{l4.1}(3) successively for $k=k_0,k_0-1,\dots,1$:
since $\mathrm{size}_X(\mathcal{Q}_k(X))\leq2^k\sigma_0$, \cref{l4.1}(3)
partitions $\mathcal{Q}_k(X)$ into finitely many trees
$T_{k,1}(X)$, $\dots$, $T_{k,N_k(X)}(X)$ (whose up-tiles have pairwise disjoint
lower halves) and a remainder $\mathcal{Q}_{k-1}(X)$ with
$\mathrm{size}_X(\mathcal{Q}_{k-1}(X))\leq2^{k-1}\sigma_0$. After the step
$k=1$ (or immediately if $k_0=0$), we obtain the remaining collection
$\mathcal{P}_0(X):=\mathcal{Q}_0(X)$ with
$\mathrm{size}_X(\mathcal{P}_0(X))\leq\sigma_0$ and
$\mathrm{dens}_X(\mathcal{P}_0(X))\leq1$. For each $k\geq1$, by \cref{l4.1}(1),
\cref{l4.1}(3), and \cref{l6.2},
\begin{align*}
&\int_{[0,1)^{d_2-1}}\sum_{j=1}^{N_k(X)}\Bigl|\sum_{P\in T_{k,j}(X)}
\int_{E'_{X,2}(P)}\langle c_P(X),\,[g]_{\mathrm{sh}}(X,y'_0)\rangle_{\mathcal{K}}\,
\varphi_{P_1}(y'_0)\,dy'_0\Bigr|\,dX\\
&\qquad\leq\int_{[0,1)^{d_2-1}}\sum_{j=1}^{N_k(X)}
12\,|I_{T_{k,j}(X)}|\,(2^k\sigma_0)\cdot1\,dX\\
&\qquad\leq\int_{[0,1)^{d_2-1}}12\,(2^k\sigma_0)\cdot
\frac4{(2^k\sigma_0)^2}
\sum_{P\in\bigcup_{j=1}^{N_k(X)}T_{k,j,u}(X)}\|c_P(X)\|_{\mathcal{K}}^2\,dX\\
&\qquad\leq\frac{48\cdot4^{a'+1}\lambda(A)}{2^k\sigma_0}
=48\cdot2^{-k}\cdot2^{a'+1}\,\lambda(A)^{1/2}\lambda(E)^{1/2}.
\end{align*}
Summing over $k=1,2,\dots$ gives at most
$48\cdot2^{a'+1}\lambda(A)^{1/2}\lambda(E)^{1/2}$. Applying \eqref{e6.11} to
$\mathcal{P}_0(X)$ with $\widetilde\sigma=\sigma_0$ and $\widetilde\delta=1$
adds at most
$144\,\sigma_0\lambda(E)=144\cdot2^{a'+1}\lambda(A)^{1/2}\lambda(E)^{1/2}$.
Inserting both bounds into \eqref{e6.10} gives
$(48+144)\cdot2^{a'+1}\lambda(A)^{1/2}\lambda(E)^{1/2}$, proving \eqref{e6.9}.

To prove (2), choose $m_0\in\mathbb{N}$ such that
$2^{-m_0}\leq\delta_0<2^{-m_0+1}$, so $m_0\leq\log_2(2/\delta_0)$. For almost
every $X$, starting from $\mathcal{P}(X)$ (which has
$\mathrm{size}_X(\mathcal{P}(X))\leq\sigma$ and
$\mathrm{dens}_X(\mathcal{P}(X))\leq1$), we apply \cref{l4.1}(2) $m_0$ times
at thresholds $2^{-k}$ ($0\leq k\leq m_0-1$). This partitions $\mathcal{P}(X)$
into trees $T_{k,1}(X),\dots,T_{k,L_k(X)}(X)$ ($0\leq k\leq m_0-1$) and a
remaining collection $\mathcal{P}_0(X)$ with
$\mathrm{size}_X(\mathcal{P}_0(X))\leq\sigma$ and
$\mathrm{dens}_X(\mathcal{P}_0(X))\leq2^{-m_0}\leq\delta_0$. By \cref{l4.1}(1)
and~(2), the trees at step $k$ satisfy
\begin{align*}
&\int_{[0,1)^{d_2-1}}\sum_{j=1}^{L_k(X)}\Bigl|\sum_{P\in T_{k,j}(X)}
\int_{E'_{X,2}(P)}\langle c_P(X),\,[g]_{\mathrm{sh}}(X,y'_0)\rangle_{\mathcal{K}}\,
\varphi_{P_1}(y'_0)\,dy'_0\Bigr|\,dX\\
&\qquad\leq\int_{[0,1)^{d_2-1}}\sum_{j=1}^{L_k(X)}
12\,|I_{T_{k,j}(X)}|\,\sigma\cdot2^{-k}\,dX\\
&\qquad\leq\int_{[0,1)^{d_2-1}}12\,\sigma\cdot2^{-k}\cdot
\frac2{2^{-k}}\,\lambda(E'_X)\,dX
=24\,\sigma\,\lambda(E')
\leq24\,\sigma\,\lambda(E).
\end{align*}
Summing over $k=0,\dots,m_0-1$ gives at most
$24m_0\sigma\lambda(E)\leq24\log_2(2/\delta_0)\sigma\lambda(E)$. Applying
\eqref{e6.11} to $\mathcal{P}_0(X)$ with $\widetilde\sigma=\sigma$ and
$\widetilde\delta=\delta_0$ adds at most $144\sigma\lambda(E)$, and inserting
both bounds into \eqref{e6.10} yields part (2).
\end{proof}

Next, we establish the scale-free tree-size reduction. Define the master size
operator $\mathcal{S}(F_0)(X,y'_0)$ as the sum of the following $3^{a'}$
nonnegative functions of types~(1)--(3), evaluated in sheared coordinates
$(X,y'_0)$:
\begin{enumerate}
\item $M^{(y'_0)}\bigl([\mathcal{T}^{(a';1;m;\mathbf{q};\mathbf{b})}(f_0)]_{\mathrm{sh}}(X,\cdot)\bigr)(y'_0)$
(one term, where $\mathcal{T}^{(a';1;m;\mathbf{q};\mathbf{b})}$ acts on the
$X$-coordinates of $f_0$ with $y_0$ frozen);
\item for each nonempty subset $J_M\subset\{1,\dots,a'\}$, recalling that
$S=\{a'+1,\dots,a\}$ and setting $S':=S\cup J_M$ (so $|S'|=|S|+|J_M|>|S|$), the
operator
\begin{align*}
M^{(y'_0)}\bigl([\mathcal{T}^{(S')}(f_0)]_{\mathrm{sh}}(X,\cdot)\bigr)(y'_0)
\end{align*}
($2^{a'}-1$ terms, where $\mathcal{T}^{(S')}$ acts on $f_0$ after applying
$\Phi_{1,|S|-1}^{-1}$ from \cref{l2.1} to $y_0$ to recover
$(x_{a'+1},\dots,x_a)$, or equivalently with $\prod_{i\in S}P^{(x_i)}_{I_l}$
replaced by $P^{(y_0)}_{I^{(|S|)}_l}$);
\item for each partition $\{1,\dots,a'\}=J_L\cup J_M\cup J_R$ with
$|J_R|\geq1$, setting the $(m+1)$-dimensional vectors
\begin{align*}
\widetilde{\mathbf{q}}:=\bigl(|S|+|J_M|,\,q_1,\dots,q_m\bigr),
\qquad
\widetilde{\mathbf{b}}:=\bigl(|J_L|,\,b_1,\dots,b_m\bigr),
\end{align*}
the operator
\begin{align*}
\bigl(\mathcal{T}^{(|J_R|;1;m+1;\widetilde{\mathbf{q}};\widetilde{\mathbf{b}})}(\widetilde f_0)\bigr)
\bigl(\Psi_{J_M}(X,y'_0)\bigr)
\end{align*}
($3^{a'}-2^{a'}$ terms). Here
$\Psi_{J_M}\colon[0,1)^{d_2}\to[0,1)^{d_2-|J_M|}$
is the measure-preserving bijection that first passes from sheared
coordinates $(X,y'_0)$ back to $(X,y_0)$ (with $y_0=y'_0\dot+\zeta_{|S|}(Z(X))$)
and then merges the $|J_M|+1$ coordinates $(\{x_i\}_{i\in J_M},y_0)$ into a
single variable
$\widetilde y_0:=\Phi_{|S|,|J_M|}(\{x_i\}_{i\in J_M},y_0)\in[0,1)$ via the
bijection $\Phi_{|S|,|J_M|}$ of \cref{l2.1}, leaving all remaining coordinates
unchanged:
\begin{align*}
\Psi_{J_M}(X,y'_0)
:=\Bigl(\{x_i\}_{i\in J_R},\,\Phi_{|S|,|J_M|}\bigl(\{x_i\}_{i\in J_M},y_0\bigr),\,
y_1,\dots,y_m,\,\{x_i\}_{i\in J_L},\,\{z_{j,i}\}\Bigr),
\end{align*}
and $\widetilde f_0\in L_2([0,1)^{d_2-|J_M|})$ is defined by
$\widetilde f_0(\Psi_{J_M}(X,y'_0)):=f_0(X,y_0)$.
\end{enumerate}

\begin{lemma}[Scale-free tree-size bound]\label{l6.4}
Under the hypotheses of \cref{l6.3}, let $\varrho>0$, set
$\Omega:=\{(X,y'_0)\in[0,1)^{d_2}:\mathcal{S}(F_0)(X,y'_0)>\varrho\}$,
and put $E':=E\setminus\Omega$, so that
$\mathcal{P}(X)=\{P\in\mathcal{P}_{\mathrm{all}}:\lambda(E'_{X,2}(P))>0\}$ with
$E'_{X,2}(P)=\{y'_0\in I_P\cap E'_X:\widetilde\nu(X,y'_0)\in J_{P,2}\}$ (as
defined before \cref{l6.1}). Then for almost every point
$X\in[0,1)^{d_2-1}$ and every tree $T\subset\mathcal{P}(X)$,
\begin{align}\label{e6.12}
\mathrm{size}_X(T)\leq\bigl(3^{a'}+2^{a'}\bigr)\varrho.
\end{align}
\end{lemma}

\begin{proof}
Because $f_0$ has Walsh frequencies strictly less than $2^{K'}$ in
the variables $x_i$ and $z_{j,i}$, strictly less than $2^{|S|K'}$ in $y_0$, and
strictly less than $2^{q_jK'}$ in $y_j$, every one of the $3^{a'}$ terms
defining $\mathcal{S}(F_0)(X,y'_0)$ agrees, outside a Lebesgue null set
(arising from points with non-unique binary expansions under
$\dot+$, $\zeta^{q_j}$, or $\Phi_{|S|,|J_M|}$), with a function that depends
only on the first $|S|K'$ binary digits of $y'_0$ (and the first $K'$ binary
digits of $x_i,z_{j,i}$ and first $q_jK'$ binary digits of $y_j$). Taking this
canonical $\mathcal{D}_{|S|K'}$-step-function representative of
$\mathcal{S}(F_0)$ modifies $\Omega$ only on a null set; hence for almost every
$X\in[0,1)^{d_2-1}$, it alters $E'_X$ only on a null set (leaving
$\lambda(E'_{X,2}(P))$ and $\mathcal{P}(X)$ unchanged), and the slice
$\Omega_X:=\{y'_0:(X,y'_0)\in\Omega\}$ is a finite union of dyadic intervals in
$\mathcal{D}_{|S|K'}$. Throughout the rest of the proof, all pointwise
identities and selections in $y'_0$ are understood to hold outside this fixed
null set.

Fix such a point $X\notin N_1$ and a tree $T\subset\mathcal{P}(X)$ with top
$(I_T,\eta_T)$. If $T_u=\emptyset$, then $\mathrm{size}_X(T)=0$ and
\eqref{e6.12} is trivial. Assume $T_u\neq\emptyset$. Since every
$P\in T_u\subset\mathcal{P}(X)$ satisfies $\lambda(E'_{X,2}(P))>0$, we have
$\lambda(I_P\cap E'_X)>0$, so $I_P\not\subset\Omega_X$ and hence
$I_T\not\subset\Omega_X$.

Set $n_T:=\tau^{|S|}(\eta_T)\in\{0,\dots,2^{K'}-1\}$. For every $P\in T$
($l=l(P)$), since $\eta_T\in J_P=m_P+[0,2^{|S|l+1})$, the integers $\eta_T$ and
$m_P$ have the same binary digits at all positions $j>|S|l$. Because
$(m_P)_j=0$ for all $j>|S|l$ not divisible by $|S|$, it follows that
$(\eta_T)_j=0$ for all such $j$. By definition, $\tau_{|S|}(n_T)$ agrees with
$\eta_T$ at every bit position divisible by $|S|$ and has zeros elsewhere;
hence $\tau_{|S|}(n_T)$ and $\eta_T$ have the exact same binary digits at every
position $j\geq|S|l$. Consequently, $\eta_T$ lies in $J_{P,1}$ (resp.\
$J_{P,2}$) if and only if $\tau_{|S|}(n_T)$ lies in $J_{P,1}$ (resp.\
$J_{P,2}$). Thus replacing $\eta_T$ by $\tau_{|S|}(n_T)$ leaves $T_u$ and $T_d$
unchanged. In particular, for every $P\in T_u$ ($l=l(P)$), we have
$\tau_{|S|}(n_T)\in J_{P,2}=(m_P+2^{|S|l})+[0,2^{|S|l})$, so $(n_T)_l=1$ and
$\bar m_P=\tau^{|S|}(m_P)=n_T^{(l+1)}$, as well as
$J_{P,1}=I^{(|S|)}_l(n_T)$.

Fix $P\in T_u$ ($l=l(P)$) and $\mathbf{k}\in\mathcal{K}_m$ with $k_1>l$ and
$(n_T)_{k_1}\cdots(n_T)_{k_m}=1$ (note that if $(n_T)_{k_j}=0$ for some
$j$, then $(\bar m_P)_{k_j}=(n_T)_{k_j}=0$, so $c_{P,\mathbf{k}}(X)=0$ in
\eqref{e6.6}). Split the frequency interval $V_l:=[n_T^{(k_1)},n_T)$
into three disjoint intervals:
\begin{align*}
V_l=L_l\cup M_l\cup R_l,
\end{align*}
where
\begin{align*}
L_l:=\bigl[n_T^{(k_1)},\,n_T^{(l+1)}\bigr),\qquad
M_l:=I_l(n_T)=\bigl[n_T^{(l+1)},\,n_T^{(l)}\bigr),\qquad
R_l:=\bigl[n_T^{(l)},\,n_T\bigr).
\end{align*}
Because $\bar m_P=n_T^{(l+1)}$ and $k_1>l$, we have
$\bar m_P^{(k_1)}=n_T^{(k_1)}$, so the frequency interval
$[\bar m_P^{(k_1)},\bar m_P)$ in the first product of \eqref{e6.6} is precisely
$L_l$, and that first product equals $\prod_{i=1}^{a'}P^{(x_i)}_{L_l}$. Since
$L_l,M_l,R_l$ are pairwise disjoint, we have
$P^{(x_i)}_{V_l}=P^{(x_i)}_{L_l}+P^{(x_i)}_{M_l}+P^{(x_i)}_{R_l}$ for each
$1\leq i\leq a'$. Expanding
$\prod_{i=1}^{a'}P^{(x_i)}_{V_l}=\prod_{i=1}^{a'}(P^{(x_i)}_{L_l}+P^{(x_i)}_{M_l}+P^{(x_i)}_{R_l})$
and solving for $\prod_{i=1}^{a'}P^{(x_i)}_{L_l}$ gives
\begin{align}\label{e6.13}
\prod_{i=1}^{a'}P^{(x_i)}_{L_l}
=\prod_{i=1}^{a'}P^{(x_i)}_{V_l}
-\sum_{\substack{J_L\cup J_M\cup J_R=\{1,\dots,a'\}\\J_M\cup J_R\neq\emptyset}}
\Bigl(\prod_{i\in J_L}P^{(x_i)}_{L_l}\Bigr)
\Bigl(\prod_{i\in J_M}P^{(x_i)}_{M_l}\Bigr)
\Bigl(\prod_{i\in J_R}P^{(x_i)}_{R_l}\Bigr).
\end{align}
Substituting \eqref{e6.13} into \eqref{e6.6} splits $c_P(X)$ into $3^{a'}$
vectors in $\mathcal{K}$:
\begin{align*}
c_P(X)
=c^{(1)}_P(X)
-\sum_{\substack{J_L\cup J_M\cup J_R=\{1,\dots,a'\}\\J_M\cup J_R\neq\emptyset}}
c^{(J_L,J_M,J_R)}_P(X),
\end{align*}
where $c^{(1)}_P(X)$ is obtained by replacing $\prod_{i=1}^{a'}P^{(x_i)}_{L_l}$
in \eqref{e6.6} with $\prod_{i=1}^{a'}P^{(x_i)}_{V_l}$ (type~(1)), and
$c^{(J_L,J_M,J_R)}_P(X)$ is obtained by replacing it with
$(\prod_{i\in J_L}P^{(x_i)}_{L_l})(\prod_{i\in J_M}P^{(x_i)}_{M_l})(\prod_{i\in J_R}P^{(x_i)}_{R_l})$
(type~(2) when $J_R=\emptyset$, and type~(3) when $|J_R|\geq1$). We estimate
each of these $3^{a'}$ terms.

Let $\{Q_1,\dots,Q_M\}$ be the finite collection of maximal dyadic subintervals
of $\Omega_X\cap I_T$. Since $\Omega_X$ is a finite union of
$\mathcal{D}_{|S|K'}$-intervals and $I_T\in\mathcal{D}_{k}$ with
$k\leq |S|(K'-2)<|S|K'$, we have the exact partition
$\Omega_X\cap I_T=\bigcup_{j=1}^{M}Q_j$. Because $I_T\not\subset\Omega_X$,
each $Q_j$ satisfies $Q_j\subsetneq I_T$, so its dyadic parent $\widehat Q_j$
is contained in $I_T$ and is not contained in $\Omega_X$. Thus
$\widehat Q_j\setminus\Omega_X$ contains at least one full interval of
$\mathcal{D}_{|S|K'}$ (of length $2^{-|S|K'}>0$), so we may pick a point
$y'_j\in\widehat Q_j\setminus\Omega_X$.
Moreover, for every $P\in T_u$, since $I_P\not\subset\Omega_X$, whenever
$Q_j\cap I_P\neq\emptyset$ we must have $Q_j\subsetneq I_P$, and therefore
$\widehat Q_j\subset I_P$.

We first note a general Bessel bound on $I_T$ that applies to both
type~(1) and type~(2). Suppose
$G(X,\cdot)=(G_{\mathbf{k}}(X,\cdot))_{\mathbf{k}\in\mathcal{K}_m}\colon[0,1)\to\mathcal{K}$
satisfies
\begin{align}\label{e6.14}
M^{(y'_0)}\bigl(\|G(X,\cdot)\|_{\mathcal{K}}\bigr)(y'_0)
\leq\mathcal{S}(F_0)(X,y'_0)
\qquad\text{for almost every }y'_0\in[0,1).
\end{align}
Modify $G(X,\cdot)$ on $I_T$ by setting
$\widetilde G(X,y'_0):=G(X,y'_0)$ for $y'_0\in I_T\setminus\Omega_X$, and on
each $Q_j$ setting
\begin{align*}
\widetilde G_{\mathbf{k}}(X,y'_0)
:=w_{\tau_{|S|}(n_T)}(y'_0)\,\frac1{|Q_j|}
\int_{Q_j}w_{\tau_{|S|}(n_T)}(z)\,G_{\mathbf{k}}(X,z)\,dz.
\end{align*}
For every $P\in T_u$, since $\tau_{|S|}(n_T)\in J_{P,2}=(m_P+2^{|S|l})+[0,2^{|S|l})$,
we have $\tau_{|S|}(n_T)\oplus m_P<2^{|S|l+1}$, so the product
$w_{\tau_{|S|}(n_T)}\varphi_{P_1}$ is constant on each of the two dyadic halves
of $I_P$. Because $Q_j\subsetneq I_P$ whenever $Q_j\cap I_P\neq\emptyset$, it
follows that $w_{\tau_{|S|}(n_T)}\varphi_{P_1}$ is constant on $Q_j$; denote its
constant value on $Q_j$ by $c_{P,j}$. Since $w_{\tau_{|S|}(n_T)}^2\equiv1$, we
have $w_{\tau_{|S|}(n_T)}(z)\,c_{P,j}=w_{\tau_{|S|}(n_T)}(z)^2\varphi_{P_1}(z)=\varphi_{P_1}(z)$
for all $z\in Q_j$, and hence
\begin{align*}
\int_{Q_j}\widetilde G_{\mathbf{k}}(X,y'_0)\,\varphi_{P_1}(y'_0)\,dy'_0
&=\int_{Q_j}\Bigl(\frac1{|Q_j|}\int_{Q_j}w_{\tau_{|S|}(n_T)}(z)\,
G_{\mathbf{k}}(X,z)\,dz\Bigr)c_{P,j}\,dy'_0\\
&=\int_{Q_j}G_{\mathbf{k}}(X,z)\,w_{\tau_{|S|}(n_T)}(z)\,c_{P,j}\,dz\\
&=\int_{Q_j}G_{\mathbf{k}}(X,z)\,\varphi_{P_1}(z)\,dz,
\end{align*}
and summing over $Q_j$ and $I_P\setminus\Omega_X$ yields
$\langle G_{\mathbf{k}}(X,\cdot),\,\varphi_{P_1}\rangle_{y'_0}
=\langle\widetilde G_{\mathbf{k}}(X,\cdot),\,\varphi_{P_1}\rangle_{y'_0}$
for all $P\in T_u$. For almost every $y'_0\in I_T\setminus\Omega_X$, since
$\widetilde G(X,y'_0)=G(X,y'_0)$ and a nonnegative function is bounded almost
everywhere by its dyadic maximal function, we have
\begin{align*}
\|\widetilde G(X,y'_0)\|_{\mathcal{K}}
=\|G(X,y'_0)\|_{\mathcal{K}}
\leq M^{(y'_0)}\bigl(\|G(X,\cdot)\|_{\mathcal{K}}\bigr)(y'_0)
\leq\mathcal{S}(F_0)(X,y'_0)\leq\varrho.
\end{align*}
On the complement $\Omega_X\cap I_T=\bigcup_{j=1}^M Q_j$, for every $y'_0\in Q_j$,
Minkowski's integral inequality in $\mathcal{K}$ and the inclusion
$Q_j\subset\widehat Q_j$ with $y'_j\in\widehat Q_j\setminus\Omega_X$ give
\begin{align*}
\|\widetilde G(X,y'_0)\|_{\mathcal{K}}
&\leq\frac1{|Q_j|}\int_{Q_j}\|G(X,z)\|_{\mathcal{K}}\,dz\\
&\leq\frac2{|\widehat Q_j|}\int_{\widehat Q_j}\|G(X,z)\|_{\mathcal{K}}\,dz
\leq2\,\mathcal{S}(F_0)(X,y'_j)\leq2\varrho.
\end{align*}
Because the lower halves $\{P_1:P\in T_u\}$ are pairwise disjoint, the wave
packets $\{\varphi_{P_1}:P\in T_u\}$ are orthonormal in $L_2(I_T)$. Replacing
$G_{\mathbf{k}}$ by $\widetilde G_{\mathbf{k}}$, interchanging the sums, and
applying Bessel's inequality in $L_2(I_T)$ for each fixed
$\mathbf{k}\in\mathcal{K}_m$ gives
\begin{align}\label{e6.15}
&\frac1{|I_T|}\sum_{P\in T_u}\sum_{\substack{\mathbf{k}\in\mathcal{K}_m\\k_1>l(P)}}
\bigl|\langle G_{\mathbf{k}}(X,\cdot),\,\varphi_{P_1}\rangle_{y'_0}\bigr|^2
\leq\frac1{|I_T|}\sum_{\mathbf{k}\in\mathcal{K}_m}\sum_{P\in T_u}
\bigl|\langle\widetilde G_{\mathbf{k}}(X,\cdot),\,\varphi_{P_1}\rangle_{y'_0}\bigr|^2\notag\\
&\qquad\leq\frac1{|I_T|}\sum_{\mathbf{k}\in\mathcal{K}_m}
\int_{I_T}\bigl|\widetilde G_{\mathbf{k}}(X,y'_0)\bigr|^2\,dy'_0
=\frac1{|I_T|}\int_{I_T}\|\widetilde G(X,y'_0)\|_{\mathcal{K}}^2\,dy'_0
\leq(2\varrho)^2,
\end{align}
and taking square roots yields the upper bound $2\varrho$.

For the $\prod_{i=1}^{a'}P^{(x_i)}_{V_l}$ term (type~(1)), define
$G^{(1)}(X,y'_0)$ with components
\begin{align*}
G^{(1)}_{\mathbf{k}}(X,y'_0)
:=(n_T)_{k_1}\cdots(n_T)_{k_m}\,
\bigl[L^{(a';1;m;\mathbf{q};\mathbf{b})}_{n_T,\mathbf{k}}(f_0)\bigr]_{\mathrm{sh}}(X,y'_0).
\end{align*}
For every $P\in T_u$ ($l=l(P)$) and every $\mathbf{k}\in\mathcal{K}_m$ with
$k_1>l$, we have $\bar m_P=n_T^{(l+1)}$ and $k_{j+1}>k_j\geq k_1>l$, so
$\bar m_P^{(k_1)}=n_T^{(k_1)}$, $(\bar m_P)_{k_j}=(n_T)_{k_j}$,
$I^{(q_j)}_{k_j}(\bar m_P)=I^{(q_j)}_{k_j}(n_T)$, and
$\bar m_P^{(k_j+1)}=n_T^{(k_j+1)}$. Substituting
$\prod_{i=1}^{a'}P^{(x_i)}_{V_l}$ into \eqref{e6.6} therefore shows
directly that $c^{(1)}_{P,\mathbf{k}}(X)=\langle G^{(1)}_{\mathbf{k}}(X,\cdot),\,\varphi_{P_1}\rangle_{y'_0}$.
Since $G^{(1)}$ satisfies \eqref{e6.14} by item~(1) in the definition of
$\mathcal{S}(F_0)$, the Bessel bound \eqref{e6.15} gives
\begin{align*}
\Bigl(\frac1{|I_T|}\sum_{P\in T_u}\bigl\|c^{(1)}_P(X)\bigr\|_{\mathcal{K}}^2\Bigr)^{1/2}
\leq2\varrho.
\end{align*}

For the $2^{a'}-1$ terms with $J_R=\emptyset$ and $J_M\neq\emptyset$
(type~(2)), fix a nonempty subset $J_M\subset\{1,\dots,a'\}$, set
$S':=S\cup J_M$, and define $G^{(S')}(X,y'_0)$ with components
\begin{align*}
G^{(S')}_{\mathbf{k}}(X,y'_0)
:=(n_T)_{k_1}\cdots(n_T)_{k_m}\,
\bigl[U^{(S')}_{n_T,\mathbf{k}}(f_0)\bigr]_{\mathrm{sh}}(X,y'_0).
\end{align*}
In the sum defining $U^{(S')}_{n_T,\mathbf{k}}(f_0)$, by \eqref{e6.4} the
factor $P^{(y_0)}_{I^{(|S|)}_{l'}(n_T)}$ acts in $y'_0$ as
$P^{(y'_0)}_{I^{(|S|)}_{l'}(n_T)}$, so the $l'$-th summand
($0\leq l'<k_1$, $(n_T)_{l'}=1$) has $y'_0$-Fourier support in
$I^{(|S|)}_{l'}(n_T)$. Since these intervals are pairwise disjoint as $l'$ varies
(by \eqref{e2.2}), taking the $y'_0$-inner product of
$G^{(S')}_{\mathbf{k}}(X,\cdot)$ with $\varphi_{P_1}$ (whose $y'_0$-Fourier
support lies in $J_{P,1}=I^{(|S|)}_{l(P)}(n_T)$) annihilates every term
$l'\neq l(P)$. In the remaining term $l'=l(P)=l$, the coordinates $x_i$ with
$i\in J_M$ carry $P^{(x_i)}_{I_l(n_T)}=P^{(x_i)}_{M_l}$, the coordinates $x_i$
with $i\in J_L=\{1,\dots,a'\}\setminus J_M$ carry
$P^{(x_i)}_{[n_T^{(k_1)},n_T^{(l+1)})}=P^{(x_i)}_{L_l}$, and $y_0$ carries
$P^{(y_0)}_{I^{(|S|)}_l(n_T)}=P^{(y_0)}_{J_{P,1}}$ (which acts as the identity
against $\varphi_{P_1}$); hence
$c^{(J_L,J_M,\emptyset)}_{P,\mathbf{k}}(X)
=\langle G^{(S')}_{\mathbf{k}}(X,\cdot),\,\varphi_{P_1}\rangle_{y'_0}$.
Since $G^{(S')}$ satisfies \eqref{e6.14} by item~(2) in the definition of
$\mathcal{S}(F_0)$, the Bessel bound \eqref{e6.15} gives
\begin{align*}
\Bigl(\frac1{|I_T|}\sum_{P\in T_u}\bigl\|c^{(J_L,J_M,\emptyset)}_P(X)\bigr\|_{\mathcal{K}}^2\Bigr)^{1/2}
\leq2\varrho.
\end{align*}

For the $3^{a'}-2^{a'}$ terms with $|J_R|\geq1$ (type~(3)), fix a
partition $\{1,\dots,a'\}=J_L\cup J_M\cup J_R$ with $|J_R|\geq1$,
and let $\widetilde{\mathbf{q}}=(|S|+|J_M|,q_1,\dots,q_m)$ and
$\widetilde{\mathbf{b}}=(|J_L|,b_1,\dots,b_m)$ as above. For $P\in T_u$
($l=l(P)$) and $\mathbf{k}\in\mathcal{K}_m$ with $k_1>l$, since
$\varphi_{P_1}=P^{(y'_0)}_{J_{P,1}}(\varphi_{P_1})$ with
$J_{P,1}=I^{(|S|)}_l(n_T)$, the self-adjointness of $P^{(y'_0)}_{J_{P,1}}$ in
$L_2[0,1)$ (in the variable $y'_0$) and the identity
$P^{(y'_0)}_{J_{P,1}}([h]_{\mathrm{sh}}(X,\cdot))(y'_0)=[P^{(y_0)}_{J_{P,1}}(h)]_{\mathrm{sh}}(X,y'_0)$
from the proof of \cref{l6.1} allow us to insert $P^{(y_0)}_{I^{(|S|)}_l(n_T)}$
before passing to sheared coordinates and taking the inner product. Thus
$c^{(J_L,J_M,J_R)}_{P,\mathbf{k}}(X)
=\langle[h_{l,\mathbf{k}}]_{\mathrm{sh}}(X,\cdot),\varphi_{P_1}\rangle_{y'_0}$,
where
\begin{align*}
h_{l,\mathbf{k}}
:=(n_T)_{k_1}\cdots(n_T)_{k_m}\Bigl(\prod_{i\in J_R}P^{(x_i)}_{[n_T^{(l)},\,n_T)}\Bigr)
&\Bigl(\prod_{i\in J_M}P^{(x_i)}_{I_l(n_T)}\Bigr)
P^{(y_0)}_{I^{(|S|)}_l(n_T)}\Bigl(\prod_{i\in J_L}P^{(x_i)}_{[n_T^{(k_1)},\,n_T^{(l+1)})}\Bigr)\\
&\times\Bigl(\prod_{j=1}^mP^{(y_j)}_{I^{(q_j)}_{k_j}(n_T)}\Bigr)
\Bigl(\prod_{j=1}^m\prod_{i=1}^{b_j}
P^{(z_{j,i})}_{[n_T^{(k_{j+1})},\,n_T^{(k_j+1)})}\Bigr)(f_0).
\end{align*}
Because $P^{(y_0)}_{I^{(|S|)}_l(n_T)}$ projects the $y'_0$-frequency onto
$J_{P,1}=m_P+[0,2^{|S|l})$, the function
$y'_0\mapsto w_{m_P}(y'_0)[h_{l,\mathbf{k}}]_{\mathrm{sh}}(X,y'_0)$ has
$y'_0$-Fourier support in $[0,2^{|S|l})$ and is therefore constant on
$I_P\in\mathcal{D}_{|S|l}$. Hence, for $y'_0\in I_P$,
\begin{align*}
c^{(J_L,J_M,J_R)}_{P,\mathbf{k}}(X)
=|I_P|^{-1/2}\int_{I_P}[h_{l,\mathbf{k}}]_{\mathrm{sh}}(X,z)\,w_{m_P}(z)\,dz
=|I_P|^{1/2}\,w_{m_P}(y'_0)\,[h_{l,\mathbf{k}}]_{\mathrm{sh}}(X,y'_0).
\end{align*}
Squaring both sides and dividing by $|I_P|$ gives
\begin{align}\label{e6.16}
\frac{\bigl|c^{(J_L,J_M,J_R)}_{P,\mathbf{k}}(X)\bigr|^2}{|I_P|}
=\bigl|[h_{l,\mathbf{k}}]_{\mathrm{sh}}(X,y'_0)\bigr|^2
\qquad\text{for }y'_0\in I_P.
\end{align}
Moreover, for $y'_0\in[0,1)$,
let $y_0:=y'_0\dot+\zeta_{|S|}(Z(X))$ be the corresponding unsheared coordinate
and set $\widetilde y_0:=\Phi_{|S|,|J_M|}(\{x_i\}_{i\in J_M},y_0)$. By the
definitions of $\Psi_{J_M}$ and $\widetilde f_0$,
\begin{align*}
\widetilde f_0\bigl(\{x_i\}_{i\in J_R},\,\widetilde y_0,\,y_1,\dots,y_m,\,
\{x_i\}_{i\in J_L},\,\{z_{j,i}\}\bigr)
=\widetilde f_0\bigl(\Psi_{J_M}(X,y'_0)\bigr)
=f_0(X,y_0).
\end{align*}
Applying \cref{l2.1} \eqref{e2.3} with $q=|S|$, $s=|J_M|$, and $n=n_T$ (where
$(n_T)_l=1$) in the variables $(\{x_i\}_{i\in J_M},y_0)$ while holding all
remaining coordinates fixed yields
\begin{align*}
&\Bigl(\Bigl(\prod_{i\in J_M}P^{(x_i)}_{I_l(n_T)}\Bigr)
P^{(y_0)}_{I^{(|S|)}_l(n_T)}(f_0)\Bigr)(X,y_0)\\
&\qquad=\Bigl(P^{(\widetilde y_0)}_{I^{(|S|+|J_M|)}_l(n_T)}(\widetilde f_0)\Bigr)
\bigl(\{x_i\}_{i\in J_R},\,\widetilde y_0,\,y_1,\dots,y_m,\,
\{x_i\}_{i\in J_L},\,\{z_{j,i}\}\bigr)\\
&\qquad=\Bigl(P^{(\widetilde y_0)}_{I^{(|S|+|J_M|)}_l(n_T)}(\widetilde f_0)\Bigr)
\bigl(\Psi_{J_M}(X,y'_0)\bigr).
\end{align*}
Since the remaining projections in $h_{l,\mathbf{k}}$ act only on the variables
$\{x_i\}_{i\in J_R}$, $y_1,\dots,y_m$, $\{x_i\}_{i\in J_L}$, and $\{z_{j,i}\}$,
which are disjoint from $(\{x_i\}_{i\in J_M},y_0)$, they commute with the
projections in $(\{x_i\}_{i\in J_M},y_0)$ and with the coordinate map
$(\{x_i\}_{i\in J_M},y_0)\mapsto\widetilde y_0$. Applying
them to both sides of the preceding identity and using
$[h_{l,\mathbf{k}}]_{\mathrm{sh}}(X,y'_0)=h_{l,\mathbf{k}}(X,y_0)$ together
with \eqref{e5.1} for the augmented pin tuple
$(l,\mathbf{k})=(l,k_1,\dots,k_m)\in\mathcal{K}_{m+1}$,
$\widetilde{\mathbf{q}}=(|S|+|J_M|,q_1,\dots,q_m)$, and
$\widetilde{\mathbf{b}}=(|J_L|,b_1,\dots,b_m)$ gives
\begin{align}
[h_{l,\mathbf{k}}]_{\mathrm{sh}}(X,y'_0)
&=h_{l,\mathbf{k}}(X,y_0)\notag\\
&=(n_T)_{k_1}\cdots(n_T)_{k_m}\Bigl(\Bigl(\prod_{i\in J_R}P^{(x_i)}_{[n_T^{(l)},\,n_T)}\Bigr)
\Bigl(\prod_{i\in J_L}P^{(x_i)}_{[n_T^{(k_1)},\,n_T^{(l+1)})}\Bigr)
\Bigl(\prod_{j=1}^mP^{(y_j)}_{I^{(q_j)}_{k_j}(n_T)}\Bigr)\notag\\
&\qquad\times\Bigl(\prod_{j=1}^m\prod_{i=1}^{b_j}
P^{(z_{j,i})}_{[n_T^{(k_{j+1})},\,n_T^{(k_j+1)})}\Bigr)
\Bigl(\prod_{i\in J_M}P^{(x_i)}_{I_l(n_T)}\Bigr)
P^{(y_0)}_{I^{(|S|)}_l(n_T)}(f_0)\Bigr)(X,y_0)\notag\\
&=(n_T)_{k_1}\cdots(n_T)_{k_m}\Bigl(\Bigl(\prod_{i\in J_R}P^{(x_i)}_{[n_T^{(l)},\,n_T)}\Bigr)
P^{(\widetilde y_0)}_{I^{(|S|+|J_M|)}_l(n_T)}
\Bigl(\prod_{j=1}^mP^{(y_j)}_{I^{(q_j)}_{k_j}(n_T)}\Bigr)\notag\\
&\qquad\times\Bigl(\prod_{i\in J_L}P^{(x_i)}_{[n_T^{(k_1)},\,n_T^{(l+1)})}\Bigr)
\Bigl(\prod_{j=1}^m\prod_{i=1}^{b_j}
P^{(z_{j,i})}_{[n_T^{(k_{j+1})},\,n_T^{(k_j+1)})}\Bigr)
(\widetilde f_0)\Bigr)\bigl(\Psi_{J_M}(X,y'_0)\bigr)\notag\\
&=(n_T)_{k_1}\cdots(n_T)_{k_m}\bigl(L^{(|J_R|;1;m+1;\widetilde{\mathbf{q}};\widetilde{\mathbf{b}})}_{n_T,(l,\mathbf{k})}(\widetilde f_0)\bigr)
\bigl(\Psi_{J_M}(X,y'_0)\bigr).\label{e6.17}
\end{align}

Integrating \eqref{e6.16} over $y'_0\in I_P$ gives
\begin{align*}
\bigl|c^{(J_L,J_M,J_R)}_{P,\mathbf{k}}(X)\bigr|^2
=\int_{I_P}\bigl|[h_{l(P),\mathbf{k}}]_{\mathrm{sh}}(X,y'_0)\bigr|^2\,dy'_0.
\end{align*}
Summing over $P\in T_u$ (using $I_P\subset I_T$) and $\mathbf{k}\in\mathcal{K}_m$
with $k_1>l(P)$ yields
\begin{align*}
\frac1{|I_T|}\sum_{P\in T_u}\sum_{\substack{\mathbf{k}\in\mathcal{K}_m\\k_1>l(P)}}
\bigl|c^{(J_L,J_M,J_R)}_{P,\mathbf{k}}(X)\bigr|^2
&=\frac1{|I_T|}\sum_{P\in T_u}\sum_{\substack{\mathbf{k}\in\mathcal{K}_m\\k_1>l(P)}}
\int_{I_P}\bigl|[h_{l(P),\mathbf{k}}]_{\mathrm{sh}}(X,y'_0)\bigr|^2\,dy'_0\\
&=\frac1{|I_T|}\int_{I_T}\sum_{\substack{P\in T_u\\y'_0\in I_P}}
\sum_{\substack{\mathbf{k}\in\mathcal{K}_m\\k_1>l(P)}}
\bigl|[h_{l(P),\mathbf{k}}]_{\mathrm{sh}}(X,y'_0)\bigr|^2\,dy'_0.
\end{align*}
For each fixed $y'_0\in I_T$, the tiles $P\in T_u$ containing $y'_0$ in $I_P$
have strictly distinct scales $l(P)$ (since $\eta_T\in J_P$ determines $P$
uniquely from $y'_0\in I_P$ and $l(P)$), and every nonzero summand
satisfies $(n_T)_{l(P)}=1$ and $(n_T)_{k_1}\cdots(n_T)_{k_m}=1$, so the
augmented pin tuples $(l(P),\mathbf{k})\in\mathcal{K}_{m+1}$ are pairwise
distinct and satisfy $(n_T)_{l(P)}(n_T)_{k_1}\cdots(n_T)_{k_m}=1$. If
$y'_0\in I_T\setminus\Omega_X$, then \eqref{e6.17},
\eqref{e5.2}, and the definitions of $\mathcal{S}(F_0)$ and $\Omega_X$ give
\begin{align*}
&\sum_{\substack{P\in T_u\\y'_0\in I_P}}
\sum_{\substack{\mathbf{k}\in\mathcal{K}_m\\k_1>l(P)}}
\bigl|[h_{l(P),\mathbf{k}}]_{\mathrm{sh}}(X,y'_0)\bigr|^2\\
&\qquad=\sum_{\substack{P\in T_u\\y'_0\in I_P}}
\sum_{\substack{\mathbf{k}\in\mathcal{K}_m\\k_1>l(P)}}
(n_T)_{l(P)}(n_T)_{k_1}\cdots(n_T)_{k_m}\,
\bigl|\bigl(L^{(|J_R|;1;m+1;\widetilde{\mathbf{q}};\widetilde{\mathbf{b}})}_{n_T,(l(P),\mathbf{k})}(\widetilde f_0)\bigr)
\bigl(\Psi_{J_M}(X,y'_0)\bigr)\bigr|^2\\
&\qquad\leq\sum_{\widetilde{\mathbf{k}}\in\mathcal{K}_{m+1}}
(n_T)_{\widetilde k_1}\cdots(n_T)_{\widetilde k_{m+1}}\,
\bigl|\bigl(L^{(|J_R|;1;m+1;\widetilde{\mathbf{q}};\widetilde{\mathbf{b}})}_{n_T,\widetilde{\mathbf{k}}}(\widetilde f_0)\bigr)
\bigl(\Psi_{J_M}(X,y'_0)\bigr)\bigr|^2\\
&\qquad\leq\bigl(\mathcal{T}^{(|J_R|;1;m+1;\widetilde{\mathbf{q}};\widetilde{\mathbf{b}})}(\widetilde f_0)\bigr)
\bigl(\Psi_{J_M}(X,y'_0)\bigr)^2
\leq\mathcal{S}(F_0)(X,y'_0)^2\leq\varrho^2.
\end{align*}
If instead $y'_0\in Q_j$, then every $P\in T_u$
with $y'_0\in I_P$ satisfies $\widehat Q_j\subset I_P$, so both $y'_0$ and
$y'_j\in\widehat Q_j\setminus\Omega_X$ lie in
$I_P$. Applying \eqref{e6.16} at $(X,y'_0)$ and $(X,y'_j)$ yields
$|[h_{l(P),\mathbf{k}}]_{\mathrm{sh}}(X,y'_0)|=|[h_{l(P),\mathbf{k}}]_{\mathrm{sh}}(X,y'_j)|$;
substituting this and then applying \eqref{e6.17} at the single point
$(X,y'_j)$ gives
\begin{align*}
&\sum_{\substack{P\in T_u\\y'_0\in I_P}}
\sum_{\substack{\mathbf{k}\in\mathcal{K}_m\\k_1>l(P)}}
\bigl|[h_{l(P),\mathbf{k}}]_{\mathrm{sh}}(X,y'_0)\bigr|^2
=\sum_{\substack{P\in T_u\\y'_0\in I_P}}
\sum_{\substack{\mathbf{k}\in\mathcal{K}_m\\k_1>l(P)}}
\bigl|[h_{l(P),\mathbf{k}}]_{\mathrm{sh}}(X,y'_j)\bigr|^2\\
&\qquad=\sum_{\substack{P\in T_u\\y'_0\in I_P}}
\sum_{\substack{\mathbf{k}\in\mathcal{K}_m\\k_1>l(P)}}
(n_T)_{l(P)}(n_T)_{k_1}\cdots(n_T)_{k_m}\,
\bigl|\bigl(L^{(|J_R|;1;m+1;\widetilde{\mathbf{q}};\widetilde{\mathbf{b}})}_{n_T,(l(P),\mathbf{k})}(\widetilde f_0)\bigr)
\bigl(\Psi_{J_M}(X,y'_j)\bigr)\bigr|^2\\
&\qquad\leq\bigl(\mathcal{T}^{(|J_R|;1;m+1;\widetilde{\mathbf{q}};\widetilde{\mathbf{b}})}(\widetilde f_0)\bigr)
\bigl(\Psi_{J_M}(X,y'_j)\bigr)^2
\leq\mathcal{S}(F_0)(X,y'_j)^2\leq\varrho^2.
\end{align*}
Averaging over $I_T$ and taking square roots shows that each of the
$3^{a'}-2^{a'}$ terms of type~(3) satisfies
\begin{align*}
\Bigl(\frac1{|I_T|}\sum_{P\in T_u}\bigl\|c^{(J_L,J_M,J_R)}_P(X)\bigr\|_{\mathcal{K}}^2\Bigr)^{1/2}
\leq\varrho.
\end{align*}

Combining the $1$ term of type~(1) and the $2^{a'}-1$ terms of
type~(2) with the $3^{a'}-2^{a'}$ terms of type~(3) by Minkowski's inequality
in $\ell_2(T_u;\mathcal{K})$ yields
\begin{align*}
\mathrm{size}_X(T)
&=\Bigl(\frac1{|I_T|}\sum_{P\in T_u}\|c_P(X)\|_{\mathcal{K}}^2\Bigr)^{1/2}\\
&\leq\Bigl(\frac1{|I_T|}\sum_{P\in T_u}\bigl\|c^{(1)}_P(X)\bigr\|_{\mathcal{K}}^2\Bigr)^{1/2}\\
&\quad+\sum_{\substack{J_L\cup J_M\cup J_R=\{1,\dots,a'\}\\J_M\cup J_R\neq\emptyset}}
\Bigl(\frac1{|I_T|}\sum_{P\in T_u}\bigl\|c^{(J_L,J_M,J_R)}_P(X)\bigr\|_{\mathcal{K}}^2\Bigr)^{1/2}\\
&\leq\bigl(2+2(2^{a'}-1)+(3^{a'}-2^{a'})\bigr)\varrho
=\bigl(3^{a'}+2^{a'}\bigr)\varrho,
\end{align*}
which proves \eqref{e6.12}.
\end{proof}

We now assemble \cref{l2.1}, \cref{l5.2}, and \cref{l6.1,l6.2,l6.3,l6.4} into the
master induction theorem.

\begin{theorem}\label{t6.5}
For every $a\geq1$, $m\geq0$, $\mathbf{q}=(q_1,\dots,q_m)$ with $q_j\geq1$,
$\mathbf{b}\in\mathbb{N}^m$, every $1<p<\infty$, every $K'\geq2$, and every
$f\in L_p([0,1)^{d_1})$,
\begin{align}\label{e6.18}
\bigl\|\mathcal{T}^{(a;1;m;\mathbf{q};\mathbf{b})}(f)\bigr\|_{L_p([0,1)^{d_1})}
\leq C_{p,a,m,\mathbf{b}}\,\|f\|_{L_p([0,1)^{d_1})},
\end{align}
where $C_{p,a,m,\mathbf{b}}>0$ is independent of $K'$ and $\mathbf{q}$.
\end{theorem}

\begin{proof}
We proceed by induction on $a\geq1$. The base case $a=1$ is \cref{l5.2} (with
$q_0=1$). Fix $a\geq2$, assume \eqref{e6.18} holds for all $1\leq a_1<a$ and
all $m\geq0$, $\mathbf{q}=(q_1,\dots,q_m)$ ($q_j\geq1$),
$\mathbf{b}\in\mathbb{N}^m$, and $1<p<\infty$, and fix $m\geq0$, $\mathbf{q}$,
and $\mathbf{b}$.

By \eqref{e6.2} and Minkowski's inequality in $\ell_2(\mathcal{K}_m)$
and in $L_p([0,1)^{d_1})$, we have
\begin{align*}
\mathcal{T}^{(a;1;m;\mathbf{q};\mathbf{b})}(f)
\leq\sum_{\emptyset\neq S\subset\{1,\dots,a\}}\mathcal{T}^{(S)}(f),
\end{align*}
and hence
\begin{align*}
\bigl\|\mathcal{T}^{(a;1;m;\mathbf{q};\mathbf{b})}(f)\bigr\|_{L_p([0,1)^{d_1})}
\leq\sum_{\emptyset\neq S\subset\{1,\dots,a\}}
\bigl\|\mathcal{T}^{(S)}(f)\bigr\|_{L_p([0,1)^{d_1})}.
\end{align*}
Since there are $2^a-1$ nonempty subsets $S\subset\{1,\dots,a\}$, it suffices to
show that
\begin{align}\label{e6.19}
\|\mathcal{T}^{(S)}(f)\|_{L_p([0,1)^{d_1})}
\lesssim_{p,a,m,\mathbf{b}}\|f\|_{L_p([0,1)^{d_1})}
\end{align}
for every nonempty subset $S\subset\{1,\dots,a\}$ and every $1<p<\infty$,
uniformly in $K'$ and $\mathbf{q}$. We prove \eqref{e6.19} by backward induction on
$|S|=a,a-1,\dots,1$.

When $|S|=a$ (so $S=\{1,\dots,a\}$), define the measure-preserving
bijection $\widetilde\Phi$ from $[0,1)^{d_1}$ onto
$[0,1)^{d_1-a+1}$ by
\begin{align*}
\widetilde\Phi\bigl(x_1,\dots,x_a,y_1,\dots,y_m,\{z_{j,i}\}\bigr)
:=\bigl(\Phi_{1,a-1}(x_1,\dots,x_a),\,y_1,\dots,y_m,\,\{z_{j,i}\}\bigr),
\end{align*}
writing $y_0:=\Phi_{1,a-1}(x_1,\dots,x_a)$ for its first coordinate. Applying
\cref{l2.1} \eqref{e2.4} with $d=a$ and $k=k_1$ in the variables
$(x_1,\dots,x_a)$ while holding the remaining coordinates $y_1,\dots,y_m$ and
$\{z_{j,i}\}$ fixed gives
\begin{align*}
&\Bigl(\sum_{\substack{0\leq l<k_1\\n_l=1}}\prod_{i=1}^aP^{(x_i)}_{I_l(n)}(f)\Bigr)
\bigl(x_1,\dots,x_a,y_1,\dots,y_m,\{z_{j,i}\}\bigr)\\
&\qquad=\Bigl(P^{(y_0)}_{[(\tau_a(n))^{(ak_1)},\,\tau_a(n))}
\bigl(f\circ\widetilde\Phi^{-1}\bigr)\Bigr)
\bigl(y_0,y_1,\dots,y_m,\{z_{j,i}\}\bigr).
\end{align*}
Since the projections in $y_1,\dots,y_m$ and $\{z_{j,i}\}$ act only on the
untouched coordinates, they commute with both the operator in $(x_1,\dots,x_a)$
above and the coordinate map $\widetilde\Phi$. Applying them to both sides and
using \eqref{e6.1} and \eqref{e5.1} yields
\begin{align*}
&\bigl(U^{(\{1,\dots,a\})}_{n,\mathbf{k}}(f)\bigr)
\bigl(x_1,\dots,x_a,y_1,\dots,y_m,\{z_{j,i}\}\bigr)\\
&\qquad=\Bigl(\Bigl(\prod_{j=1}^mP^{(y_j)}_{I^{(q_j)}_{k_j}(n)}\Bigr)
\Bigl(\prod_{j=1}^m\prod_{i=1}^{b_j}
P^{(z_{j,i})}_{[n^{(k_{j+1})},\,n^{(k_j+1)})}\Bigr)\\
&\qquad\qquad\times\sum_{\substack{0\leq l<k_1\\n_l=1}}
\Bigl(\prod_{i=1}^aP^{(x_i)}_{I_l(n)}\Bigr)(f)\Bigr)
\bigl(x_1,\dots,x_a,y_1,\dots,y_m,\{z_{j,i}\}\bigr)\\
&\qquad=\Bigl(P^{(y_0)}_{[(\tau_a(n))^{(ak_1)},\,\tau_a(n))}
\Bigl(\prod_{j=1}^mP^{(y_j)}_{I^{(q_j)}_{k_j}(n)}\Bigr)\\
&\qquad\qquad\times\Bigl(\prod_{j=1}^m\prod_{i=1}^{b_j}
P^{(z_{j,i})}_{[n^{(k_{j+1})},\,n^{(k_j+1)})}\Bigr)
\bigl(f\circ\widetilde\Phi^{-1}\bigr)\Bigr)
\bigl(y_0,y_1,\dots,y_m,\{z_{j,i}\}\bigr)\\
&\qquad=\bigl(L^{(1;a;m;\mathbf{q};\mathbf{b})}_{n,\mathbf{k}}
(f\circ\widetilde\Phi^{-1})\bigr)
\bigl(y_0,y_1,\dots,y_m,\{z_{j,i}\}\bigr).
\end{align*}
Consequently,
$\mathcal{T}^{(\{1,\dots,a\})}(f)
=\mathcal{T}^{(1;a;m;\mathbf{q};\mathbf{b})}(f\circ\widetilde\Phi^{-1})
\circ\widetilde\Phi$, and since $\widetilde\Phi$ is measure-preserving,
\cref{l5.2} (with $q_0=a$) yields
\begin{align*}
\bigl\|\mathcal{T}^{(S)}(f)\bigr\|_{L_p([0,1)^{d_1})}
&=\bigl\|\mathcal{T}^{(\{1,\dots,a\})}(f)\bigr\|_{L_p([0,1)^{d_1})}\\
&=\bigl\|\mathcal{T}^{(1;a;m;\mathbf{q};\mathbf{b})}
(f\circ\widetilde\Phi^{-1})\bigr\|_{L_p([0,1)^{d_1-a+1})}\\
&\lesssim_{p,a,m,\mathbf{b}}
\bigl\|f\circ\widetilde\Phi^{-1}\bigr\|_{L_p([0,1)^{d_1-a+1})}
=\|f\|_{L_p([0,1)^{d_1})},
\end{align*}
uniformly in $K'$ and $\mathbf{q}$, which proves \eqref{e6.19} for $|S|=a$.

Assume now that $1\leq|S|<a$ and that \eqref{e6.19} holds with $S'$ and $p_0$
in place of $S$ and $p$ for every $1<p_0<\infty$ and every
$S'\subset\{1,\dots,a\}$ with $|S'|>|S|$, uniformly in $K'$ and $\mathbf{q}$. By
symmetry, set $a':=a-|S|\geq1$ and $S=\{a'+1,\dots,a\}$, and apply $\Phi_{1,|S|-1}$
to $(x_{a'+1},\dots,x_a)\mapsto y_0$ as in the setup preceding \cref{l6.1}.
Splitting $f$ into its real and imaginary parts, we may assume $f$ is
real-valued.

We linearize $\mathcal{T}^{(S)}$. Fix a measurable function
$\nu\colon[0,1)^{d_2}\to\{0,\dots,2^{K'}-1\}$ and a measurable
function $\theta=(\theta_{\mathbf{k}})_{\mathbf{k}\in\mathcal{K}_m}\colon[0,1)^{d_2}\to\mathcal{K}$ with
$\|\theta\|_{\mathcal{K}}\leq1$, and consider the linear operator
\begin{align*}
W_{\nu,\theta}(f)(z):=\sum_{\mathbf{k}\in\mathcal{K}_m}\nu(z)_{k_1}\cdots\nu(z)_{k_m}\,
\bigl(U^{(S)}_{\nu(z),\mathbf{k}}(f)\bigr)(z)\,\theta_{\mathbf{k}}(z).
\end{align*}
We shall prove that $W_{\nu,\theta}$ is of restricted weak type
$(p_1,p_1)$ for every $1<p_1<\infty$, that is,
\begin{align}\label{e6.20}
\sup_{\alpha>0}\alpha\,
\lambda\bigl(\bigl\{|W_{\nu,\theta}(\mathbf{1}_A)|>\alpha\bigr\}\bigr)^{1/p_1}
\lesssim_{p_1,a,m,\mathbf{b}}\lambda(A)^{1/p_1}
\end{align}
for every measurable set $A\subset[0,1)^{d_2}$, with an implicit
constant independent of $A$, $\nu$, $\theta$, $K'$, and $\mathbf{q}$. Then Stein--Weiss interpolation for linear
operators of restricted weak type \cite[Chapter~V, Theorem~3.15]{Stein1971}
gives
\begin{align*}
\|W_{\nu,\theta}(f)\|_{L_p([0,1)^{d_2})}
\lesssim_{p,a,m,\mathbf{b}}\|f\|_{L_p([0,1)^{d_2})},
\end{align*}
uniformly in $\nu$, $\theta$, $K'$, and $\mathbf{q}$. Given $f$,
choose $\nu(z)$ to be the least integer attaining the maximum in the definition
of $\mathcal{T}^{(S)}(f)(z)$, and let $\theta(z)$ be the unit vector in the
direction of
\begin{align*}
\bigl(\nu(z)_{k_1}\cdots\nu(z)_{k_m}U^{(S)}_{\nu(z),\mathbf{k}}(f)(z)\bigr)_{\mathbf{k}\in\mathcal{K}_m}
\end{align*}
(and $\theta(z):=0$ where this vector vanishes). Both are measurable, and
$W_{\nu,\theta}(f)=\mathcal{T}^{(S)}(f)$, so \eqref{e6.19}
follows for $S$.

To prove \eqref{e6.20}, it suffices to show the following.
Let $1<p_1<\infty$, let $A,E\subset[0,1)^{d_2}$ be measurable sets
of positive measure, let $f$ be real measurable with
$|f|\leq\mathbf{1}_A$, and let $f_0$ be defined from $f$ by \eqref{e6.3}. Let
$\nu\colon[0,1)^{d_2}\to\{0,\dots,2^{K'}-1\}$ and
$g\colon[0,1)^{d_2}\to\mathcal{K}$ be measurable with
$\|g\|_{\mathcal{K}}\leq\mathbf{1}_E$. Then there exists a measurable subset
$E'\subset E$ with $\lambda(E')\geq\lambda(E)/2$ such that
\begin{align}\label{e6.21}
\Bigl|\int_{E'}\sum_{\mathbf{k}\in\mathcal{K}_m}\nu(z)_{k_1}\cdots\nu(z)_{k_m}\,
\bigl(U^{(S)}_{\nu(z),\mathbf{k}}(f_0)\bigr)(z)\,g_{\mathbf{k}}(z)\,dz\Bigr|
\lesssim_{p_1,a,m,\mathbf{b}}\lambda(A)^{1/p_1}\lambda(E)^{1-1/p_1},
\end{align}
uniformly in $K'$ and $\mathbf{q}$. Indeed, fix $\nu$, $\theta$, and $\alpha>0$,
and set $E:=\{|W_{\nu,\theta}(\mathbf{1}_A)|>\alpha\}$. If $\lambda(E)=0$,
there is nothing to prove. Otherwise, the function
$W_{\nu,\theta}(\mathbf{1}_A)$ is real-valued, and we put
$g:=\mathrm{sgn}(W_{\nu,\theta}(\mathbf{1}_A))\,\theta\,\mathbf{1}_E$, so that
$\|g\|_{\mathcal{K}}\leq\mathbf{1}_E$. On $E'$, we have
\begin{align*}
\sum_{\mathbf{k}\in\mathcal{K}_m}\nu(z)_{k_1}\cdots\nu(z)_{k_m}\,
\bigl(U^{(S)}_{\nu(z),\mathbf{k}}(f_0)\bigr)(z)\,g_{\mathbf{k}}(z)
=\bigl|W_{\nu,\theta}(\mathbf{1}_A)(z)\bigr|>\alpha
\end{align*}
(since $U^{(S)}_{\nu(z),\mathbf{k}}(\mathbf{1}_A)=U^{(S)}_{\nu(z),\mathbf{k}}(f_0)$
by \eqref{e6.3}). Integrating over $E'$ and
applying \eqref{e6.21} with $f=\mathbf{1}_A$ therefore implies
\begin{align*}
\frac12\alpha\lambda(E)
\leq\alpha\lambda(E')
\leq\int_{E'}\bigl|W_{\nu,\theta}(\mathbf{1}_A)(z)\bigr|\,dz
\lesssim_{p_1,a,m,\mathbf{b}}\lambda(A)^{1/p_1}\lambda(E)^{1-1/p_1},
\end{align*}
which gives \eqref{e6.20} for $W_{\nu,\theta}$.

Fix $1<p_1<\infty$. If $p_1=2$, or $1<p_1<2$ with $\lambda(A)\geq\lambda(E)$, or
$p_1>2$ with $\lambda(A)\leq\lambda(E)$, then
$\lambda(A)^{1/2}\lambda(E)^{1/2}\leq\lambda(A)^{1/p_1}\lambda(E)^{1-1/p_1}$, so
\cref{l6.3}(1) with $E'=E$ immediately yields \eqref{e6.21}. Assume therefore that
either $1<p_1<2$ with $\lambda(A)<\lambda(E)$, or $p_1>2$ with
$\lambda(A)>\lambda(E)$. Define
\begin{align*}
p_0:=\begin{cases}
(1+p_1)/2\in(1,p_1),&1<p_1<2,\\
2p_1\in(p_1,\infty),&p_1>2.
\end{cases}
\end{align*}
In both cases, setting $u:=\lambda(E)/\lambda(A)>1$ when $1<p_1<2$ and
$u:=\lambda(A)/\lambda(E)>1$ when $p_1>2$, and writing
$\eta:=|\frac1{p_0}-\frac1{p_1}|>0$, we have
$(\lambda(A)/\lambda(E))^{\frac1{p_0}-\frac1{p_1}}=u^{-\eta}\leq1$. Since
$\sup_{u\geq1}u^{-\eta}\log_2(2+u+u^{-1})<\infty$, it follows that
\begin{align}\label{e6.22}
\Bigl(\frac{\lambda(A)}{\lambda(E)}\Bigr)^{\frac1{p_0}-\frac1{p_1}}
\log_2\Bigl(2+\frac{\lambda(E)}{\lambda(A)}+\frac{\lambda(A)}{\lambda(E)}\Bigr)
\lesssim_{p_1}1.
\end{align}

Put $F_0:=[f_0]_{\mathrm{sh}}$ and consider the operator $\mathcal{S}(F_0)$
defined before \cref{l6.4}. We verify that every one of its $3^{a'}$ summands
is bounded on
$L_{p_0}([0,1)^{d_2})$ uniformly in $K'$ and $\mathbf{q}$. For the
term of type~(1), Fubini's theorem, Doob's $L_{p_0}$ maximal inequality in
$y'_0$ (since $p_0>1$), the measure-preserving property of the shear
$(X,y_0)\mapsto(X,y'_0)$, and the induction hypothesis on $a$ (that is,
\eqref{e6.18} with $a_1=a'=a-|S|<a$ and $p=p_0$, applied in $X$ with $y_0$
fixed) give
\begin{align*}
\bigl\|M^{(y'_0)}\bigl([\mathcal{T}^{(a';1;m;\mathbf{q};\mathbf{b})}(f_0)]_{\mathrm{sh}}\bigr)\bigr\|_{L_{p_0}([0,1)^{d_2})}
&\lesssim_{p_0}\bigl\|[\mathcal{T}^{(a';1;m;\mathbf{q};\mathbf{b})}(f_0)]_{\mathrm{sh}}\bigr\|_{L_{p_0}([0,1)^{d_2})}\\
&=\bigl\|\mathcal{T}^{(a';1;m;\mathbf{q};\mathbf{b})}(f_0)\bigr\|_{L_{p_0}([0,1)^{d_2})}\\
&\lesssim_{p_0,a,m,\mathbf{b}}\|f_0\|_{L_{p_0}([0,1)^{d_2})}
=\|F_0\|_{L_{p_0}([0,1)^{d_2})}.
\end{align*}
For each term of type~(2) (with nonempty $J_M\subset\{1,\dots,a'\}$ and
$S':=S\cup J_M$, so $|S'|=|S|+|J_M|>|S|$), Doob's $L_{p_0}$ maximal inequality
in $y'_0$, the measure-preserving property of the shear and of
$\Phi_{1,|S|-1}$, and the backward induction hypothesis \eqref{e6.19} for
$\mathcal{T}^{(S')}$ yield
\begin{align*}
\bigl\|M^{(y'_0)}\bigl([\mathcal{T}^{(S')}(f_0)]_{\mathrm{sh}}\bigr)\bigr\|_{L_{p_0}([0,1)^{d_2})}
&\lesssim_{p_0}\bigl\|[\mathcal{T}^{(S')}(f_0)]_{\mathrm{sh}}\bigr\|_{L_{p_0}([0,1)^{d_2})}\\
&=\bigl\|\mathcal{T}^{(S')}(f_0)\bigr\|_{L_{p_0}([0,1)^{d_2})}\\
&\lesssim_{p_0,a,m,\mathbf{b}}\|f_0\|_{L_{p_0}([0,1)^{d_2})}
=\|F_0\|_{L_{p_0}([0,1)^{d_2})}.
\end{align*}
Finally, for each term of type~(3) (with partition
$\{1,\dots,a'\}=J_L\cup J_M\cup J_R$ and $1\leq|J_R|\leq a'<a$), since
$\Psi_{J_M}\colon[0,1)^{d_2}\to[0,1)^{d_2-|J_M|}$
is measure-preserving and $\widetilde f_0\circ\Psi_{J_M}=F_0$, the induction
hypothesis on $a$ (namely \eqref{e6.18} with $a_1=|J_R|<a$, $p=p_0$, $m+1$
pins, $\widetilde{\mathbf{q}}=(|S|+|J_M|,q_1,\dots,q_m)$, and
$\widetilde{\mathbf{b}}=(|J_L|,b_1,\dots,b_m)$) gives
\begin{align*}
&\bigl\|\bigl(\mathcal{T}^{(|J_R|;1;m+1;\widetilde{\mathbf{q}};\widetilde{\mathbf{b}})}(\widetilde f_0)\bigr)
\circ\Psi_{J_M}\bigr\|_{L_{p_0}([0,1)^{d_2})}\\
&\qquad=\bigl\|\mathcal{T}^{(|J_R|;1;m+1;\widetilde{\mathbf{q}};\widetilde{\mathbf{b}})}(\widetilde f_0)\bigr\|_{L_{p_0}([0,1)^{d_2-|J_M|})}\\
&\qquad\lesssim_{p_0,a,m,\mathbf{b}}\|\widetilde f_0\|_{L_{p_0}([0,1)^{d_2-|J_M|})}
=\|F_0\|_{L_{p_0}([0,1)^{d_2})}.
\end{align*}
Hence there exists a constant $C_0=C_{p_0,a,m,\mathbf{b}}>0$, independent of
$K'$ and $\mathbf{q}$, such that
\begin{align*}
\|\mathcal{S}(F_0)\|_{L_{p_0}([0,1)^{d_2})}
\leq C_0\,\|F_0\|_{L_{p_0}([0,1)^{d_2})}
\leq C_0\,\lambda(A)^{1/p_0}.
\end{align*}
Set $\varrho:=2^{1/p_0}C_0(\lambda(A)/\lambda(E))^{1/p_0}$,
$\Omega:=\{\mathcal{S}(F_0)>\varrho\}$, and $E':=E\setminus\Omega$. By
Chebyshev's inequality,
\begin{align*}
\lambda(\Omega)
\leq\frac{\|\mathcal{S}(F_0)\|_{L_{p_0}([0,1)^{d_2})}^{p_0}}{\varrho^{p_0}}
\leq\frac{C_0^{p_0}\,\lambda(A)}{2C_0^{p_0}\,\lambda(A)/\lambda(E)}
=\frac{\lambda(E)}2,
\end{align*}
so $\lambda(E')\geq\lambda(E)/2$. By \cref{l6.4}, almost every $X\in[0,1)^{d_2-1}$
satisfies
\begin{align*}
\mathrm{size}_X\bigl(\mathcal{P}(X)\bigr)\leq(3^{a'}+2^{a'})\varrho=:\sigma.
\end{align*}

Set $\delta_0:=\sigma^2\lambda(E)/(4^{a'+1}\lambda(A))$. Notice that
\begin{align*}
\delta_0
&=4^{-a'-1}(3^{a'}+2^{a'})^22^{2/p_0}C_0^2
\Bigl(\frac{\lambda(A)}{\lambda(E)}\Bigr)^{\frac2{p_0}-1}.
\end{align*}
Suppose first that $\delta_0>1$, so that
\begin{align*}
\Bigl(\frac{\lambda(A)}{\lambda(E)}\Bigr)^{\frac2{p_0}-1}
\gtrsim_{p_1,a,m,\mathbf{b}}1.
\end{align*}
When $1<p_1<2$, we have $\frac2{p_0}-1>0$ and $\lambda(A)<\lambda(E)$, which
gives $\lambda(A)/\lambda(E)\gtrsim_{p_1,a,m,\mathbf{b}}1$; when $p_1>2$, we
have $\frac2{p_0}-1<0$ and $\lambda(A)>\lambda(E)$, which gives
$\lambda(A)/\lambda(E)\lesssim_{p_1,a,m,\mathbf{b}}1$. Thus in either case
$\lambda(A)/\lambda(E)\asymp_{p_1,a,m,\mathbf{b}}1$, so
\begin{align*}
\lambda(A)^{1/2}\lambda(E)^{1/2}
\asymp_{p_1,a,m,\mathbf{b}}\lambda(A)^{1/p_1}\lambda(E)^{1-1/p_1},
\end{align*}
and \cref{l6.3}(1) implies \eqref{e6.21}.

Assume finally that $\delta_0\leq1$. Applying \cref{l6.3}(2) gives
\begin{align*}
&\Bigl|\int_{E'}\sum_{\mathbf{k}\in\mathcal{K}_m}\nu(z)_{k_1}\cdots\nu(z)_{k_m}\,
\bigl(U^{(S)}_{\nu(z),\mathbf{k}}(f_0)\bigr)(z)\,g_{\mathbf{k}}(z)\,dz\Bigr|\\
&\qquad\leq\bigl(24\log_2(2/\delta_0)+144\bigr)\,\sigma\,\lambda(E).
\end{align*}
Since
$\log_2(2/\delta_0)\lesssim_{p_1,a,m,\mathbf{b}}
1+|\frac2{p_0}-1|\log_2(2+\lambda(E)/\lambda(A)+\lambda(A)/\lambda(E))$,
substituting $\sigma=(3^{a'}+2^{a'})2^{1/p_0}C_0(\lambda(A)/\lambda(E))^{1/p_0}$
and applying $(\lambda(A)/\lambda(E))^{\frac1{p_0}-\frac1{p_1}}\leq1$ together
with \eqref{e6.22} gives
\begin{align*}
&\bigl(24\log_2(2/\delta_0)+144\bigr)\,\sigma\,\lambda(E)\\
&\qquad\lesssim_{p_1,a,m,\mathbf{b}}
\Bigl(1+\log_2\Bigl(2+\frac{\lambda(E)}{\lambda(A)}+\frac{\lambda(A)}{\lambda(E)}\Bigr)\Bigr)
\Bigl(\frac{\lambda(A)}{\lambda(E)}\Bigr)^{1/p_0}\lambda(E)\\
&\qquad=\Bigl(1+\log_2\Bigl(2+\frac{\lambda(E)}{\lambda(A)}+\frac{\lambda(A)}{\lambda(E)}\Bigr)\Bigr)
\Bigl(\frac{\lambda(A)}{\lambda(E)}\Bigr)^{\frac1{p_0}-\frac1{p_1}}
\lambda(A)^{1/p_1}\lambda(E)^{1-1/p_1}\\
&\qquad\lesssim_{p_1,a,m,\mathbf{b}}\lambda(A)^{1/p_1}\lambda(E)^{1-1/p_1},
\end{align*}
which proves \eqref{e6.21} uniformly in $K'$ and $\mathbf{q}$. By
Stein--Weiss interpolation, this proves \eqref{e6.19} for $S$, completing the
backward induction and hence the proof of \eqref{e6.18}.
\end{proof}

\begin{proof}[Proof of \cref{t1.1}]
Let $d\geq1$ and $1<p<\infty$. Specializing \cref{t6.5} to $a=d$ and $m=0$
and using \eqref{e5.3} gives
\begin{align*}
\Bigl\|\max_{0\leq n<2^{K'}}|s_{n,\dots,n}(f)|\Bigr\|_{L_p([0,1)^d)}
\leq C_{p,d}\,\|f\|_{L_p([0,1)^d)}
\end{align*}
for every integer $K'\geq2$ and every $f\in L_p([0,1)^d)$, with $C_{p,d}$
independent of $K'$. Letting $K'\to\infty$ by the monotone convergence theorem
yields \eqref{e1.1}.

For \eqref{e1.2}, let $f\in L_p([0,1)^d)$ and $\varepsilon>0$. Since the
$d$-dimensional Walsh polynomials are dense in $L_p([0,1)^d)$, there exists a
Walsh polynomial $P$ of degree strictly less than $2^{K_0}$ in each variable
such that $\|f-P\|_{L_p([0,1)^d)}<\varepsilon$. Because $s_{n,\dots,n}(P)=P$
for all $n\geq2^{K_0}$, we have
\begin{align*}
\limsup_{n\to\infty}\bigl|s_{n,\dots,n}(f)-f\bigr|
&=\limsup_{n\to\infty}\bigl|s_{n,\dots,n}(f-P)-(f-P)\bigr|\\
&\leq\sup_{n\geq1}\bigl|s_{n,\dots,n}(f-P)\bigr|+|f-P|.
\end{align*}
By Chebyshev's inequality, Minkowski's inequality, and \eqref{e1.1},
for every $\eta>0$,
\begin{align*}
&\lambda\Bigl(\Bigl\{x\in[0,1)^d:
\limsup_{n\to\infty}\bigl|s_{n,\dots,n}(f)(x)-f(x)\bigr|>\eta\Bigr\}\Bigr)\\
&\qquad\leq\eta^{-p}\Bigl\|\sup_{n\geq1}\bigl|s_{n,\dots,n}(f-P)\bigr|
+|f-P|\Bigr\|_{L_p([0,1)^d)}^p\\
&\qquad\leq\Bigl(\frac{C_{p,d}+1}{\eta}\Bigr)^p\|f-P\|_{L_p([0,1)^d)}^p
\leq\Bigl(\frac{C_{p,d}+1}{\eta}\Bigr)^p\varepsilon^p.
\end{align*}
Letting $\varepsilon\to0$ and then $\eta\to0$ yields \eqref{e1.2} almost
everywhere on $[0,1)^d$.
\end{proof}

\medskip

\noindent\textbf{Ethical approval}\quad Not applicable.

\medskip

\noindent\textbf{Competing interests}\quad The author declares
that there are no competing interests.

\medskip

\noindent\textbf{Availability of data and materials}\quad
Data sharing is not applicable to this article because no datasets
were generated or analyzed during the study.

\medskip

\noindent\textbf{Acknowledgements}\quad
The main results of this article, together with the mathematical
ideas and methods behind them, are due to the author. Generative AI
tools were used only as auxiliary aids during the preparation of the
manuscript, mainly for checking technical details and improving the
presentation. All mathematical arguments and proofs were independently
verified and finalized by the author, who takes full responsibility for
the content of this article.

\bibliographystyle{abbrv}
\IfFileExists{weisz.bib}{%
  \bibliography{weisz,weisz-book,weisz-konf,fourier2014}%
}{%
  \IfFileExists{../weisz.bib}{%
    \bibliography{../weisz,../weisz-book,../weisz-konf,../fourier2014}%
  }{%
    \bibliography{../../weisz,../../weisz-book,../../weisz-konf,../../fourier2014}%
  }%
}

\end{document}